\documentclass[11pt,reqno]{amsart}
\usepackage[no-math]{fontspec}
\usepackage{mathtools,amssymb,amsthm,mathrsfs}
\usepackage{microtype}
\usepackage{ishiki-math}
\usepackage{needspace}
\usepackage{enumitem}
\usepackage[backend=biber,style=numeric,doi=true,sorting=nyt,eprint=true,giveninits=true,maxnames=99]{biblatex}
\DeclareFieldFormat[article]{title}{\mkbibemph{#1}}
\letbibmacro{original-note+pages}{note+pages}
\renewbibmacro*{note+pages}{%
  \ifentrytype{article}
    {\setunit{\bibpagespunct}\printfield{pages}\newunit\printfield{note}\newunit}
    {\usebibmacro{original-note+pages}}}
\renewbibmacro*{in:}{\ifentrytype{article}{}{\printtext{\bibstring{in}\intitlepunct}}}
\usepackage[colorlinks=false,linkbordercolor={1 0 0},citebordercolor={0 1 0},urlbordercolor={0 1 1}]{hyperref}
\usepackage[nameinlink,noabbrev]{cleveref}
\newcommand{\boxt}{\boxtimes}
\newcommand{\CoverMaxMeasure}[1]{\nu_{#1}}
\newcommand{\RateDistortionValue}[1]{V_{#1}}
\newcommand{\EE}{\mathbb E}
\newcommand{\PP}{\mathbb P}
\newcommand{\RelativeEntropyFormula}{%
  D(\rho\Vert\sigma)=
  \begin{cases}
    \displaystyle\int_\Omega w\log w\,d\sigma
      & (\rho\ll\sigma,\ w=d\rho/d\sigma),\\
    +\infty & (\rho\not\ll\sigma)
  \end{cases}%
}

\newenvironment{useofai}{\medskip\noindent\textbf{Use of AI.}\ }{\par}
\numberwithin{equation}{section}

\makeatletter
\AtBeginDocument{\hypersetup{pdfkeywords={\@keywords}}}
\let\paper@adminfootnotes\@adminfootnotes
\renewcommand*{\@adminfootnotes}{%
  \begingroup
  \let\@date\@empty
  \let\@keywords\@empty
  \paper@adminfootnotes
  \endgroup}
\AddToHook{cmd/@maketitle/after}{%
  {\small
   \noindent\@date\par
   \noindent\@setkeywords\par}}
\makeatother

\AddToHook{env/theorem/before}{\Needspace{4\baselineskip}}
\AddToHook{env/lemma/before}{\Needspace{4\baselineskip}}
\AddToHook{env/proposition/before}{\Needspace{4\baselineskip}}
\AddToHook{env/corollary/before}{\Needspace{4\baselineskip}}
\AddToHook{env/claim/before}{\Needspace{4\baselineskip}}
\AddToHook{env/definition/before}{\Needspace{4\baselineskip}}
\AddToHook{env/example/before}{\Needspace{4\baselineskip}}
\AddToHook{env/question/before}{\Needspace{4\baselineskip}}
\AddToHook{env/remark/before}{\Needspace{4\baselineskip}}

\theoremstyle{plain}
\newtheorem{theorem}{Theorem}[section]
\newtheorem{lemma}[theorem]{Lemma}
\newtheorem{proposition}[theorem]{Proposition}
\newtheorem{corollary}[theorem]{Corollary}

\theoremstyle{definition}
\newtheorem{definition}[theorem]{Definition}
\newtheorem{example}[theorem]{Example}

\theoremstyle{remark}
\newtheorem{remark}[theorem]{Remark}

\crefname{theorem}{theorem}{theorems}
\Crefname{theorem}{Theorem}{Theorems}

\crefname{lemma}{lemma}{lemmas}
\Crefname{lemma}{Lemma}{Lemmas}

\crefname{proposition}{proposition}{propositions}
\Crefname{proposition}{Proposition}{Propositions}

\crefname{corollary}{corollary}{corollaries}
\Crefname{corollary}{Corollary}{Corollaries}

\crefname{claim}{claim}{claims}
\Crefname{claim}{Claim}{Claims}

\crefname{definition}{definition}{definitions}
\Crefname{definition}{Definition}{Definitions}

\crefname{example}{example}{examples}
\Crefname{example}{Example}{Examples}

\crefname{question}{question}{questions}
\Crefname{question}{Question}{Questions}

\crefname{remark}{remark}{remarks}
\Crefname{remark}{Remark}{Remarks}

\NewCommandCopy{\paperBeginProof}{\proof}
\RenewDocumentCommand{\proof}{O{\proofname}}{%
  \paperBeginProof[\upshape\bfseries{#1}]}

\title[Cancellation for compact metric products]{Cancellation and uniqueness of finite roots for products of compact metric spaces}
\author{Yoshito Ishiki}
\date{First draft September 15, 2026. Revised December 3, 2026.}
\hypersetup{pdflang={en},pdfauthor={Yoshito Ishiki},pdftitle={Cancellation and uniqueness of finite roots for products of compact metric spaces}}
\begin{document}
\raggedbottom
\begin{abstract}
Ulam asked whether two metric spaces with isometric squares must themselves be isometric. For the $\ell^p$ products of nonempty compact metric spaces, $1\leq p\leq\infty$, we prove cancellation of a common factor and show that, for every integer $n\geq2$, isometric $n$th powers have isometric base spaces. In Part I we take continuous strictly increasing functions $h,\psi$ vanishing at zero and apply $\psi$ to the sum of the values of $h$ on the coordinate distances. Whenever this formula defines metrics on the two products being compared, a common factor cancels from a binary product, and a power defined directly from its $n$ coordinate distances determines the isometry type of the base space. This includes $\ell^p$ products for finite $p$ and products defined by metrical functions without a homogeneity assumption. Part II treats the maximum product. In both parts, on any prescribed at most countable family of spaces, we select full-support probability measures compatible with products by maximizing information functionals. In Part I, for each sample size $m\geq2$ we push the $m$-fold product measure forward under the transformed distance matrix map and take the Laplace transform of the resulting measure. In Part II we use the probability that every pairwise distance is at most its prescribed threshold. These quantities multiply on products. As $m$ ranges over all integers $m\geq2$, the Laplace transform values at all positive integer vectors in Part I and the probabilities at all positive rational threshold vectors in Part II determine the original metric spaces up to isometry.
\end{abstract}
\maketitle
\tableofcontents
\section{Introduction}\label{sec:introduction}
In Problem 77(b) of the \emph{Scottish Book},
Ulam asked whether two metric spaces with isometric squares must themselves be isometric.
He used the Euclidean product metric as an example (\cite[Problem~77(b), p.~21]{UlamScottish1977}) and later explicitly included the maximum product metric (\cite[Chapter~III, Section~3, p.~39]{Ulam1960}).
Let
$d,e$
be the restrictions of the usual metric on the real line to
$\mathbb Q$
and
$\sqrt{2}\,\mathbb Q$,
respectively.
Fournier showed that
$\MetricSpace{\mathbb Q}{d}$
and
$\MetricSpace{\sqrt{2}\,\mathbb Q}{e}$
are not isometric,
although rotation of the plane through
$\pi/4$
restricts to an isometry between their Euclidean squares (\cite[p.~622]{Fournier1971}).
In 1987 Mauldin and Ulam reported that the square problem remained open for compact metric spaces and for complete metric spaces.
They cited a 1945 paper of Kelly (\cite{Kelly1945}) establishing sufficient conditions for recovering the spaces from their squares when one space is finite (\cite[Section~IV.2, p.~309]{MauldinUlam1987}).
Moszy\'nska formulated two problems for compact metric spaces.
The \emph{cancellation problem} asks whether two spaces must be isometric if their products with a common factor are isometric.
The \emph{generalized Ulam problem} asks,
for every positive integer
$n$,
whether isometric
$n$th
powers have isometric base spaces (\cite[Section~5, p.~156]{Moszynska1992}).
In 1994 Herburt recorded that both problems were open for the Euclidean product metric on general compact metric spaces (\cite[p.~156]{Herburt1994}).

We prove cancellation of a common factor and uniqueness of finite roots for nonempty compact metric spaces
$\MetricSpace{X}{d}$,
$\MetricSpace{Y}{e}$,
and
$\MetricSpace{K}{\rho}$.
For example,
when
$1\leq p<\infty$,
write
$d\times_p\rho$
for the
$\ell^p$
product metric formed from
$d$
and
$\rho$,
and
$d^{\times_p n}$
for the
$n$-fold
$\ell^p$
product metric formed from
$d$.
The two assertions then read
\[
\begin{aligned}
\MetricSpace{X\times K}{d\times_p\rho}\cong\MetricSpace{Y\times K}{e\times_p\rho}
&\ \Longrightarrow\ \MetricSpace{X}{d}\cong\MetricSpace{Y}{e},\\
\MetricSpace{X^n}{d^{\times_p n}}\cong\MetricSpace{Y^n}{e^{\times_p n}}
&\ \Longrightarrow\ \MetricSpace{X}{d}\cong\MetricSpace{Y}{e},
\end{aligned}
\]
where
$\cong$
denotes isometry and
$n\geq2$
is any integer.
For the
$\ell^p$
product with
$p=2$,
\Cref{cor:finite-p-cancellation} answers the cancellation problem recorded by Herburt and \Cref{cor:finite-p-roots} answers the generalized Ulam problem.
A metric space is \emph{proper} if every closed bounded subset is compact.
Lytchak proved uniqueness of finite roots for Euclidean products of proper metric spaces (\cite[Theorem~A]{Lytchak2026}).
He also constructed two closed subsets of a separable Hilbert space that have isometric Euclidean squares although the subsets themselves are not isometric (\cite[Theorem~B]{Lytchak2026}).
Thus the square problem has a negative answer for general complete metric spaces.
Lytchak's decomposition theorem also implies cancellation for compact metric spaces (\cite[Theorem~D, p.~2]{Lytchak2026}).
It decomposes a proper metric space into a Euclidean factor and an
$\ell^2$
product of pointed irreducible factors.
For a compact metric space
$\MetricSpace{P}{D}$,
the Euclidean factor
$\MetricSpace{\mathbb R^m}{d_2}$,
with Euclidean metric
$d_2$,
is compact as the image of a continuous coordinate projection.
Hence
$m=0$.
Each remaining irreducible factor
$\MetricSpace{P_i}{d_i}$,
for
$i\in I$,
is likewise compact.
Given a finite set
$J\subseteq I$,
choose two points realizing the diameter in each of its coordinates and fix all other coordinates at their basepoints.
This yields
\[
 \sum_{i\in J}\bigl(\diam_{d_i}P_i\bigr)^2\leq\bigl(\diam_D P\bigr)^2.
\]
By the uniqueness assertion in Lytchak's Theorem~D,
an isometry between the two products matches their irreducible factor fibers through corresponding basepoints up to permutation.
Thus each nontrivial irreducible isometry type has the same total multiplicity in the two products.
Since this type has positive diameter,
the diameter bound makes its multiplicity finite.
We may therefore subtract its multiplicity in the common factor from both totals.
Choose isometries between the remaining matching factors.
The distance from the image of each basepoint to the corresponding basepoint is bounded by the diameter of that factor,
so these distances are square summable.
The product of the chosen isometries therefore defines an isometry of the two
$\ell^2$
products.
For
$1\leq p\leq2$,
raising each metric to the power
$p/2$
turns the
$\ell^p$
product into a Euclidean product and yields the same two conclusions.
We prove both assertions by a measure-theoretic argument throughout the range
$1\leq p<\infty$.

Part I concerns products whose distances,
after a change of scale,
are sums of transformed coordinate distances.
Let
$h,\psi\colon[0,\infty)\to[0,\infty)$
be continuous and strictly increasing with
$h(0)=\psi(0)=0$.
Set
$F(s,t)=\psi(h(s)+h(t))$
and use the formula
\[
(d\times_F e)((x,y),(z,w))
=\psi\bigl(h(d(x,z))+h(e(y,w))\bigr)
\]
to assign a value to a pair of points in
$X\times Y$.
If this rule defines metrics on both
$X\times K$
and
$Y\times K$,
the common factor can be cancelled (\Cref{thm:general-cancellation}).
For each integer
$n\geq2$,
assign to the
$n$
coordinate distances
$s_0,\ldots,s_{n-1}$
the value
$\psi(\sum_{i=0}^{n-1}h(s_i))$.
If this formula defines metrics on both
$X^n$
and
$Y^n$,
isometric powers have isometric base spaces (\Cref{prop:general-roots}).
The transformed function
$c_X=h\circ d$
need not satisfy the triangle inequality.
We treat it as a continuous semi-metric in the sense of \Cref{def:cost-space}.
For every
$1\leq p<\infty$
the choices
$h(s)=s^p$
and
$\psi(t)=t^{1/p}$
establish both conclusions for the
$\ell^p$
product metric.
The representation by an additive generator also yields cancellation and uniqueness of roots for products defined by metrical functions.

Part II treats the maximum product,
whose metric has no such additive representation and is given by
\[
(d\boxt e)((x,y),(z,w))
=\max\{d(x,z),e(y,w)\}.
\]
For maximum products of nonempty finite metric spaces,
cancellation and uniqueness of finite roots follow from Lov\'asz's theorem on direct products in locally finite categories (\cite[Theorems~1--2, pp.~320--321]{Lovasz1972DirectProduct}).
\Cref{thm:cancellation,thm:roots} establish both conclusions for all nonempty compact metric spaces.
Without compactness,
Lemin's theorem yields complete ultrametric spaces of diameter at most
$1$
whose squares are isometric although their base spaces are not even homeomorphic (\cite[Section~2, p.~431]{Lemin1988}).

An isometry
$u$
between products need not act coordinatewise.
Applying
$u$
to each point of a finite tuple nevertheless preserves all pairwise distances.
We choose probability measures on the domain and codomain of
$u$.
For each
$m\geq2$
we compare the pushforwards of their
$m$-fold
product measures under the respective distance matrix maps.
These pushforwards agree if
$u$
sends the chosen measure on its domain to the chosen measure on its codomain.
To obtain a product formula for distance matrices,
we also require the measure on a product to be the product of the measures on its factors.
For example,
given
$u\colon \MetricSpace{X\times K}{d\boxt \rho}\to \MetricSpace{Y\times K}{e\boxt \rho}$,
we require
\[
u_*(\CoverMaxMeasure{d}\otimes\CoverMaxMeasure{\rho})=\CoverMaxMeasure{e}\otimes\CoverMaxMeasure{\rho}.
\]
Here the subscripts
$d,e,\rho$
are the metrics on the spaces carrying the respective measures.
The \emph{support}
$\supp\mu$
of a probability measure
$\mu$
on a compact metric space
$\MetricSpace{M}{d}$
consists of those points for which every open neighborhood has positive
$\mu$-measure.
We say that
$\mu$
has \emph{full support} if
$\supp\mu=M$.
Every finite distance matrix realized in
$M$
then belongs to the support of the pushforward of the corresponding finite power of
$\mu$
under the distance matrix map (\Cref{lem:distance-law-support}).

Our choice of measure is guided by the amount of information needed to describe a point to a prescribed accuracy for a fixed input measure.
In both parts we use this information to construct a functional that is additive on product measures and select the measure that maximizes it.
We begin on a finite set by asking what a reproduced value tells us about the original point.

\subsection*{Relative entropy and mutual information}
Given a probability space
$(\Omega,\mathcal F,\PP)$
and a measurable space
$(S,\mathcal S)$,
an
$S$-valued
\emph{random variable} is a measurable map
$Z\colon(\Omega,\mathcal F)\to(S,\mathcal S)$.
The \emph{pushforward}
$Z_*\PP$
of
$\PP$
under
$Z$
is the probability measure on
$S$
given by
$(Z_*\PP)(E)=\PP(Z^{-1}(E))$
for
$E\in\mathcal S$.
We equip each finite set with the
$\sigma$-algebra
of all its subsets.
When a topological space
$S$
is the target of a random variable,
we use its Borel sets
$\mathcal B(S)$.

A parcel is equally likely to be delivered to any of four addresses
$\mathcal A=\{a_0,a_1,b_0,b_1\}$.
The letters denote two city blocks,
and the subscripts distinguish the two houses on each block.
The sender observes the address,
given by a measurable map
$Z\colon\Omega\to\mathcal A$.
The address reported by the receiver is the \emph{reproduction},
given by a measurable map
$\widehat Z\colon\Omega\to\mathcal A$.
Reporting the full address identifies the house.
Reporting only the block leaves two possibilities.
We measure this difference by the length needed to describe an address.

Consider probability measures
$\rho,\sigma$
on a measurable space
$(\Omega,\mathcal F)$.
We write
$\rho\ll\sigma$
if
$\sigma(E)=0$
implies
$\rho(E)=0$
for every
$E\in\mathcal F$.
Write
$\log$
for the natural logarithm and set
$0\log 0=0$.
The \emph{relative entropy},
or \emph{Kullback--Leibler divergence},
of
$\rho$
with respect to
$\sigma$
is
\[
\RelativeEntropyFormula.
\]
Here we follow Polyanskiy and Wu (\cite[Definition~2.1]{PolyanskiyWu2022Draft}).
When
$\rho\ll\sigma$,
the density
$w$
satisfies
$\rho(E)=\int_E w\,d\sigma$.
\begin{theorem}[{Gibbs' inequality, Polyanskiy and Wu, \cite[Theorem~2.3]{PolyanskiyWu2022Draft}}]\label{thm:gibbs-information}
For probability measures
$\rho,\sigma$
on the same measurable space,
$D(\rho\Vert\sigma)\geq0$,
with equality if and only if
$\rho=\sigma$.
\end{theorem}

The four addresses can be encoded by
$00,01,10,11$,
using two bits per address.
A sender who expects the four addresses to occur with probabilities
$1/2,1/4,1/8,1/8$
might instead assign them the codewords
$0,10,110,111$.
These codewords can be read from a continuous stream because none is a prefix of another.
Under the actual,
uniform probabilities,
the second code has mean length
$(1+2+3+3)/4=9/4$
bits.
The change in the assumed probabilities costs an average of
$1/4$
bit per address.

More generally,
let
$\rho_s=\rho(\{s\})$
be the actual probability of a symbol
$s$
in a finite set
$S$
and let
$\sigma_s=\sigma(\{s\})$
be the probability used to describe it.
The \emph{ideal code length} corresponding to probability
$p>0$
is
$-\log p$.
With natural logarithms a length of
$\log 2$
corresponds to one bit.
If
$\rho\ll\sigma$,
the two mean ideal code lengths differ by
\[
 \sum_{\rho_s>0}\rho_s(-\log\sigma_s)
 -\sum_{\rho_s>0}\rho_s(-\log\rho_s)
 =\sum_{\rho_s>0}\rho_s\log\frac{\rho_s}{\sigma_s}=D(\rho\Vert\sigma).
\]
The sums run over
$s\in S$
with
$\rho_s>0$,
where the density is
$w(s)=\rho_s/\sigma_s$.
The first sum is the \emph{cross entropy} of
$\rho$
and
$\sigma$
(\cite[Eq.~(3.51)]{GoodfellowBengioCourville2016}).
In the address example all the ideal lengths are integers when expressed in bits,
so the difference equals the increase in the actual mean code length.
In general,
there is a binary prefix code with lengths
$\lceil-\log_2\sigma_s\rceil$
for
$\sigma_s>0$.
Rounding up adds less than one bit on average (Cover and Thomas,
\cite[Theorem~5.4.3, Eq.~(5.42), p.~89]{CoverThomas1991}).

For finite-valued measurable maps
$Z,\widehat Z$
on a probability space
$(\Omega,\mathcal F,\PP)$,
their \emph{joint measure} is the pushforward
$\pi=(Z,\widehat Z)_*\PP$
under
$\omega\mapsto(Z(\omega),\widehat Z(\omega))$.
Write
$\pi_1=\mu=Z_*\PP$
and
$\pi_2=\widehat Z_*\PP$
for its marginals.
The independent coupling with first marginal
$\mu$
and second marginal
$\pi_2$
is their product
$\mu\otimes\pi_2$.
The \emph{mutual information} of
$Z$
and
$\widehat Z$
is the relative entropy
$D(\pi\Vert\mu\otimes\pi_2)$
of their joint measure
$\pi$
with respect to the product
$\mu\otimes\pi_2$
of its marginals.
We denote it by
$I(Z;\widehat Z)$
or
$I_\pi$
(\cite[Definition~1.3.5]{ChambertLoir2022}).
For a pair
$(z,\hat z)$
of positive probability we have
\[
\frac{\mathbb P(Z=z,\widehat Z=\hat z)}{\mathbb P(Z=z)\mathbb P(\widehat Z=\hat z)}
=\frac{\mathbb P(Z=z\mid\widehat Z=\hat z)}{\mathbb P(Z=z)}.
\]
Thus
$I_\pi$
is the mean reduction in ideal code length when one uses the observed reproduction to describe the input,
compared with using only the input measure
$\mu$.
The equality condition in \Cref{thm:gibbs-information} shows that
$I_\pi=0$
if and only if
$Z$
and
$\widehat Z$
are independent.

\subsection*{An introduction to rate--distortion theory}
In the address example,
assign distortion zero to the correct house and one to any other house.
The mean distortion is the probability of an incorrect address,
$\PP(Z\ne\widehat Z)$.
If only the block is sent,
let the receiver report house
$0$
on that block.
Knowing the block reduces four equally likely addresses to two,
conveying one bit about the address.
The table compares mean distortion and mutual information for the three rules.
\[
\begin{array}{@{}lcc@{}}
\text{Address reported} & \text{Mean distortion} & \text{Mutual information (bits)}\\
\hline
\text{Actual address} &0&2\\
\text{House $0$ on the correct block} &1/2&1\\
\text{Always }a_0 &3/4&0
\end{array}
\]
Can a sender describing many addresses together use less than one bit per address while keeping the mean distortion at most
$1/2$?
Rate--distortion theory encodes a long input sequence by a single index and reconstructs the sequence from that index.
It asks how small the information sent per input can be as the block length increases.

Fix nonempty finite sets
$\mathcal Z$
of input values and
$\widehat{\mathcal Z}$
of possible decoder outputs in each coordinate.
The choice of reproduction alphabet is part of the problem.
For example,
the output might be one of four houses or one of two blocks.
This choice and the distortion function determine what counts as a correct reproduction.
Let
$\mu$
be a probability measure on
$\mathcal Z$
and
$c\colon\mathcal Z\times\widehat{\mathcal Z}\to[0,\infty)$
a \emph{distortion function}.
The input
$Z$
is a measurable map from a probability space
$(\Omega,\mathcal F,\mathbb P)$
to
$\mathcal Z$
with
$Z_*\mathbb P=\mu$.
Thus
\[
\mathbb P\{Z=z\}=\mu(\{z\})\qquad(z\in\mathcal Z).
\]

For an input sequence of length
$m$,
equip
$\mathcal Z^m$
with the product measure
$\mu^{\otimes m}$.
For
$0\leq i<m$
let
$Z_i\colon\mathcal Z^m\to\mathcal Z$
be the coordinate projection
$Z_i(z_0,\ldots,z_{m-1})=z_i$.
These measurable maps are mutually independent and satisfy
$(Z_i)_*(\mu^{\otimes m})=\mu$.
The input sequence
$Z^m=(Z_0,\ldots,Z_{m-1})$
is the identity on
$\mathcal Z^m$,
so
$(Z^m)_*(\mu^{\otimes m})=\mu^{\otimes m}$.
A \emph{code} of length
$m$
consists of a positive integer
$N_m$
and two maps
\[
\mathcal Z^m\xrightarrow{\ e_m\ }\{1,\ldots,N_m\}
\xrightarrow{\ g_m\ }\widehat{\mathcal Z}^{\,m}.
\]
The \emph{encoder}
$e_m$
sends the input sequence to a single index,
and the \emph{decoder}
$g_m$
sends this index to an output sequence.
For an input
$z^m=(z_0,\ldots,z_{m-1})\in\mathcal Z^m$,
the decoded coordinates are given by
\[
(\hat z_0,\ldots,\hat z_{m-1})=g_m(e_m(z^m)).
\]
For each
$0\leq i<m$,
the output coordinate
$\hat z_i\in\widehat{\mathcal Z}$
reproduces the input coordinate
$z_i$
with error measured by
$c(z_i,\hat z_i)$.

The reproduction sequence is the measurable composite
$\widehat Z^m=g_m\circ e_m\circ Z^m\colon\mathcal Z^m\to\widehat{\mathcal Z}^{\,m}$.
Define the \emph{rate}
$r_m$
and the \emph{mean distortion}
$\Delta_m$
of the code by
\[
r_m=\frac{\log N_m}{m},\qquad
\Delta_m=\frac{1}{m}\sum_{i=0}^{m-1}\EE[c(Z_i,\widehat Z_i)].
\]
The rate
$r_m$
is the logarithm of the number of available messages divided by the block length,
measured in nats per input symbol.
To obtain
$\Delta_m$,
we integrate each coordinate error against
$\mu^{\otimes m}$
and average over the
$m$
coordinates.

Fix the allowable mean distortion
$\Delta\geq0$,
and for every
$m\geq1$
choose a code of length
$m$.
We minimize the upper limit of the rates subject to the upper limit of the mean distortions being at most
$\Delta$.
The resulting quantity is
\begin{equation}\label{eq:operational-rate}
\inf_{\substack{\{(N_m,e_m,g_m)\}_{m\geq1}\\
                 \limsup_{m\to\infty}\Delta_m\leq\Delta}}
     \limsup_{m\to\infty}r_m.
\end{equation}

For a single input and its reproduction,
let
$\pi$
be their joint measure.
The mean distortion is
$\int c\,d\pi$
and the information retained by the reproduction is
$I_\pi=D(\pi\Vert\mu\otimes\pi_2)$.
The first marginal is fixed at the input measure
$\pi_1=\mu$,
while the second marginal
$\pi_2$
depends on the reproduction.
Write
$\ProbabilityMeasures(S)$
for the probability measures on a finite set
$S$.
Taking the infimum of mutual information over all joint measures with mean distortion at most
$\Delta$
defines the \emph{rate--distortion function} of
$\Delta$,
denoted by
\begin{equation}\label{eq:rate-distortion-function}
R_{\mu,c}(\Delta)
=\inf_{\substack{\pi\in\ProbabilityMeasures(\mathcal Z\times\widehat{\mathcal Z})\\
                 \pi_1=\mu,\ \int c\,d\pi\leq\Delta}}
 D(\pi\Vert\mu\otimes\pi_2).
\end{equation}

Assume that there is a joint measure of mean distortion at most
$\Delta$.
The distortion
$c$
is bounded because both alphabets are finite,
and the input sequence has pushforward measure
$\mu^{\otimes m}$.
Shannon's rate--distortion coding theorem (\cite[Theorem~13.2.1]{CoverThomas1991}) then identifies the infimum of the asymptotic rates in \eqref{eq:operational-rate} with the infimum of the mutual information for a single input and reproduction in \eqref{eq:rate-distortion-function}.
Cover and Thomas use bits for rate and mutual information,
so multiplication by
$\log 2$
converts their units to ours.
Every code of length
$m$
satisfies
$r_m\geq R_{\mu,c}(\Delta_m)$
(see the converse proof of Cover and Thomas,
\cite[Section~13.4, Eqs.~(13.58)--(13.70), pp.~350--351]{CoverThomas1991}).
In particular,
if
$\Delta_m$
is at most
$\Delta$,
then
$r_m\geq R_{\mu,c}(\Delta)$.
Conversely,
if
$R_{\mu,c}(\Delta)$
is finite,
then for every
$\varepsilon>0$
there exists an integer
$m_0$
such that,
for each
$m\geq m_0$,
a single code of length
$m$
satisfies both bounds
\[
r_m\leq R_{\mu,c}(\Delta)+\varepsilon,\qquad
\Delta_m\leq\Delta+\varepsilon.
\]

For the four addresses,
coding a long sequence can achieve a lower rate than reporting the block for each address separately.
\begin{example}\label{ex:four-address-rate}
Let
$\mu$
be uniform on the four addresses,
and let
$c(z,\hat z)=\mathbf1_{\{z\ne\hat z\}}$.
At mean distortion at most
$1/2$,
the required asymptotic rate is
$R_{\mu,c}(1/2)/\log 2=1-\tfrac12\log_2 3$
bits per address,
or about
$0.208$
bits.
\end{example}
\begin{proof}
Given the input address,
report it with probability
$1/2$
and report each of the other three addresses with probability
$1/6$.
The reproduction is uniform.
Given a reported address
$\hat z$,
the conditional probability
$w_{\hat z}(z)$
of input
$z$
is
$1/2$
if
$z=\hat z$
and
$1/6$
otherwise.
This rule has mean distortion
$1/2$
and mutual information
$\tfrac12\log 2+\tfrac12\log(2/3)$.

Conversely,
consider any rule with error probability
$\varepsilon\leq1/2$.
For every
$\hat z$
of positive probability,
apply Gibbs' inequality (\Cref{thm:gibbs-information}) to the conditional input probabilities and
$w_{\hat z}$.
Averaging over the reported addresses yields
\[
 I(Z;\widehat Z)\geq\EE[\log(4w_{\widehat Z}(Z))]
 =(1-\varepsilon)\log 2+\varepsilon\log(2/3)
 \geq\log 2-\tfrac12\log 3.
\]
The first rule attains this lower bound,
so the stated rate follows from \eqref{eq:rate-distortion-function}.
\end{proof}

For a general distortion function
$c$,
the smallest possible mean distortion is
\[
\Delta_{\min}=\sum_{z\in\mathcal Z}\mu(\{z\})\min_{\hat z\in\widehat{\mathcal Z}}c(z,\hat z).
\]
Every code satisfies
$\Delta_m\geq\Delta_{\min}$,
and every joint measure with first marginal
$\mu$
satisfies
$\int c\,d\pi\geq\Delta_{\min}$.
Thus for
$\Delta<\Delta_{\min}$
both \eqref{eq:operational-rate} and \eqref{eq:rate-distortion-function} equal
$+\infty$,
with the infimum of the empty set taken to be
$+\infty$.

If
$\Delta\geq\Delta_{\min}$,
choose a minimizer of
$c(z,\cdot)$
for each
$z$
and reproduce
$z$
by that point.
The resulting joint measure has mean distortion
$\Delta_{\min}$,
so the admissible set in \eqref{eq:rate-distortion-function} is nonempty.
For a source of independent symbols,
Shannon proved a lower bound on the rate of every code at a given distortion (\cite[Theorem~1]{Shannon1959RateDistortion}) and constructed codes approaching this bound with long blocks (\cite[Theorem~2]{Shannon1959RateDistortion}).
For finite input and reproduction alphabets with mean distortion in the range
$\Delta_{\min}<\Delta<\min_{\hat z\in\widehat{\mathcal Z}}\sum_{z\in\mathcal Z}\mu(\{z\})c(z,\hat z)$,
Wolfowitz also identified the asymptotic minimum rate with the same minimum of mutual information (\cite[Section~11.4]{Wolfowitz1978}).
The upper endpoint is the least mean distortion achievable with a constant reproduction.

\smallskip\noindent\textbf{Coding temperatures and images.}
Consider temperatures from
$0$
to
$50$
degrees,
recorded in increments of
$0.01$
degrees and displayed in increments of
$0.5$
degrees.
The alphabets are
\[
\mathcal Z=\{k/100\mid k=0,\ldots,5000\},\qquad
\widehat{\mathcal Z}=\{k/2\mid k=0,\ldots,100\}.
\]
For a code sending one temperature at a time,
take
$N_1=101$
and,
for each index
$j\in\{1,\ldots,N_1\}$,
set
$g_1(j)=(j-1)/2$.
Choose
$e_1(z)$
as the index of the reproduction value closest to
$z$,
breaking ties by choosing the smaller index.
For example,
$23.47\xrightarrow{\ e_1\ }48\xrightarrow{\ g_1\ }23.5$.
Under the distortion
$c(z,\hat z)=|z-\hat z|$
the error for this input is
$0.03$
degrees and the rate is
$r_1=\log 101$.

Lossy image compression takes account of both code length and reconstruction error.
Baseline JPEG partitions each image component into
$8\times8$
blocks and applies a discrete cosine transform to each block.
Each coefficient is divided by the corresponding quantization step and rounded to the nearest integer (\cite[A.3.4]{ITUJPEG1992}).
The resulting coefficients are encoded (\cite[F.1.1.2]{ITUJPEG1992}).
For a grayscale image of
$n$
pixels encoded in
$B$
bits,
write the value of pixel
$0\leq i<n$
as
$z_i$
before encoding and
$\hat z_i$
after decoding.
For this image we can compare the actual length per pixel
$B/n$
with the mean squared error
$n^{-1}\sum_{i=0}^{n-1}(z_i-\hat z_i)^2$.
The rate
$r_m=(\log N_m)/m$
of a fixed-length block code is determined,
for all inputs of length
$m$,
by the number
$N_m$
of available codewords.
Changing the quantization steps can change both the encoded length and reconstruction error.
Yang and Wang proposed a JPEG-compliant method that jointly selects quantization and Huffman tables using rate and distortion (\cite[Abstract]{YangWang2009JPEG}).

\subsection*{The information functionals used in this paper}
We return to the choice of probability measures compatible with products.
On a compact metrizable space
$M$
we optimize the reproduction for each input measure
$\mu$,
and then use the minimum to select a measure on
$M$.
Write
$\ProbabilityMeasures(M)$
for the space of Radon probability measures on
$M$
with the weak topology (Section~\ref{sec:preliminaries}).
On a probability space
$(\Omega,\mathcal F,\PP)$,
let the random input be a measurable map
$Z\colon\Omega\to M$
with
$Z_*\PP=\mu$.
At an outcome
$\omega\in\Omega$,
the input point is
$Z(\omega)$.
Let the reproduction space
$Y$
be compact and metrizable,
possibly finite,
and let
$c\colon M\times Y\to[0,\infty]$
be a nonnegative Borel distortion.
For
$\mu\in\ProbabilityMeasures(M)$
and
$\Delta\geq0$,
define
$R_{\mu,c}(\Delta)$
as the infimum of
$I_\pi=D(\pi\Vert\mu\otimes\pi_2)$
over all Borel joint measures
$\pi\in\ProbabilityMeasures(M\times Y)$
with
$\pi_1=\mu$
and
$\int c\,d\pi\leq\Delta$.
Each
$\pi$
is the joint measure of the coordinate projections
$Z(z,y)=z$
and
$\widehat Z(z,y)=y$
on
$(M\times Y,\mathcal B(M\times Y),\pi)$.
If there is no admissible measure,
take the value to be
$+\infty$.
We use the relative entropy in \eqref{eq:relative-entropy}.
For finite alphabets this definition agrees with \eqref{eq:rate-distortion-function}.

In Part I the measurable input and reproduction maps
$Z,\widehat Z$
take values in the same space
$\mathcal Z=\widehat{\mathcal Z}=M$,
and the distortion is a continuous semi-metric
$c_M$.
We denote the pair by
$\boldsymbol{M}=(M,c_M)$
to distinguish it from its underlying set
$M$.
The rate--distortion function
$R_{\mu,c_M}(\Delta)$
fixes an upper bound
$\Delta$
on mean distortion.
We fix a coefficient
$\lambda>0$
and minimize mutual information plus
$\lambda$
times mean distortion.
Denote this minimum by
$\RateDistortionValue{\lambda}(\boldsymbol{M},\mu)$
(\Cref{prop:rate-distortion}).
The two quantities satisfy
\[
\RateDistortionValue{\lambda}(\boldsymbol{M},\mu)
=\min_{\substack{\pi\in\ProbabilityMeasures(M\times M)\\\pi_1=\mu}}
\left\{I_\pi+\lambda\int c_M\,d\pi\right\}
=\inf_{\Delta\geq0}\{R_{\mu,c_M}(\Delta)+\lambda\Delta\}.
\]
On the right we also vary the allowable distortion
$\Delta$.
For each joint measure
$\pi$
the admissible range of
$\Delta$
is
$\Delta\geq\int c_M\,d\pi$,
and
$\lambda\Delta$
is minimized on that range at
$\Delta=\int c_M\,d\pi$.

For a fixed input measure
$\mu$,
a smaller
$\lambda$
puts less weight on mean distortion in the objective.
For each
$\lambda>0$
choose an optimal joint measure
$\pi^\lambda$.
For any joint measure
$\pi$
write
$\bar c_M(\pi)=\int_{M\times M}c_M(x,y)\,d\pi(x,y)$
for its mean distortion.
The chosen reproduction has mutual information
$I_{\pi^\lambda}$
and mean distortion
$\bar c_M(\pi^\lambda)$.
For any joint measure
$\pi$
with first marginal
$\mu$
and mean distortion at most
$\bar c_M(\pi^\lambda)$,
optimality of
$\pi^\lambda$
yields
$I_\pi-I_{\pi^\lambda}\geq\lambda(\bar c_M(\pi^\lambda)-\int_{M\times M}c_M\,d\pi)\geq0$.
Since
$\pi^\lambda$
also satisfies the constraint,
we obtain
\begin{equation}\label{eq:optimal-rate-distortion}
 I_{\pi^\lambda}=R_{\mu,c_M}(\bar c_M(\pi^\lambda)).
\end{equation}
Thus
$(\bar c_M(\pi^\lambda),I_{\pi^\lambda})$
belongs to the \emph{rate--distortion curve},
the graph of
$\Delta\mapsto R_{\mu,c_M}(\Delta)$.
Let
$0<\lambda<\eta$.
Comparing the objective at
$\pi^\lambda$
and
$\pi^\eta$
for each of the coefficients
$\lambda$
and
$\eta$
yields
\[
\lambda(\bar c_M(\pi^\lambda)-\bar c_M(\pi^\eta))\leq I_{\pi^\eta}-I_{\pi^\lambda}\leq\eta(\bar c_M(\pi^\lambda)-\bar c_M(\pi^\eta)).
\]
Hence
$\bar c_M(\pi^\eta)\leq\bar c_M(\pi^\lambda)$
and
$I_{\pi^\lambda}\leq I_{\pi^\eta}$.
As
$\lambda$
increases,
the mean distortion of an optimal reproduction is nonincreasing and the information it retains about the input is nondecreasing.
In the two-point example in Section~\ref{subsec:cost-optimal-reproduction},
the mutual information remains zero throughout
$0<\lambda\leq\log 3$.

Reproducing every input by the same point
$a$
requires zero mutual information.
When the input measure is
$\delta_a$,
reproduction at
$a$
also has zero distortion,
so
$\RateDistortionValue{\lambda}(\boldsymbol{M},\delta_a)=0$
for every
$\lambda>0$.
The smallest mean distortion achievable in this way is
$\Delta_{\max}=\min_{a\in M}\int_M c_M(x,a)\,d\mu(x)$
(Polyanskiy and Wu,
\cite[Theorem~24.4(d) and Remark~24.4, p.~418]{PolyanskiyWu2022Draft}).
The bounds
$0\leq I_{\pi^\lambda}\leq\RateDistortionValue{\lambda}(\boldsymbol{M},\mu)\leq\lambda\Delta_{\max}$
imply that
$I_{\pi^\lambda}$
and
$\RateDistortionValue{\lambda}(\boldsymbol{M},\mu)$
tend to zero as
$\lambda\downarrow0$.
Set
$C=\max_{M\times M}c_M$.
By \Cref{prop:cost-small-scale-distortion},
$0\leq\Delta_{\max}-\bar c_M(\pi^\lambda)\leq C^2\lambda/4$,
so
$\bar c_M(\pi^\lambda)\to\Delta_{\max}$.
By \Cref{cor:cost-small-scale-information},
$I_{\pi^\lambda}\leq C^2\lambda^2/8$.
Both constants are sharp on the uniform two-point space (\eqref{eq:cost-sharp-binary}).
As
$\lambda\to\infty$,
we have
$\bar c_M(\pi^\lambda)\to0$,
and the optimal joint measures converge weakly to the joint measure for exact reproduction.
If
$\mu$
is concentrated on at most countably many points,
the limit of
$I_{\pi^\lambda}$
is the Shannon entropy of its point masses.
If the nonatomic part has positive mass,
then
$I_{\pi^\lambda}\to+\infty$
(\Cref{lem:cost-diagonal-limit,thm:self-mutual-information,cor:cost-information-limit}).
The reproduction marginal also converges weakly to
$\mu$.
Thus for two distinct input measures there is no common optimal reproduction measure for sufficiently large
$\lambda$.
In \Cref{lem:cost-strictness} we use this fact to obtain the strict concavity inequality for their mixture.

In Part II choose a metric
$d$
inducing the topology of
$M$.
We measure diameters and scales in the compact metric space
$\MetricSpace{M}{d}$.
The input alphabet is
$\mathcal Z=M$.
For each finite open cover
$\mathcal U=\{U_j\}_{j=1}^L$,
the reproduction alphabet is the set
$\widehat{\mathcal Z}=Y=\{1,\ldots,L\}$
of its labels.
Equip
$M\times Y$
with a joint measure
$\pi$
whose first marginal is
$\mu$.
The random input
$Z\colon M\times Y\to M$
and the reproduction label
$J\colon M\times Y\to Y$
are the coordinate projections
$Z(z,j)=z$
and
$J(z,j)=j$.
The label
$j$
specifies
$U_j$
as the reproduction set.
The distortion
$c_{\mathcal U}(z,j)=\mathbf1_{M\setminus U_j}(z)$
is zero if
$z\in U_j$
and one otherwise.
At zero mean distortion the selected set contains the input point almost surely,
that is,
$\pi\{(z,j)\in M\times Y\mid z\in U_j\}=1$.
Fix
$r>0$
as the desired resolution and require each cover element to have diameter less than
$r$.
For example,
given GPS coordinates
$z$
on a map,
send the index
$j$
of a region
$U_j$
satisfying
$z\in U_j$.
The receiver displays
$U_j$
on the map.
In the variational definition on
$M\times Y$,
take
$c=c_{\mathcal U}$
and
$\Delta=0$.
The infimum of
$R_{\mu,c_{\mathcal U}}(0)$
over all finite open covers satisfying the diameter restriction equals
$H_r(\MetricSpace{M}{d},\mu)$
(\Cref{prop:cover-zero-distortion}).

So far we have fixed the input measure
$\mu$
and optimized the reproduction.
For input and reproduction in the same metric space
$\MetricSpace{M}{d}$,
with
$d$
as distortion,
Polyanskiy and Wu compare
$\sup_{\mu\in\ProbabilityMeasures(M)}R_{\mu,d}(\Delta)$
for
$\Delta>0$
with logarithms of covering and packing numbers (\cite[Theorem~27.16]{PolyanskiyWu2022Draft}).
For compact
$\MetricSpace{M}{d}$
these numbers are finite at every positive scale.
We vary the input measure
$\mu$
as well and use several scales to select a probability measure on each space.
Fix distinct input measures
$\mu_0,\mu_1$.
In Part I,
for all sufficiently large
$\lambda$,
the strict concavity inequality for
$\RateDistortionValue{\lambda}(\boldsymbol{M},\cdot)$
holds for this pair at every mixing weight
$0<t<1$.
In Part II,
for each such weight,
the strict concavity inequality for
$H_r(\MetricSpace{M}{d},\cdot)$
holds for this pair at all sufficiently small
$r$.
With positive scales
$\lambda_j\to\infty$
and
$r_l\to0$
and positive coefficients
$a_l$,
set
\[
\Psi_{\boldsymbol{M}}(\mu)=\sum_{j=0}^{\infty}\frac{\RateDistortionValue{\lambda_j}(\boldsymbol{M},\mu)}{\lambda_j},
\qquad
\Phi_d(\mu)=\sum_{l=0}^{\infty}a_lH_{r_l}(\MetricSpace{M}{d},\mu).
\]
From a prescribed at most countable family of factors,
form all finite ordered products,
using the sum of the semi-metrics in Part I and the maximum product in Part II.
In each part we choose scales and coefficients common to these spaces so that the series converges uniformly in
$\mu$
on each space.
Every term is concave.
For each pair of distinct measures and each mixing weight
$0<t<1$,
some term satisfies the strict concavity inequality,
so the sum is strictly concave.
Its unique maximizer is denoted by
$\mu_{\boldsymbol{M}}$
in Part I and by
$\CoverMaxMeasure{d}$
in Part II.
At each scale,
$V_\lambda$
for the sum of semi-metrics and
$H_r$
for the maximum metric are additive on product measures.
For an arbitrary coupling,
each functional is bounded above by the sum of its values on the two marginals at that scale (\Cref{lem:cost-tensor,lem:cost-tensor-additivity,lem:product-information,lem:product-information-additivity}).
After multiplication by the positive coefficients and summation,
the same equality and inequality hold for
$\Psi$
and
$\Phi$.
Thus,
if each factor measure maximizes the sum on its space,
their product maximizes the sum on the product space.
Maximality of the sum suffices even when the selected measure does not maximize every term.
By uniqueness,
semi-metric-preserving bijections in Part I and isometries in Part II transport the selected measures.
We call the resulting family a \emph{product-compatible system of maximizing measures}.

For the selected measures we compare the Laplace semicharacters
$L_t$
of the transformed distance matrices in Part I and the threshold probabilities
$T_s$
of the distance matrices in Part II.
Under a product measure,
both quantities are products of the corresponding factor values.
For each sample size
$m\geq2$,
cancellation of a common factor or extraction of an
$n$th
root recovers the pushforward of the
$m$-fold
product measure under the distance matrix map of a factor.
Gromov's reconstruction theorem now identifies the factor.
For measures of full support,
equality of these pushforwards for every sample size
$m\geq2$
implies that the underlying spaces are isometric (\Cref{lem:reconstruction}).
To recover just the isometry type,
one may also read the sets of realizable distance matrices from the supports of the pushforwards and apply Shioya's reconstruction lemma (\Cref{lem:distance-law-support,thm:shioya-matrices}).

\medskip\noindent\textbf{Organization.}
Section~\ref{sec:preliminaries} recalls Gromov's reconstruction theorem (\Cref{lem:reconstruction}) and the properties of mutual information needed in both parts.
In Part I,
Section~\ref{sec:cost-information} studies variations of the rate--distortion functional,
Section~\ref{sec:cost-measures} selects product-compatible measures of full support,
and Section~\ref{sec:general-products} proves cancellation and uniqueness of finite roots using Laplace semicharacters.
In Part II,
Section~\ref{sec:information} proves the product formula for cover information,
Section~\ref{sec:maximizers} selects measures of full support,
and Section~\ref{sec:cancellation} proves both results using threshold probabilities.

\medskip\noindent\textbf{Conventions and notation.}
Unless otherwise stated,
metric spaces are nonempty and compact.
We write
$\MetricSpace{X}{d}$
for a metric space and use
$X$
for its underlying set when referring to points or subsets.
The one-point space is
$\MetricSpace{\{\ast\}}{0}$.
An \emph{isometric embedding} preserves distances,
and an \emph{isometry} is a distance-preserving bijection.
We do not normalize distances on finite products or finite powers by the number of factors.
Write
$\N=\Z_{\ge 0}=\{0,1,2,\ldots\}$
for the natural numbers.
Infinite sequences are indexed by
$\Z_{\ge 0}$
and tuples of length
$m$
by
$0\leq i<m$.
Probability measures are Borel probability measures,
and logarithms are natural.
We denote the Dirac probability measure at
$x$
by
$\delta_x$
and use the convention
$0\log0=0$.

\begin{useofai}
The author used OpenAI Codex,
including the GPT-6.2 Astra model,
in constructing probability measures for covers and continuous semi-metrics,
developing the resulting arguments for cancellation and roots,
searching for counterexamples,
reviewing the literature,
and preparing the mathematical exposition and the \LaTeX{} manuscript.
The author has reviewed the entire manuscript,
including all material prepared with AI assistance,
and takes full responsibility for its contents.
\end{useofai}
\section{Preliminaries on distances and probability measures}\label{sec:preliminaries}
The cancellation proofs in Parts I and II reduce to the following fact.
Let
$\MetricSpace{A}{d}$
and
$\MetricSpace{B}{e}$
be nonempty compact metric spaces with full-support probability measures
$\alpha$
and
$\beta$,
respectively.
If the pushforwards of
$\alpha^{\otimes m}$
and
$\beta^{\otimes m}$
under the respective distance matrix maps agree for every integer
$m\geq2$,
then the spaces are isometric (\Cref{lem:reconstruction}).
Weak compactness of the space of probability measures ensures that an upper semicontinuous functional attains its maximum.
When this measure has full support,
the support of each pushforward consists of all distance matrices realizable at that sample size.
We also record the chain rule for mutual information and lower semicontinuity of relative entropy.

\begin{definition}[{Bors\'ik and Dobo\v{s}, \cite[Definition~2.1]{BorsikDobos1981}}]\label{def:metric-product}
Fix an integer
$n\geq2$
and a function
$H\colon[0,\infty)^n\to[0,\infty)$.
For a family
$\{\MetricSpace{X_i}{d_i}\}_{0\leq i<n}$
of metric spaces and
$x,y\in\prod_{i=0}^{n-1}X_i$,
put
\[
 D_H[d_0,\ldots,d_{n-1}](x,y)
   =H\bigl(d_0(x_0,y_0),\ldots,d_{n-1}(x_{n-1},y_{n-1})\bigr).
\]
We call
$H$
\emph{metric preserving} if
$D_H[d_0,\ldots,d_{n-1}]$
is a metric for every such family,
without any compactness assumption.
This is the definition of Bors\'ik and Dobo\v{s} for a finite family of factors.
If every factor is the same space
$\MetricSpace{X}{d}$,
we write
$d_H$
for the resulting function on
$X^n$.
For two factors
$\MetricSpace{X}{d},\MetricSpace{Y}{e}$
and a binary function
$F$,
we also write
\begin{equation}\label{eq:general-product}
(d\times_F e)((x,y),(z,w))=F(d(x,z),e(y,w)).
\end{equation}
\end{definition}

Bors\'ik and Dobo\v{s} showed that the product metric defined by a continuous metric-preserving function induces the product topology (\cite[Corollary~3.3, p.~201]{BorsikDobos1981}).
Kazukawa stated this result for finite products (\cite[Theorem~3.8(1), (5), p.~193]{Kazukawa2021}).
For compact factors it suffices that the formula define a metric on the particular product under consideration.

\begin{lemma}\label{lem:product-topology}
Let
$n\geq2$
be an integer,
let
$\{\MetricSpace{X_i}{d_i}\}_{0\leq i<n}$
be a family of compact metric spaces,
and put
$P=\prod_{i=0}^{n-1}X_i$.
If
$H\colon[0,\infty)^n\to[0,\infty)$
is continuous and
$D=D_H[d_0,\ldots,d_{n-1}]$
is a metric on
$P$,
then
$D$
induces the product topology.
\end{lemma}
\begin{proof}
For each
$x\in P$,
the function
$D(x,\cdot)$
is continuous in the product topology,
so every open
$D$-ball
is open in that topology.
The identity from the compact space
$P$
with its product topology to the Hausdorff space
$\MetricSpace{P}{D}$
is therefore a continuous bijection and hence a homeomorphism.
\end{proof}

\begin{corollary}\label{cor:product-compact}
Let
$\MetricSpace{X}{d}$
and
$\MetricSpace{Y}{e}$
be compact metric spaces.
If
$F\colon[0,\infty)^2\to[0,\infty)$
is continuous and
$d\times_F e$
is a metric on
$X\times Y$,
then
$\MetricSpace{X\times Y}{d\times_F e}$
is compact.
\end{corollary}
\begin{proof}
This follows from \Cref{lem:product-topology} and compactness of finite products of compact spaces (see Munkres,
\cite[Theorem~26.7]{Munkres2013}).
\end{proof}

For metric spaces
$\MetricSpace{X}{d}$
and
$\MetricSpace{Y}{e}$,
we write
$\MetricSpace{X}{d}\boxt\MetricSpace{Y}{e}=\MetricSpace{X\times Y}{d\boxt e}$
for their \emph{maximum product}.
For
$(x,y),(z,w)\in X\times Y$,
its metric is
\begin{equation}\label{eq:max-product}
(d\boxt e)((x,y),(z,w))=\max\{d(x,z),e(y,w)\}.\end{equation}
For
$n\in\Z_{\ge 1}$,
the corresponding power is
$\MetricSpace{X}{d}^{\boxt n}=\MetricSpace{X^n}{d^{\boxt n}}$,
where
$d^{\boxt n}(x,y)=\max_{0\leq i<n}d(x_i,y_i)$
for
$x,y\in X^n$.

\subsection{Probability measures on compact spaces}
We shall maximize functionals on spaces of probability measures.
On a compact metrizable space
$M$,
denote the Radon probability measures on
$M$
by
$\ProbabilityMeasures(M)$
and equip this space with the weak topology.
Closed sets in
$M$
are compact,
so Billingsley's regularity theorem (\cite[Theorem~1.1]{Billingsley1999}) implies that every Borel probability measure on
$M$
is Radon.
Write
$C(M)$
for the real-valued continuous functions on
$M$.
The \emph{weak topology} is the coarsest topology for which the map
$\mu\mapsto\int_M f\,d\mu$
is continuous for each
$f\in C(M)$.
We use metrizability and compactness in this topology to construct maximizing measures,
and upper semicontinuity of integrals to study the functionals defined by open covers.

\begin{lemma}[{Metrizability of the weak topology, Bogachev, \cite[Theorem~8.3.2]{Bogachev2007II}}]\label{lem:probability-metrizable}
Let
$\MetricSpace{M}{d}$
be a nonempty compact metric space and denote the L\'evy--Prokhorov metric associated with
$d$
by
$\ProkhorovDistance{d}$.
Then the metric topology of
$\MetricSpace{\ProbabilityMeasures(M)}{\ProkhorovDistance{d}}$
is the weak topology.
\end{lemma}

\begin{lemma}[{Weak compactness, Parthasarathy, \cite[Chapter~II, Theorem~6.4]{Parthasarathy2005}}]\label{lem:probability}
Let
$\MetricSpace{M}{d}$
be a nonempty compact metric space.
Then
$\ProbabilityMeasures(M)$
is compact in the weak topology.
\end{lemma}

\begin{lemma}[{Upper semicontinuity of integrals, Bogachev, \cite[Corollary~8.2.5]{Bogachev2007II}}]\label{lem:probability-usc}
Let
$\MetricSpace{M}{d}$
be a nonempty compact metric space and
$f\colon M\to\R$
a bounded upper semicontinuous function.
Then
$\mu\mapsto\int_M f\,d\mu$
is upper semicontinuous on
$\ProbabilityMeasures(M)$.
\end{lemma}

To study mutual information with a reproduction point or a cover label,
recall the definition of relative entropy from the introduction (\cite[Definition~2.1]{PolyanskiyWu2022Draft}).
For probability measures
$\rho,\sigma$
on a measurable space
$(\Omega,\mathcal F)$,
take
$\log$
to be the natural logarithm and set
$0\log 0=0$.
The \emph{relative entropy},
or \emph{Kullback--Leibler divergence},
of
$\rho$
with respect to
$\sigma$
is
\begin{equation}\label{eq:relative-entropy}
\RelativeEntropyFormula.
\end{equation}

If
$\rho\ll\sigma$,
then \eqref{eq:relative-entropy} equals
$\int_\Omega\log w\,d\rho$.
It is the mean log likelihood ratio of
$\rho$
relative to
$\sigma$
under the observation measure
$\rho$
(\cite[Eq.~(2.13)]{PolyanskiyWu2022Draft}).
By Gibbs' inequality (\Cref{thm:gibbs-information}),
$D(\rho\Vert\sigma)\geq0$
with equality precisely when
$\rho=\sigma$.

Let
$(\Omega,\mathcal F,\PP)$
be a probability space,
let
$(S,\mathcal S)$
and
$(T,\mathcal T)$
be measurable spaces,
and let
$X\colon\Omega\to S$
and
$Y\colon\Omega\to T$
be measurable maps.
Their joint measure
$\pi=(X,Y)_*\PP$
on the product measurable space
$(S\times T,\mathcal S\otimes\mathcal T)$
has marginals
$\pi_1=X_*\PP$
and
$\pi_2=Y_*\PP$.
Following Polyanskiy and Wu (\cite[Definition~3.1, p.~37]{PolyanskiyWu2022Draft}),
we define the \emph{mutual information} of
$X$
and
$Y$
by
\begin{equation}\label{eq:mutual-information}
 I(X;Y)=D\bigl((X,Y)_*\PP\Vert(X_*\PP)\otimes(Y_*\PP)\bigr)
       =D(\pi\Vert\pi_1\otimes\pi_2).
\end{equation}
In the notation of the introduction,
$I(X;Y)=I_\pi$.

\subsection{Reconstruction from distance matrices}
To recover the factors,
we map a finite tuple to its distance matrix and push a product measure forward under this map.
Fix an integer
$m\geq2$
and a compact metric space
$\MetricSpace{M}{d}$.
Define the \emph{distance matrix map}
$D_m^{d}\colon M^m\to\R^{\binom m2}$
on
$(z_0,\ldots,z_{m-1})\in M^m$
by
\[
D_m^{d}(z_0,\ldots,z_{m-1})=(d(z_i,z_j))_{0\leq i<j<m}.\]
For
$\mu\in\ProbabilityMeasures(M)$,
denote the pushforward of the product measure
$\mu^{\otimes m}$
under the distance matrix map
$D_m^{d}$
by
\[
 \mathcal L_m(\MetricSpace{M}{d},\mu)=(D_m^{d})_*(\mu^{\otimes m}).\]

On the probability space
$(M^m,\mathcal B(M^m),\mu^{\otimes m})$
let
$Z_i\colon M^m\to M$
be the
$i$th
coordinate projection.
These measurable maps are mutually independent and satisfy
$(Z_i)_*(\mu^{\otimes m})=\mu$.
Greven,
Pfaffelhuber,
and Winter call the pushforward of the infinite product measure under
$(z_i)_{i\in\Z_{\ge 0}}\mapsto(d(z_i,z_j))_{i,j\in\Z_{\ge 0},\,i<j}$
the \emph{distance matrix distribution} (\cite[Definition~2.7]{GrevenPfaffelhuberWinter2009}).
Projection onto the upper triangular entries for the first
$m$
points yields
$\mathcal L_m(\MetricSpace{M}{d},\mu)$.

Gromov uses the entire distance matrix.
Its diagonal entries vanish and it is symmetric,
so the entries above the diagonal determine it.
For
$m=1$
the distance matrix is always the zero matrix.
When both measures have full support,
a measure-preserving isometry of the supports is an isometry of the original spaces.

\begin{lemma}[{Gromov, \cite[{\S\,3\textonehalf.4, p.~120}]{Gromov2007MetricStructures}}]\label{lem:distance-law-support}
Let
$\MetricSpace{M}{d}$
be a nonempty compact metric space and let
$\mu\in\ProbabilityMeasures(M)$.
If
$\supp\mu=M$,
then for every integer
$m\geq2$
we have
\begin{equation}\label{eq:distance-law-support}
\supp\mathcal L_m(\MetricSpace{M}{d},\mu)=D_m^{d}(M^m).
\end{equation}
\end{lemma}

\begin{theorem}[{Gromov's reconstruction theorem, \cite[{\S\,3\textonehalf.5, p.~120}]{Gromov2007MetricStructures}}]\label{lem:reconstruction}
Let
$\MetricSpace{A}{d}$
and
$\MetricSpace{B}{e}$
be nonempty compact metric spaces,
and let
$\alpha\in\ProbabilityMeasures(A)$
and
$\beta\in\ProbabilityMeasures(B)$
have full support.
If
$\mathcal L_m(\MetricSpace{A}{d},\alpha)=\mathcal L_m(\MetricSpace{B}{e},\beta)$
for every integer
$m\geq2$,
then
$\MetricSpace{A}{d}\cong \MetricSpace{B}{e}$.
\end{theorem}

To recover the isometry class alone,
it suffices to know which distance matrices can be realized.
The next theorem allows repeated points.

\begin{theorem}[{Shioya's reconstruction lemma, \cite[Lemma~3.14]{ShioyaMetricMeasure}}]\label{thm:shioya-matrices}
Let
$\MetricSpace{A}{d}$
and
$\MetricSpace{B}{e}$
be nonempty compact metric spaces.
For every integer
$m\geq1$,
denote the set of distance matrices realized in
$A$
by
\[
 \mathcal K_m(A,d)=
 \bigl\{(d(x_i,x_j))_{0\leq i,j<m}\mid (x_0,\ldots,x_{m-1})\in A^m\bigr\},
\]
and define
$\mathcal K_m(B,e)$
in the same way.
If
$\mathcal K_m(A,d)=\mathcal K_m(B,e)$
for every
$m\geq1$,
then
$\MetricSpace{A}{d}\cong\MetricSpace{B}{e}$.
\end{theorem}

Assume that
$\alpha$
has full support on
$A$.
For each integer
$m\geq2$,
\Cref{lem:distance-law-support} identifies the set of upper triangular vectors of matrices in
$\mathcal K_m(A,d)$
with the support of
$\mathcal L_m(\MetricSpace{A}{d},\alpha)$.

For
$m=2$,
the measure
$\mathcal L_2$
is the pushforward
$d_*(\mu^{\otimes2})$
under the distance map
$d\colon M^2\to[0,\infty)$
(Greven,
Pfaffelhuber,
and Winter,
\cite[Definition~2.9(i)]{GrevenPfaffelhuberWinter2009}).
M\'emoli and Needham call the function
$r\mapsto\mathcal L_2(\MetricSpace{M}{d},\mu)([0,r])$,
for
$r\geq0$,
which is the probability that two points have distance at most
$r$,
the \emph{global distance distribution} (\cite[Section~2.2]{MemoliNeedham2022DistanceDistributions}).
This function alone need not determine the isometry class.
Bloom's six-point example (\cite[pp.~378--379]{Bloom1977Piccard}),
in the notation of M\'emoli and Needham (\cite[Example~2.2]{MemoliNeedham2022DistanceDistributions}),
is
\[
A=\{0,1,4,10,12,17\},\qquad B=\{0,1,8,11,13,17\}.
\]
Equip
$A$
and
$B$
with the respective restrictions
$d$
and
$e$
of the real-line metric,
and let
$\alpha,\beta$
be the uniform probability measures.
In each set the positive differences
$1,2,\ldots,13,16,17$
and their negatives occur once each,
and zero occurs six times.
Two finite point sets with the same multiset of differences are called \emph{homometric} (Grimm and Baake,
\cite[Section~2]{GrimmBaake2008}).
Taking absolute values of the differences yields
$\mathcal L_2(\MetricSpace{A}{d},\alpha)=\mathcal L_2(\MetricSpace{B}{e},\beta)$.

In each set the only pair realizing the diameter
$17$
is
$\{0,17\}$.
For an isometry
$u\colon\MetricSpace{A}{d}\to\MetricSpace{B}{e}$,
the value of
$u(0)$
must therefore be either
$0$
or
$17$.
If
$u(0)=0$,
then
$u(4)=4$,
although
$4\notin B$.
If
$u(0)=17$,
then
$u(1)=16$,
although
$16\notin B$.
Thus the two
$\mathcal L_2$
measures agree,
but
$\MetricSpace{A}{d}$
and
$\MetricSpace{B}{e}$
are not isometric.

Let
$n\geq1$
be an integer and let
$\nu$
be a Borel probability measure on
$[0,\infty)^n$.
The function sending each
$t\in[0,\infty)^n$
to
$\int_{[0,\infty)^n}\exp(-\langle t,v\rangle)\,d\nu(v)$
is the \emph{Laplace--Stieltjes transform},
or \emph{Laplace transform},
of
$\nu$.
The following theorem of Lin and Dou determines
$\nu$
from the values of its transform on the positive integer lattice
$\Z_{>0}^n$.
In Section~\ref{sec:general-products} we apply the scalar function
$h$
from the product distance formula to each entry above the diagonal of a distance matrix and push the product measure forward under the resulting map.
We use the theorem to recover this pushforward from its Laplace transform.

\begin{theorem}[{Lin and Dou's uniqueness theorem, \cite[Corollary~1]{LinDou2021Laplace}}]\label{thm:lin-dou-laplace}
Let
$n\geq1$
be an integer and let
$\alpha,\beta$
be Borel probability measures on
$[0,\infty)^n$.
If for every
$k\in\Z_{>0}^n$
we have
\[
 \int_{[0,\infty)^n}\exp(-\langle k,v\rangle)\,d\alpha(v)
 =
 \int_{[0,\infty)^n}\exp(-\langle k,v\rangle)\,d\beta(v),
\]
then
$\alpha=\beta$.
\end{theorem}

\subsection{Mutual information inequalities and the chain rule}
In Section~\ref{sec:information} we form a cover label from an input point and compare the information carried by the label.
To compute the increase in information when two input measures are mixed,
we derive \eqref{eq:mixture-chain} from the chain rule (\Cref{prop:cover-mixture-limit,cor:cover-separated-mixture}).
A \emph{standard Borel space} is a measurable space measurably isomorphic to a complete separable metric space
$\MetricSpace{S}{d}$
equipped with its Borel sets.
Compact metrizable spaces and finite discrete spaces with their Borel sets have this property.

\begin{theorem}[{Data processing inequality, Polyanskiy and Wu, \cite[Theorem~3.7(c)(i)]{PolyanskiyWu2022Draft}}]\label{thm:information-processing}
Let
$X,Y,Z$
be measurable maps from a probability space
$(\Omega,\mathcal F,\PP)$
to standard Borel spaces.
If
$X$
and
$Z$
are conditionally independent given
$Y$,
then
$I(X;Z)\leq I(X;Y)$.
\end{theorem}

In particular,
if
$Z$
is a measurable function of
$Y$,
then
$Y$
determines
$Z$
and \Cref{thm:information-processing} applies.
When one label describes two independent inputs,
the mutual information between the label and the pair has the following lower bound.

\begin{theorem}[{Tensorization of mutual information, Polyanskiy and Wu, \cite[Theorem~6.1(2), Eq.~(6.2), pp.~78--79]{PolyanskiyWu2022Draft}}]\label{thm:information-tensorization}
Let
$Z,W,U$
be measurable maps from a common probability space
$(\Omega,\mathcal F,\PP)$
to standard Borel spaces.
If
$(Z,W)_*\PP=(Z_*\PP)\otimes(W_*\PP)$,
then
\[
 I((Z,W);U)\geq I(Z;U)+I(W;U).
\]
\end{theorem}

For three measurable maps,
the next definition describes how much information two of them share once the value of the third is known.

\begin{definition}[{Conditional mutual information, \cite[Definition~3.6]{PolyanskiyWu2022Draft}}]\label{def:conditional-mutual-information}
Let
$X,Y,W$
be measurable maps on a probability space
$(\Omega,\mathcal F,\PP)$
with values in standard Borel spaces.
Let
$w\mapsto\pi_w$
be a regular conditional probability for
$(X,Y)$
given
$W$,
and denote the marginals of
$\pi_w$
by
$\alpha_w,\beta_w$.
The \emph{conditional mutual information} of
$X$
and
$Y$
given
$W$
is
\[
 I(X;Y\mid W)=\int D(\pi_w\Vert\alpha_w\otimes\beta_w)\,d(W_*\PP)(w).
\]
\end{definition}

\begin{theorem}[{Kolmogorov's chain rule, proof by Polyanskiy and Wu, \cite[Theorem~3.7(b)]{PolyanskiyWu2022Draft}}]\label{thm:information-chain}
For measurable maps
$X,Y,Z$
from a common probability space to standard Borel spaces,
we have
\[
 I((X,Y);Z)=I(X;Z)+I(Y;Z\mid X).
\]
\end{theorem}

Let
$E,Z,S$
be measurable maps on a common probability space
$(\Omega,\mathcal F,\PP)$,
with
$E$
taking values in
$\{0,1\}$
and
$Z,S$
taking values in standard Borel spaces.
Assume that
$\theta_i=\PP(E=i)>0$,
and denote the mutual information under the probability measure conditioned on
$\{E=i\}$
by
$I(Z;S\mid E=i)$.
If
$E$
and
$S$
are conditionally independent given
$Z$,
then
\begin{equation}\label{eq:mixture-chain}
 I(Z;S)=I(E;S)+\sum_{i=0}^1\theta_i I(Z;S\mid E=i).
\end{equation}
\begin{proof}[Proof of \Cref{eq:mixture-chain}]
By \Cref{thm:information-chain},
$I((E,Z);S)$
equals both
$I(Z;S)+I(E;S\mid Z)$
and
$I(E;S)+I(Z;S\mid E)$.
Conditional independence yields
$I(E;S\mid Z)=0$,
and \Cref{def:conditional-mutual-information} yields
$I(Z;S\mid E)=\sum_{i=0}^1\theta_i I(Z;S\mid E=i)$.
The identity follows.
\end{proof}

Applied to a joint measure and the product of its marginals,
the next theorem bounds the lower limit of the mutual information along a weakly convergent sequence of joint measures (\Cref{cor:cost-information-limit,prop:cover-mixture-limit}).

\begin{theorem}[{Csisz\'ar's lower semicontinuity of relative entropy, \cite[Lemma~2.2, p.~65]{Csiszar1974Extremum}}]\label{thm:csiszar-relative-entropy-lsc}
Let
$\MetricSpace{X}{d}$
be a metric space.
Let
$\rho,\sigma$
and the terms of two sequences
$\{\rho_n\}_{n\in\Z_{\ge 0}}$
and
$\{\sigma_n\}_{n\in\Z_{\ge 0}}$
be Borel probability measures on
$X$.
If
$\rho_n$
converges weakly to
$\rho$
and
$\sigma_n$
converges weakly to
$\sigma$,
then
\[
 D(\rho\Vert\sigma)\leq\liminf_{n\to\infty}D(\rho_n\Vert\sigma_n).
\]
\end{theorem}

We use the next inequality to quantify strict concavity of cover information at small
$r$
in terms of total variation (\Cref{lem:strict-information}).

\begin{theorem}[{Pinsker's inequality, proof by Polyanskiy and Wu, \cite[Theorem~7.9, Eq.~(7.25), p.~98]{PolyanskiyWu2022Draft}}]\label{thm:pinsker}
For probability measures
$P,Q$
on
$(S,\mathcal S)$
define their \emph{total variation distance} by
$\operatorname{TV}(P,Q)=\sup_{B\in\mathcal S}|P(B)-Q(B)|$.
Then,
with natural logarithms,
the relative entropy satisfies
\[
 D(P\Vert Q)\geq 2\operatorname{TV}(P,Q)^2 .
\]
\end{theorem}

As the allowed mean distortion
$\Delta$
decreases to zero,
the rate--distortion function has the following right continuity.
We state the case of a compact input space.

\begin{theorem}[{Right continuity of the rate--distortion function at zero, Csisz\'ar, \cite[Theorem~2.2, Eq.~(2.18), pp.~65--66]{Csiszar1974Extremum}}]\label{thm:csiszar-zero-distortion-limit}
Let
$\MetricSpace{X}{d}$
and
$\MetricSpace{Y}{e}$
be nonempty compact metric spaces and let
$\mu\in\ProbabilityMeasures(X)$.
Assume that
$c\colon X\times Y\to[0,\infty)$
is continuous in the product topology and satisfies
$\min_{y\in Y}c(x,y)=0$
for every
$x\in X$.
Then,
in the extended real numbers,
\[
 \lim_{\Delta\downarrow0}R_{\mu,c}(\Delta)=R_{\mu,c}(0).
\]
\end{theorem}

\subsection{Pushforwards under coordinatewise maps}
Part I takes Laplace transforms of pairwise semi-metric values.
Part II takes the probability that each pairwise distance satisfies a prescribed threshold.
In both cases we use the following lemma for maps preserving the pairwise values.

\begin{lemma}\label{lem:sample-array-pushforward}
Let
$A,B$
be compact metrizable spaces,
let
$u\colon A\to B$
be Borel measurable,
let
$\alpha\in\ProbabilityMeasures(A)$,
and set
$\beta=u_*\alpha$.
Let
$a\colon A^2\to[0,\infty)$
and
$b\colon B^2\to[0,\infty)$
be Borel measurable.
For an integer
$m\geq2$
define
$P_a\colon A^m\to[0,\infty)^{\binom m2}$
by
$P_a(x)=(a(x_i,x_j))_{0\leq i<j<m}$
and define
$P_b$
in the same way.
If
$b(u(x),u(y))=a(x,y)$
for all
$x,y\in A$,
then
\[
 (P_a)_*(\alpha^{\otimes m})=(P_b)_*(\beta^{\otimes m}).
\]
\end{lemma}
\begin{proof}
Consider the coordinatewise map
$u^{\times m}\colon A^m\to B^m$.
On each tuple it satisfies
$u^{\times m}(x_0,\ldots,x_{m-1})=(u(x_0),\allowbreak\ldots,u(x_{m-1}))$.
For Borel sets
$E_0,\ldots,E_{m-1}$
in
$B$
we have
\[
 (u^{\times m})_*(\alpha^{\otimes m})\!\left(\prod_{i=0}^{m-1}E_i\right)
 =\prod_{i=0}^{m-1}\alpha(u^{-1}(E_i))=\prod_{i=0}^{m-1}\beta(E_i),
\]
so uniqueness of product measures yields
$(u^{\times m})_*(\alpha^{\otimes m})=\beta^{\otimes m}$.
By hypothesis
$P_a=P_b\circ u^{\times m}$.
Pushing both sides of the measure identity forward by
$P_b$
proves the assertion.
\end{proof}
\clearpage
\part{Sums of continuous semi-metrics and transformed product distances}\label{part:additive}
\begin{quote}
\small
\noindent\textbf{Overview.} Let $h,\psi$ be continuous strictly increasing functions vanishing at zero. Apply $\psi$ to the sum of the continuous semi-metrics obtained by applying $h$ to the coordinate distances. Assume that this formula defines metrics on the two products being compared. For nonempty compact metric spaces we prove that a common factor cancels from a binary product. For every integer $n\geq2$, isometric $n$th powers have isometric base spaces when the power is defined directly from the $n$ coordinate distances. For $n=2$ and the Euclidean product metric ($p=2$), the result answers Ulam's square problem affirmatively for compact metric spaces. On any prescribed at most countable family, we choose a common sequence of scales. From the rate--distortion functionals at these scales we obtain on each space a unique maximizing measure of full support. Bijections preserving the semi-metrics transport the measures, and the measure on a product with the sum semi-metric is the product of the factor measures. The Laplace transform of the pushforward under the semi-metric matrix map is multiplicative for this product. The proof applies to $\ell^p$ products for finite $p\geq1$ and to products defined by metrical functions without a homogeneity assumption.

\end{quote}
\section{Introduction to Part I}\label{sec:intro-additive}
For coordinate distances
$s,t$,
put
$a=h(s)$
and
$b=h(t)$.
The product distance is
$\psi(a+b)$.
For every
$\lambda>0$,
the exponential kernel
$\exp(-\lambda(a+b))$
factors as
$\exp(-\lambda a)\exp(-\lambda b)$.
We use this formula to cancel a common factor and to recover a space from a finite power.

\subsection*{Main results and their scope}

As in \eqref{eq:general-product},
write
$d\times_F e$
for the function obtained by combining the coordinate distances of
$\MetricSpace{X}{d}$
and
$\MetricSpace{Y}{e}$
by
$F$.
If both factors are compact and
$F$
is continuous,
then whenever
$d\times_F e$
is a metric it induces the product topology (\Cref{lem:product-topology}).
We impose no triangle inequality on the transformed function
$h\circ d$.

\begin{theorem}\label{thm:general-cancellation}
Let
$h,\psi\colon[0,\infty)\to[0,\infty)$
be continuous strictly increasing functions satisfying
$h(0)=\psi(0)=0$.
For
$s,t\geq0$,
set
\[
F(s,t)=\psi(h(s)+h(t)).
\]
Let
$\MetricSpace{X}{d}$,
$\MetricSpace{Y}{e}$,
and
$\MetricSpace{K}{\rho}$
be nonempty compact metric spaces.
Assume that
$d\times_F\rho$
and
$e\times_F\rho$
are metrics on
$X\times K$
and
$Y\times K$,
respectively.
If
$\MetricSpace{X\times K}{d\times_F \rho}\cong \MetricSpace{Y\times K}{e\times_F \rho}$,
then
$\MetricSpace{X}{d}\cong \MetricSpace{Y}{e}$.
\end{theorem}

\begin{theorem}\label{prop:general-roots}
Let
$n\geq2$
be an integer and let
$h,\psi\colon[0,\infty)\to[0,\infty)$
be continuous strictly increasing functions satisfying
$h(0)=\psi(0)=0$.
For
$s_0,\ldots,s_{n-1}\geq0$
define
\[
F_n(s_0,\ldots,s_{n-1})=\psi\left(\sum_{i=0}^{n-1}h(s_i)\right).
\]
Let
$\MetricSpace{X}{d}$
and
$\MetricSpace{Y}{e}$
be nonempty compact metric spaces.
Assume that
$d_{F_n}$
and
$e_{F_n}$
in \Cref{def:metric-product} are metrics on
$X^n$
and
$Y^n$,
respectively.
If
$\MetricSpace{X^n}{d_{F_n}}\cong\MetricSpace{Y^n}{e_{F_n}}$,
then
$\MetricSpace{X}{d}\cong\MetricSpace{Y}{e}$.
\end{theorem}

When
$n=2$
we have
$F_2=F$,
so the square determines the isometry class of the original space (\Cref{thm:general-square}).
In particular,
$h(s)=s^2$
and
$\psi(t)=\sqrt t$
yield an affirmative answer to Ulam's square problem for Euclidean products of compact metric spaces.
For
$n\geq3$
we again define
$F_n$
directly from all coordinate distances.
We require no associativity of the binary operation
$F$.
We prove both theorems in Section~\ref{sec:general-products}.

Both theorems require the metric axioms only on the two products being compared.
For example,
take
$h(s)=s^2$
and
$\psi(t)=t$.
The square of an ultrametric is an ultrametric,
so adding the squares of the coordinate ultrametrics defines a product metric.
Both theorems therefore apply to compact ultrametric spaces.
To see the role of the hypothesis,
equip
$X=\{0,1,2\}$
with the metric
$d(x,y)=|x-y|$.
Identifying the product of
$\MetricSpace{X}{d}$
and the one-point space
$\MetricSpace{\{\ast\}}{0}$
with
$X$
identifies
$d\times_F 0$
with
$d^2$.
In this case
$d(0,2)^2=4>1+1=d(0,1)^2+d(1,2)^2$.

With
$h(t)=t^p$
and
$\psi(t)=t^{1/p}$,
both theorems apply to
$\ell^p$
products for
$1\leq p<\infty$.

A \emph{metrical function} in the sense of Avgustinovich and Fon-Der-Flaass is normalized on the axes,
strictly increasing in each coordinate,
subadditive,
symmetric,
and associative (\cite[Definition~2]{Avgustinovich2000}).
We state the conditions in \Cref{def:metrical}.
Normalization,
monotonicity,
and subadditivity imply continuity of
$F$
(\Cref{lem:metrical-continuity}).
Continuity,
strict monotonicity,
and associativity are the hypotheses of Acz\'el's representation theorem (\cite[p.~59]{Aczel1948}).
In \Cref{lem:metrical-generator} we construct a strictly increasing homeomorphism
$h$
of the half-line satisfying
$h(0)=0$
and prove
$F(s,t)=h^{-1}(h(s)+h(t))$.
Hence \Cref{thm:general-cancellation} and \Cref{prop:general-roots} imply compact cancellation and uniqueness of finite roots for every metrical function,
without a homogeneity assumption (\Cref{cor:metrical-cancellation,cor:metrical-roots}).
Avgustinovich and Fon-Der-Flaass showed that a chosen point of a finite metric space determines a unique finest factorization through that point (\cite[Theorem~2]{Avgustinovich2000}).

\subsection*{Relation to earlier work}
For complete separable metric spaces equipped with probability measures of full support,
Evans and Molchanov proved cancellation (\cite[Proposition~3.6(a)]{EvansMolchanov2014}) and unique decomposition into irreducible factors (\cite[Theorem~5.5]{EvansMolchanov2014}) for the sum metric and product measure.
Their isometries preserve the measures specified as part of the spaces.
Here we start with the finite family of spaces involved in cancellation and construct maximizing measures compatible with products formed by summing the transformed semi-metrics.
When the semi-metric
$c_M$
is a metric and the measure has full support,
the Laplace semicharacters used in reconstruction agree with those of Evans and Molchanov (\cite[Definition~3.1]{EvansMolchanov2014}).

For
$\ell^2$
products of proper metric spaces,
Lytchak proved uniqueness of finite roots (\cite[Theorem~A]{Lytchak2026}) and a decomposition into a Euclidean factor and pointed irreducible factors (\cite[Theorem~D]{Lytchak2026}).
We choose measures transported by bijections that preserve sums of continuous semi-metrics,
and apply this construction to the general expression
$\psi(h(s)+h(t))$.
Since
$\psi$
is injective,
an isometry for the product distances also preserves the sum of the transformed coordinate distances.

\subsection*{Selection of measures by rate and distortion}
Let
$\boldsymbol{M}=(M,c_M)$
be a compact space with a continuous semi-metric.
Fix an input measure
$\mu\in\ProbabilityMeasures(M)$
and take a probability measure
$\pi$
on
$M\times M$
with first marginal
$\mu$.
The measurable coordinate projections
$Z(z,\hat z)=z$
and
$\widehat Z(z,\hat z)=\hat z$
on
$(M\times M,\mathcal B(M\times M),\pi)$
represent the input and its reproduction.
Reproducing
$z$
by
$\hat z$
incurs distortion
$c_M(z,\hat z)$.
If
$\pi_2$
is the second marginal of
$\pi$,
the mean distortion is
$\int_{M\times M}c_M\,d\pi$
and the information about the input retained by the reproduction is
$I(Z;\widehat Z)=D(\pi\Vert\mu\otimes\pi_2)$.
The rate--distortion function
$R_{\mu,c_M}(\Delta)$
in Section~\ref{sec:introduction} takes the infimum of mutual information over joint measures of mean distortion at most
$\Delta$.
Here we fix
$\lambda>0$
and use the minimum of mutual information plus
$\lambda$
times mean distortion (\Cref{prop:rate-distortion}).
\begin{equation}\label{eq:intro-rate-distortion}
\RateDistortionValue{\lambda}(\boldsymbol{M},\mu)
=\min_{\substack{\pi\in\ProbabilityMeasures(M\times M)\\(\operatorname{pr}_1)_*\pi=\mu}}
\left\{D(\pi\Vert\mu\otimes\pi_2)+\lambda\int_{M\times M}c_M\,d\pi\right\}.
\end{equation}
The reproduction measure
$\pi_2$
on the right also varies.
A larger coefficient
$\lambda$
places greater weight on mean distortion in the objective.
This is the Lagrangian formulation of rate--distortion theory (for finite alphabets see \cite[Eq.~(1.2)]{ChenEtAl2024RateDistortion}).
On a metric space
$\MetricSpace{M}{d}$
we may use the transformed value
$c_M=h\circ d$
as the distortion between each pair of points.

Write
$C(M,(0,1])$
for the continuous functions from
$M$
to
$(0,1]$.
The operator
$K^M_\lambda\colon\ProbabilityMeasures(M)\to C(M,(0,1])$
sends a candidate reproduction measure
$q$
to the function
$K^M_\lambda[q]\colon M\to(0,1]$.
Its value at
$x\in M$
and its negative logarithm are
\[
K^M_\lambda[q](x)=\int_M \exp(-\lambda c_M(x,y))\,dq(y),\qquad
f^M_{\lambda,q}(x)=-\log K^M_\lambda[q](x).
\]
For a fixed input measure
$\mu$
and coefficient
$\lambda$,
the minimum of
$J^M_\lambda(\mu,q)=\int_M f^M_{\lambda,q}(x)\,d\mu(x)$
over reproduction measures
$q$
is
$\RateDistortionValue{\lambda}(\boldsymbol{M},\mu)$.
Given a minimizing measure
$q$,
let
$\pi$
be the coupling provided by \Cref{lem:cost-optimizer} and \Cref{cor:cost-variational-minimizer}.
We may choose the conditional probability of the reproduction given
$Z=x$
so that,
for every Borel set
$B\subseteq M$,
\[
\pi(\widehat Z\in B\mid Z=x)
=\int_B\frac{\exp(-\lambda c_M(x,y))}{K^M_\lambda[q](x)}\,dq(y).
\]
Moreover,
$\widehat Z_*\pi=q$.
On the product
$\boldsymbol{A}\times\boldsymbol{B}$
of
$\boldsymbol{A}=(A,c_A)$
and
$\boldsymbol{B}=(B,c_B)$
with sum semi-metric
$c_{A\times B}$,
the exponential similarity kernel in this formula factors into the kernels on the factors.
For a joint measure
$\nu$
on
$A\times B$
with respective marginals
$\alpha,\beta$,
this factorization yields
\[
\RateDistortionValue{\lambda}(\boldsymbol{A}\times\boldsymbol{B},\nu)
\leq \RateDistortionValue{\lambda}(\boldsymbol{A},\alpha)+\RateDistortionValue{\lambda}(\boldsymbol{B},\beta)
\]
by \Cref{lem:cost-tensor}.
For input measure
$\alpha\otimes\beta$
the coordinates are independent,
so tensorization of mutual information yields the reverse inequality (\Cref{thm:information-tensorization,lem:cost-tensor-additivity}).
This equality and the upper bound for arbitrary couplings show that the product of input measures maximizing
$\RateDistortionValue{\lambda}$
on the separate factors also maximizes
$\RateDistortionValue{\lambda}$
on the product.

To select an input measure,
we add the minima at several scales and maximize the sum over input measures.
For the prescribed factors and their finite ordered products,
take a common sequence
$\{\lambda_j\}_{j\geq0}$
with
$\lambda_j\to\infty$.
Define the following functional of the input measure
$\mu$.
\[
\Psi_{\boldsymbol{M}}(\mu)=\sum_{j=0}^\infty\frac{\RateDistortionValue{\lambda_j}(\boldsymbol{M},\mu)}{\lambda_j}.
\]
Since
$\RateDistortionValue{\lambda}(\boldsymbol{M},\mu)/\lambda$
converges to
$0$
uniformly in
$\mu$,
we can ensure uniform convergence of the series by making
$\lambda_j$
increase sufficiently fast.
Given two distinct input measures,
for all sufficiently large
$\lambda$
the functional
$\RateDistortionValue{\lambda}(\boldsymbol{M},\cdot)$
satisfies the strict concavity inequality for their mixture at every weight
$0<t<1$
(\Cref{lem:cost-strictness}).
Each term of
$\Psi_{\boldsymbol{M}}$
is concave.
Since
$\lambda_j\to\infty$,
some term of positive weight
$1/\lambda_j$
satisfies the strict inequality.
Thus
$\Psi_{\boldsymbol{M}}$
is strictly concave (\Cref{lem:cost-series-strict}).
The continuous functional
$\Psi_{\boldsymbol{M}}$
attains its maximum on the compact space
$\ProbabilityMeasures(M)$.
Once the scales are fixed as above,
strict concavity ensures that there is a unique input measure maximizing
$\Psi_{\boldsymbol{M}}$.
Denote it by
$\mu_{\boldsymbol{M}}$.

If
$z$
lies outside the support,
there is a neighborhood
$V$
of
$z$
such that at every sufficiently large scale every optimal reproduction measure
$q$
satisfies
$q(V)=0$
(\Cref{lem:cost-localization}).
In \Cref{lem:cost-maximizer-support} we show that adding a small input mass at
$z$
then increases
$\Psi_{\boldsymbol{M}}$.
This contradicts maximality,
so
$\mu_{\boldsymbol{M}}$
has full support.

Summing the product inequalities for
$\RateDistortionValue{\lambda_j}$
yields
\[
\Psi_{\boldsymbol{A}\times\boldsymbol{B}}(\nu)
\leq\Psi_{\boldsymbol{A}}(\alpha)+\Psi_{\boldsymbol{B}}(\beta)
\leq\Psi_{\boldsymbol{A}}(\mu_{\boldsymbol{A}})+\Psi_{\boldsymbol{B}}(\mu_{\boldsymbol{B}})
=\Psi_{\boldsymbol{A}\times\boldsymbol{B}}(\mu_{\boldsymbol{A}}\otimes\mu_{\boldsymbol{B}}).
\]
Uniqueness implies
$\mu_{\boldsymbol{A}\times\boldsymbol{B}}=\mu_{\boldsymbol{A}}\otimes\mu_{\boldsymbol{B}}$
and also shows that bijections preserving the semi-metric transport the maximizing measures (\Cref{prop:cost-compatible-measures}).

\subsection*{Cancellation and reconstruction by Laplace semicharacters}
Take the isometry
$u\colon \MetricSpace{X\times K}{d\times_F \rho}\to \MetricSpace{Y\times K}{e\times_F \rho}$
in \Cref{thm:general-cancellation}.
By injectivity of
$\psi$,
$u$
preserves the sum of the semi-metrics obtained by applying
$h$
to the factor metrics.
With
$\boldsymbol{X}=(X,h\circ d)$,
$\boldsymbol{Y}=(Y,h\circ e)$,
and
$\boldsymbol{K}=(K,h\circ\rho)$,
the selected measures satisfy
$u_*(\mu_{\boldsymbol{X}}\otimes\mu_{\boldsymbol{K}})=\mu_{\boldsymbol{Y}}\otimes\mu_{\boldsymbol{K}}$.
For an integer
$m\geq2$
and a parameter vector
$t=(t_{ij})_{0\leq i<j<m}\in[0,\infty)^{\binom m2}$,
put
\[
L_t(\boldsymbol{M},\mu)=\int_{M^m}\exp\left(-\sum_{0\leq i<j<m}t_{ij}c_M(z_i,z_j)\right)
\,d\mu^{\otimes m}(z_0,\ldots,z_{m-1}).
\]
The semi-metric matrix on a product is the sum of the coordinate matrices,
so
$L_t$
is multiplicative for product measures.
Since
$u$
preserves the semi-metric and the measure,
\[
L_t(\boldsymbol{X},\mu_{\boldsymbol{X}})L_t(\boldsymbol{K},\mu_{\boldsymbol{K}})=L_t(\boldsymbol{Y},\mu_{\boldsymbol{Y}})L_t(\boldsymbol{K},\mu_{\boldsymbol{K}}).
\]
Since
$L_t(\boldsymbol{K},\mu_{\boldsymbol{K}})>0$,
we obtain
$L_t(\boldsymbol{X},\mu_{\boldsymbol{X}})=L_t(\boldsymbol{Y},\mu_{\boldsymbol{Y}})$.
In the same way an isometry between powers yields
$L_t(\boldsymbol{X},\mu_{\boldsymbol{X}})^n=L_t(\boldsymbol{Y},\mu_{\boldsymbol{Y}})^n$,
from which we take positive
$n$th
roots.
The values of the Laplace transform on the positive integer lattice determine the pushforward under the semi-metric matrix map (\Cref{lem:cost-laplace-reconstruction}).
Every transformed distance lies in the image of
$h$.
Pushing this measure forward by the map that applies
$h^{-1}$
on that image to each entry recovers the measure induced by the original distance matrix map.
Full support and \Cref{lem:reconstruction} imply
$\MetricSpace{X}{d}\cong \MetricSpace{Y}{e}$.

\subsection*{Organization of Part I}
Section~\ref{sec:cost-information} introduces the rate--distortion functional and proves the estimates needed for its optimization.
Section~\ref{sec:cost-measures} uses the multiscale rate--distortion functional to construct a product-compatible system of maximizing measures.
Section~\ref{sec:general-products} proves cancellation and reconstruction using Laplace semicharacters and applies the results to metrical functions and to
$\ell^p$
products with
$1\leq p<\infty$.
\section{The rate--distortion functional for continuous semi-metrics}\label{sec:cost-information}
In Section~\ref{sec:cost-measures} we shall select an input measure
$\mu_{\boldsymbol{M}}$
on each space
$\boldsymbol{M}=(M,c_M)$
by maximizing the sum of the values
$\RateDistortionValue{\lambda_j}(\boldsymbol{M},\mu)/\lambda_j$
over scales
$\lambda_j$.
Here we prove the single-scale estimates needed for this choice.
For a fixed input measure
$\mu$,
minimization over an auxiliary measure
$q$
yields an optimal reproduction measure and a coupling with that second marginal.
As
$\lambda$
increases,
the mean distortion of the coupling tends to zero.
For two fixed distinct input measures we use this limit to prove that,
for sufficiently large
$\lambda$,
$\RateDistortionValue{\lambda}(\boldsymbol{M},\cdot)$
satisfies the strict concavity inequality (\Cref{lem:cost-strictness}).
This implies uniqueness of the maximizing measure in the next section.
For
$z\notin\supp\mu$
and
$\mu_t=(1-t)\mu+t\delta_z$,
we estimate the right derivative at
$t=0$
of
$\RateDistortionValue{\lambda}(\boldsymbol{M},\mu_t)-(1-t)\RateDistortionValue{\lambda}(\boldsymbol{M},\mu)$
(\Cref{cor:cost-off-support,lem:cost-insertion}).
This lower bound will imply that the maximizing measure has full support.

\subsection{Continuous semi-metrics and their products}
In the cancellation proof we add two transformed distance functions on a product.
The transformation can destroy the triangle inequality,
so we specify the topology and the values assigned to pairs of points separately.

\begin{definition}[Continuous semi-metrics]\label{def:cost-space}
A \emph{continuous semi-metric} on a nonempty compact metrizable space
$M$
is a continuous function
$c_M\colon M\times M\to[0,\infty)$
such that for every
$x,y\in M$
we have
\[
c_M(x,y)=c_M(y,x),\qquad c_M(x,y)=0\ \Longleftrightarrow\ x=y.
\]
We call the pair
$\boldsymbol{M}=(M,c_M)$
a \emph{compact space with a continuous semi-metric}.
We impose no triangle inequality.
For two such spaces
$(A,c_A)$
and
$(B,c_B)$,
equip
$A\times B$
with the product topology and define its continuous semi-metric
$c_{A\times B}$,
for two points
$(x,y),(z,w)\in A\times B$,
by
\begin{equation}\label{eq:sum-cost}
c_{A\times B}((x,y),(z,w))=c_A(x,z)+c_B(y,w).\end{equation}
For
$\boldsymbol{A}=(A,c_A)$
and
$\boldsymbol{B}=(B,c_B)$
write
$\boldsymbol{A}\times\boldsymbol{B}=(A\times B,c_{A\times B})$
for this product.
Given a bijection
$u\colon A\to B$,
we say that
$u$
\emph{preserves the semi-metrics} if
$c_B(u(x),u(y))=c_A(x,y)$
for all
$x,y\in A$.
\end{definition}

In our terminology a pseudometric satisfies the triangle inequality.
For example,
if
$\MetricSpace{M}{d}$
is a compact metric space and
$h\colon[0,\infty)\to[0,\infty)$
is continuous and strictly increasing with
$h(0)=0$,
then
$c_M=h\circ d$
is a continuous semi-metric.
Taking
$h(t)=t^p$
with
$p>1$
need not produce a metric.
Neighborhoods and weak convergence refer to the specified compact topology on
$M$.
When a distance estimate requires a compatible metric,
we choose an auxiliary metric
$\rho$.
The next lemma allows us to transport Borel probability measures by semi-metric-preserving bijections.

\begin{lemma}\label{lem:cost-homeomorphism}
Let
$(M,c_M)$
and
$(N,c_N)$
be compact spaces with continuous semi-metrics and let
$u\colon M\to N$
be a bijection.
If
$u$
preserves the semi-metric,
then
$u$
is a homeomorphism.
\end{lemma}
\begin{proof}
Let
$\{x_j\}_{j\in\Z_{\ge 0}}$
be a sequence converging to
$x\in M$.
Then
\[
c_N(u(x_j),u(x))=c_M(x_j,x)\to0.\]
For any subsequence with
$u(x_{j_k})\to y$,
continuity of
$c_N$
implies
\[
c_N(y,u(x))=\lim_{k\to\infty}c_N(u(x_{j_k}),u(x))=0,
\]
so the zero set of the semi-metric forces
$y=u(x)$.
Since
$N$
is compact metrizable,
each subsequence of
$\{u(x_j)\}_{j\in\Z_{\ge 0}}$
has a convergent subsequence.
Its limit must be
$u(x)$,
hence
$u(x_j)\to u(x)$.
Thus
$u$
is a continuous bijection from a compact space to a Hausdorff space and is a homeomorphism.
\end{proof}

\subsection{The exponential kernel and continuity of the optimal value}
If the minimum over reproduction measures
$q$
depends continuously on the input measure
$\mu$,
compactness also yields a maximum over
$\mu$.
We first establish continuity in both arguments of the objective before minimization.

Fix a compact space
$\boldsymbol{M}=(M,c_M)$
with a continuous semi-metric and fix
$\lambda>0$.
Define the \emph{exponential similarity kernel}
$k^M_\lambda\colon M\times M\to(0,1]$
for
$x,y\in M$
by
\begin{equation}\label{eq:cost-kernel}
k^M_\lambda(x,y)=\exp(-\lambda c_M(x,y)).\end{equation}
Write
$C(M,(0,1])$
for the continuous functions from
$M$
to
$(0,1]$.
Define the integral operator
\[
 K^M_\lambda\colon\ProbabilityMeasures(M)\to C(M,(0,1]),\qquad
 q\mapsto K^M_\lambda[q]
\]
and the function
$f^M_{\lambda,q}\colon M\to[0,\infty)$
by setting,
for
$q\in\ProbabilityMeasures(M)$
and
$x\in M$,
\begin{equation}\label{eq:cost-kernel-integral}
K^M_\lambda[q](x)=\int_M k^M_\lambda(x,y)\,dq(y),
\qquad f^M_{\lambda,q}(x)=-\log K^M_\lambda[q](x).\end{equation}
Thus
$K^M_\lambda[q]$
is the continuous function obtained by averaging
$k^M_\lambda$
in its second variable against
$q$,
and
$f^M_{\lambda,q}$
is its negative logarithm.
The space
$M$
is compact Hausdorff,
and
$k^M_\lambda$
is a continuous nonnegative kernel with
$k^M_\lambda(x,x)=1$.
It is therefore a similarity kernel in the sense of Leinster and Roff (\cite[Definition~3.1]{LeinsterRoff2021}).
For this kernel,
$K^M_\lambda[q]$
is the \emph{typicality function} of
$q$
(\cite[Definition~3.4]{LeinsterRoff2021}).
For
$\mu,q\in\ProbabilityMeasures(M)$
put
\begin{equation}\label{eq:cost-objective}
J^M_\lambda(\mu,q)=\int_M f^M_{\lambda,q}(x)\,d\mu(x).\end{equation}
For a fixed input measure
$\mu$,
minimize this mean over the auxiliary measure
$q$.
For
$\mu\in\ProbabilityMeasures(M)$
define
\begin{equation}\label{eq:cost-functional}
\RateDistortionValue{\lambda}(\boldsymbol{M},\mu)=\min_{q\in\ProbabilityMeasures(M)}J^M_\lambda(\mu,q).\end{equation}
For fixed
$\lambda$
we call the function
$\mu\mapsto\RateDistortionValue{\lambda}(\boldsymbol{M},\mu)$
of the input measure the \emph{rate--distortion functional}.
By \Cref{prop:rate-distortion} its value is the minimum over couplings of mutual information plus
$\lambda$
times mean distortion.
This sum is the rate--distortion Lagrangian (for finite sets see \cite[Eq.~(1.2)]{ChenEtAl2024RateDistortion}).
Finally put
\begin{equation}\label{eq:cost-maximal-value}
b_{\boldsymbol{M}}(\lambda)=\max_{\mu\in\ProbabilityMeasures(M)}\RateDistortionValue{\lambda}(\boldsymbol{M},\mu).\end{equation}
This is the maximum of the rate--distortion functional over input measures.
We prove existence of the minimum in \Cref{lem:cost-minimum} and of the maximum in \Cref{lem:cost-maximum}.
The auxiliary measure
$q$
ranges over all of
$\ProbabilityMeasures(M)$,
without a support restriction
$\supp q\subseteq\supp\mu$.

To vary the input and reproduction measures together,
we use two continuity results concerning the typicality function and integration.

\begin{theorem}[{Continuity of the typicality function, Leinster and Roff, \cite[Lemma~3.7]{LeinsterRoff2021}}]\label{thm:lr-typicality}
Let
$S$
be a nonempty compact Hausdorff space and let
$\ProbabilityMeasures(S)$
denote the Radon probability measures on
$S$.
Assume that
$k\colon S\times S\to[0,\infty)$
is continuous and
$k(x,x)>0$
for every
$x\in S$.
Then the map sending
$q\in\ProbabilityMeasures(S)$
to
$x\mapsto\int_S k(x,y)\,dq(y)$
is continuous from the weak topology on
$\ProbabilityMeasures(S)$
to the uniform norm topology on
$C(S)$.
\end{theorem}

\begin{theorem}[{Continuity of the integration map, Leinster and Roff, \cite[Lemma~2.3(ii)]{LeinsterRoff2021}}]\label{thm:lr-integral-pairing}
Let
$S$
be a compact Hausdorff space and
$Q$
a weak-star closed subset of the finite signed Radon measures on
$S$.
Assume that
$\sup_{\eta\in Q}|\eta|(S)<\infty$.
Equip
$C(S)$
with the uniform norm topology and
$Q$
with the weak-star topology.
Then the integration map
\[
 C(S)\times Q\to\R,\qquad (f,\eta)\mapsto\int_S f\,d\eta
\]
is continuous in the product topology on
$C(S)\times Q$.
\end{theorem}

\begin{lemma}\label{lem:cost-continuity}
Let
$\boldsymbol{M}=(M,c_M)$
be a compact space with a continuous semi-metric and let
$\lambda>0$.
Equip
$\ProbabilityMeasures(M)$
with the weak topology.
Then the function
$J^M_\lambda$
is continuous in the product topology on
$\ProbabilityMeasures(M)\times\ProbabilityMeasures(M)$.
\end{lemma}
\begin{proof}
With
$C=\max_{M\times M}c_M$
we have
$\exp(-\lambda C)\leq K^M_\lambda[q]\leq1$.
The kernel
$k^M_\lambda$
is continuous and equals
$1$
on the diagonal.
By \Cref{thm:lr-typicality} and uniform continuity of
$-\log$
on
$[\exp(-\lambda C),1]$,
whenever
$q_j\to q$
we have
\begin{equation}\label{eq:cost-uniform-continuity}
\|K^M_\lambda[q_j]-K^M_\lambda[q]\|_\infty\to0,\qquad
\|f^M_{\lambda,q_j}-f^M_{\lambda,q}\|_\infty\to0.
\end{equation}
Moreover,
$\ProbabilityMeasures(M)$
is weak-star closed and every one of its elements has total variation norm
$1$.
Thus \Cref{thm:lr-integral-pairing} applies with
$Q=\ProbabilityMeasures(M)$.
Composing the integration map with
$(\mu,q)\mapsto(f^M_{\lambda,q},\mu)$
establishes continuity of
$J^M_\lambda$.
\end{proof}

\begin{corollary}\label{lem:cost-minimum}
Let
$\boldsymbol{M}=(M,c_M)$
be a compact space with a continuous semi-metric and let
$\lambda>0$.
Then for every
$\mu\in\ProbabilityMeasures(M)$
the function
$J^M_\lambda(\mu,\cdot)$
attains its minimum.
\end{corollary}
\begin{proof}
By \Cref{lem:probability,lem:cost-continuity},
the space
$\ProbabilityMeasures(M)$
is compact and
$J^M_\lambda(\mu,\cdot)$
is continuous.
\end{proof}

\begin{theorem}[{Berge's maximum theorem for a fixed feasible set, \cite[Chapter~VI, \S\,3, Theorems~1--2, pp.~115--116]{Berge1963Topological}}]\label{thm:berge-value}
Let
$S$
be a Hausdorff space and
$Q$
a nonempty compact Hausdorff space.
If
$g\colon S\times Q\to\R$
is continuous,
then
$x\mapsto\max_{q\in Q}g(x,q)$
is continuous on
$S$.
\end{theorem}

\begin{corollary}\label{lem:cost-value-continuity}
Let
$\boldsymbol{M}=(M,c_M)$
be a compact space with a continuous semi-metric and let
$\lambda>0$.
Then
$\RateDistortionValue{\lambda}(\boldsymbol{M},\cdot)$
is continuous on
$\ProbabilityMeasures(M)$.
\end{corollary}
\begin{proof}
The space
$\ProbabilityMeasures(M)$
is nonempty,
compact,
and Hausdorff,
and
$J^M_\lambda$
is continuous in the product topology (\Cref{lem:probability-metrizable,lem:probability,lem:cost-continuity}).
In \Cref{thm:berge-value} take
$S=Q=\ProbabilityMeasures(M)$
and
$g=-J^M_\lambda$.
It follows that
$\mu\mapsto\max_{q\in\ProbabilityMeasures(M)}(-J^M_\lambda(\mu,q))=-\RateDistortionValue{\lambda}(\boldsymbol{M},\mu)$
is continuous.
\end{proof}

\begin{corollary}\label{lem:cost-maximum}
Let
$\boldsymbol{M}=(M,c_M)$
be a compact space with a continuous semi-metric and let
$\lambda>0$.
Then
$\RateDistortionValue{\lambda}(\boldsymbol{M},\cdot)$
attains its maximum on
$\ProbabilityMeasures(M)$.
\end{corollary}
\begin{proof}
This follows from \Cref{lem:probability,lem:cost-value-continuity}.
\end{proof}

\subsection{Concavity in the input measure and upper bounds in terms of scale}
We bound the optimal value for a mixture of input measures from below by the values for its two components.
We also bound
$\RateDistortionValue{\lambda}(\boldsymbol{M},\mu)/\lambda$
uniformly in
$\mu$
by a quantity tending to
$0$.
In the next section this will allow us to choose scales for which the series converges uniformly.

\begin{lemma}\label{lem:cost-nonnegative}
Let
$\boldsymbol{M}=(M,c_M)$
be a compact space with a continuous semi-metric and let
$\lambda>0$.
Then for every
$\mu\in\ProbabilityMeasures(M)$
we have
$\RateDistortionValue{\lambda}(\boldsymbol{M},\mu)\geq0$.
\end{lemma}
\begin{proof}
Since
$K^M_\lambda[q]\leq1$,
we have
$f^M_{\lambda,q}\geq0$.
Integrate and minimize over
$q$.
\end{proof}

\begin{corollary}\label{lem:cost-dirac}
Let
$\boldsymbol{M}=(M,c_M)$
be a compact space with a continuous semi-metric and let
$\lambda>0$.
Then for every
$x\in M$
we have
$\RateDistortionValue{\lambda}(\boldsymbol{M},\delta_x)=0$.
\end{corollary}
\begin{proof}
We have
$J^M_\lambda(\delta_x,\delta_x)=0$.
The reverse bound follows from \Cref{lem:cost-nonnegative}.
\end{proof}

\begin{corollary}\label{lem:cost-concavity}
Let
$\boldsymbol{M}=(M,c_M)$
be a compact space with a continuous semi-metric and let
$\lambda>0$.
Then
$\RateDistortionValue{\lambda}(\boldsymbol{M},\cdot)$
is concave on
$\ProbabilityMeasures(M)$.
\end{corollary}
\begin{proof}
For
$\mu_0,\mu_1\in\ProbabilityMeasures(M)$
and
$0<\theta<1$,
affinity of
$J^M_\lambda(\cdot,q)$
implies
\[
\begin{aligned}
\RateDistortionValue{\lambda}(\boldsymbol{M},(1-\theta)\mu_0+\theta\mu_1)
&=\min_{q\in\ProbabilityMeasures(M)}\bigl((1-\theta)J^M_\lambda(\mu_0,q)+\theta J^M_\lambda(\mu_1,q)\bigr)\\
&\geq(1-\theta)\RateDistortionValue{\lambda}(\boldsymbol{M},\mu_0)+\theta \RateDistortionValue{\lambda}(\boldsymbol{M},\mu_1).
\end{aligned}
\]

\end{proof}

\begin{proposition}\label{lem:cost-invariance}
Let
$\boldsymbol{M}=(M,c_M)$
and
$\boldsymbol{N}=(N,c_N)$
be compact spaces with continuous semi-metrics and let
$\lambda>0$.
If
$u\colon M\to N$
is a semi-metric-preserving bijection,
then for every
$\mu\in\ProbabilityMeasures(M)$
we have
\begin{equation}\label{eq:cost-invariance}
\RateDistortionValue{\lambda}(\boldsymbol{N},u_*\mu)=\RateDistortionValue{\lambda}(\boldsymbol{M},\mu).\end{equation}
\end{proposition}
\begin{proof}
By \Cref{lem:cost-homeomorphism} the map
$u$
is a homeomorphism.
For
$q\in\ProbabilityMeasures(M)$
and
$x\in M$
we have
\[
 K^{N}_\lambda[u_*q](u(x))
 =\int_M\exp\bigl(-\lambda c_N(u(x),u(y))\bigr)\,dq(y)
 =K^{M}_\lambda[q](x),
\]
where the last equality uses preservation of the semi-metrics by
$u$.
Integrating the negative logarithms against
$\mu$
yields
$J^{N}_\lambda(u_*\mu,u_*q)=J^{M}_\lambda(\mu,q)$.
The inverse of
$u_*$
is
$(u^{-1})_*$,
so as
$q$
ranges over
$\ProbabilityMeasures(M)$
its pushforward
$u_*q$
ranges over
$\ProbabilityMeasures(N)$.
Hence the minima agree.
\end{proof}

\begin{proposition}\label{lem:cost-sublinear}
Let
$\boldsymbol{M}=(M,c_M)$
be a compact space with a continuous semi-metric.
Then
\begin{equation}\label{eq:cost-sublinear}
\lim_{\lambda\to\infty}\frac{b_{\boldsymbol{M}}(\lambda)}{\lambda}=0.\end{equation}
\end{proposition}
\begin{proof}
Fix
$\varepsilon>0$.
For each
$y\in M$,
the set
$U_y=\{x\in M\mid c_M(x,y)<\varepsilon\}$
is an open neighborhood of
$y$.
By compactness of
$M$
we can choose finitely many points so that
$U_{y_0},\ldots,U_{y_{N-1}}$
cover
$M$.
Taking
$q_N=N^{-1}\sum_{i=0}^{N-1}\delta_{y_i}$
yields
$K^M_\lambda[q_N](x)\geq N^{-1}\exp(-\lambda\varepsilon)$
for every
$x\in M$
and
$\lambda>0$.
Thus
$\RateDistortionValue{\lambda}(\boldsymbol{M},\mu)\leq J^M_\lambda(\mu,q_N)\leq\log N+\lambda\varepsilon$
for every
$\mu\in\ProbabilityMeasures(M)$,
whence
\[
0\leq b_{\boldsymbol{M}}(\lambda)\leq\log N+\lambda\varepsilon.\]
Divide by
$\lambda$
and let
$\lambda\to\infty$,
then
$\varepsilon\downarrow0$,
to obtain \eqref{eq:cost-sublinear}.
\end{proof}

\subsection{Optimal reproduction measures and mean distortion}\label{subsec:cost-optimal-reproduction}
For input measure
$\mu$
and optimal reproduction measure
$q$,
we construct a coupling with these marginals and bound its mean distortion.
In the next subsection we show that for two distinct input measures and each sufficiently large
$\lambda$,
the sets of optimal reproduction measures are disjoint.
It follows that
$\RateDistortionValue{\lambda}(\boldsymbol{M},\cdot)$
satisfies the strict concavity inequality for this pair at every mixing weight
$0<t<1$.

For finite input and reproduction alphabets,
Blahut derived a variational formula in terms of the slope of a supporting line of the rate--distortion curve (\cite[Corollary~5, pp.~463--464]{Blahut1972RateDistortion}).
With natural logarithms his slope
$s$
corresponds to
$-\lambda$.
The variational formula in Section~\ref{sec:introduction} yields
\[
 R_{\mu,c_M}(\Delta)\geq \RateDistortionValue{\lambda}(\boldsymbol{M},\mu)-\lambda\Delta
 \quad(\Delta\geq0),
\]
and \eqref{eq:optimal-rate-distortion} establishes equality at the optimal mean distortion
$\Delta=\bar c_M(\pi^\lambda)$.
Thus
$\RateDistortionValue{\lambda}(\boldsymbol{M},\mu)=R_{\mu,c_M}(\bar c_M(\pi^\lambda))+\lambda\bar c_M(\pi^\lambda)$
is the vertical intercept of this supporting line.

The curve can have a corner.
Equip
$M=\{0,1\}$
with the Hamming metric
$d(z,\hat z)=\mathbf1_{\{z\ne\hat z\}}$.
On
$\MetricSpace{M}{d}$
take
$c_M=d$
as the distortion and let
$\mu(\{1\})=1/4$.
The binary source formula of Cover and Thomas (\cite[Theorem~13.3.1, Eq.~(13.13), p.~342]{CoverThomas1991}),
in natural logarithms,
yields
$\frac{d}{d\Delta}R_{\mu,d}(\Delta)=\log(\Delta/(1-\Delta))$
for
$0<\Delta<1/4$
and
$R_{\mu,d}(\Delta)=0$
for
$\Delta\geq1/4$.
Thus at
$\Delta=1/4$
the left derivative is
$-\log 3$
and the right derivative is
$0$.
For
$0<\lambda\leq\log 3$,
the line of slope
$-\lambda$
supports the curve at
$(1/4,0)$.
Reproducing every input by
$0$
is optimal and yields
$\bar c_M(\pi^\lambda)=1/4$
and
$I_{\pi^\lambda}=0$.
For
$\lambda>\log 3$
the slope of
$R_{\mu,d}$
at
$\bar c_M(\pi^\lambda)$
is
$-\lambda$,
so
$\bar c_M(\pi^\lambda)=1/(1+\exp(\lambda))<1/4$
and
$I_{\pi^\lambda}=R_{\mu,d}(\bar c_M(\pi^\lambda))>0$.

For finite alphabets,
Blahut first fixes an auxiliary reproduction measure
$q$
and optimizes the transition probabilities separately for each input.
The optimal row is obtained by multiplying the weight of each reproduction point under
$q$
by the exponential kernel and normalizing the row (\cite[Theorem~4(c), p.~463]{Blahut1972RateDistortion}).
Blahut then compares the resulting output marginal with
$q$
(\cite[Corollary~4 and Theorem~5, pp.~463--464]{Blahut1972RateDistortion}).
To apply this argument on a compact space,
we use the input measure and the normalized kernel to form a joint measure
$\pi$.
The function
$g^M_{\lambda,q}[\mu]$
below is the density of its second marginal with respect to
$q$.

Let
$\boldsymbol{M}=(M,c_M)$
be a compact space with a continuous semi-metric,
and let
$\lambda>0$.
Given a reproduction measure
$q\in\ProbabilityMeasures(M)$
and an input measure
$\mu\in\ProbabilityMeasures(M)$,
define
$g^M_{\lambda,q}[\mu]\colon M\to(0,\infty)$
at each
$y\in M$
by
\begin{equation}\label{eq:cost-optimality}
g^M_{\lambda,q}[\mu](y)=\int_M\frac{k^M_\lambda(x,y)}{K^M_\lambda[q](x)}\,d\mu(x),\end{equation}
and define a measure
$\pi$
on
$M\times M$
by requiring,
for every Borel set
$E\subseteq M\times M$,
\begin{equation}\label{eq:cost-coupling}
 \pi(E)=\int_E\frac{k^M_\lambda(x,y)}{K^M_\lambda[q](x)}\,d(\mu\otimes q)(x,y).
\end{equation}

For finite input and reproduction alphabets,
Blahut's optimality condition requires
$g^M_{\lambda,q}[\mu](y)\leq1$
at every reproduction point
$y$,
with equality at each point where
$q(\{y\})>0$
(\cite[Theorem~5, p.~464]{Blahut1972RateDistortion}).
On a finite space these positive-mass points constitute
$\supp q$.
On a general compact space the inequality still characterizes optimality of
$q$.
For each optimal
$q$
equality holds everywhere on
$\supp q$
(\Cref{lem:cost-optimality,cor:cost-optimality-equality}).

\begin{lemma}[{Csisz\'ar's optimality condition}]\label{lem:cost-optimality}
Let
$\boldsymbol{M}=(M,c_M)$
be a compact space with a continuous semi-metric,
let
$\lambda>0$,
and let
$\mu,q\in\ProbabilityMeasures(M)$.
Then
$q$
minimizes
$J^M_\lambda(\mu,\cdot)$
if and only if the function in \eqref{eq:cost-optimality} satisfies
$g^M_{\lambda,q}[\mu](y)\leq1$
for every
$y\in M$.
\end{lemma}
\begin{proof}
First assume that
$q$
is a minimizer.
Following the variation used by Csisz\'ar in his optimality argument for couplings (\cite[Lemma~1.4, Eqs.~(1.28)--(1.31)]{Csiszar1974Extremum}),
fix
$y\in M$
and set
$q_t=(1-t)q+t\delta_y$
for
$0\leq t\leq1$.
By linearity of the integral,
for every
$x\in M$
we have
\[
 K^M_\lambda[q_t](x)=(1-t)K^M_\lambda[q](x)+t k^M_\lambda(x,y).
\]
Differentiating the negative logarithm for
$0<t<1$
yields
\[
 \frac{d}{dt}\bigl(-\log K^M_\lambda[q_t](x)\bigr)
 =-\frac{1}{K^M_\lambda[q_t](x)}\,\frac{d}{dt}K^M_\lambda[q_t](x)
 =\frac{K^M_\lambda[q](x)-k^M_\lambda(x,y)}{K^M_\lambda[q_t](x)}.
\]
The same formula holds for the right derivative at
$t=0$.
Put
$a=\min_{M\times M}k^M_\lambda>0$.
Both
$k^M_\lambda(x,y)$
and
$K^M_\lambda[q_t](x)$
lie in
$[a,1]$,
so the absolute value of the derivative is at most
$1/a$.
By the mean value theorem the difference quotients from
$t=0$
are also bounded in absolute value by
$1/a$.
Dominated convergence applied to these quotients yields
\[
 \begin{aligned}
 \left.\frac{d}{dt}J^M_\lambda(\mu,q_t)\right|_{t=0+}
 &=\int_M\frac{K^M_\lambda[q](x)-k^M_\lambda(x,y)}
                   {K^M_\lambda[q](x)}\,d\mu(x)\\
 &=1-\int_M\frac{k^M_\lambda(x,y)}{K^M_\lambda[q](x)}\,d\mu(x)
 =1-g^M_{\lambda,q}[\mu](y).
 \end{aligned}
\]
Since
$q_0=q$
minimizes the objective,
$J^M_\lambda(\mu,q_t)\geq J^M_\lambda(\mu,q_0)$.
The right derivative is therefore nonnegative,
so
$g^M_{\lambda,q}[\mu](y)\leq1$.

Conversely,
assume that
$g^M_{\lambda,q}[\mu]\leq1$
on
$M$.
For any
$\widetilde q\in\ProbabilityMeasures(M)$,
apply
$-\log u\geq1-u$
to
$u=K^M_\lambda[\widetilde q](x)/K^M_\lambda[q](x)>0$
to obtain
\[
\begin{aligned}
 J^M_\lambda(\mu,\widetilde q)-J^M_\lambda(\mu,q)
 &\geq 1-\int_M\frac{K^M_\lambda[\widetilde q](x)}{K^M_\lambda[q](x)}\,d\mu(x)\\
 &=1-\int_M g^M_{\lambda,q}[\mu](y)\,d\widetilde q(y)\geq0.
\end{aligned}
\]
In the equality we expressed
$K^M_\lambda[\widetilde q](x)$
as a kernel integral and interchanged the integrals by Fubini's theorem.
Hence
$q$
minimizes
$J^M_\lambda(\mu,\cdot)$.
\end{proof}

\begin{corollary}\label{cor:cost-optimality-equality}
Let
$\boldsymbol{M}=(M,c_M)$
be a compact space with a continuous semi-metric and let
$\lambda>0$
and
$\mu\in\ProbabilityMeasures(M)$.
If
$q\in\ProbabilityMeasures(M)$
minimizes
$J^M_\lambda(\mu,\cdot)$,
then
$g^M_{\lambda,q}[\mu](y)=1$
for every
$y\in\supp q$.
\end{corollary}
\begin{proof}
Fubini's theorem and the definition of
$K^M_\lambda[q]$
imply
\[
\int_M g^M_{\lambda,q}[\mu](y)\,dq(y)
=\int_M\frac{\int_M k^M_\lambda(x,y)\,dq(y)}{K^M_\lambda[q](x)}\,d\mu(x)=1.
\]
By \Cref{lem:cost-optimality} the function
$y\mapsto 1-g^M_{\lambda,q}[\mu](y)$
is nonnegative.
Since
$q$
is a probability measure,
we obtain
\[
 \int_M\bigl(1-g^M_{\lambda,q}[\mu](y)\bigr)\,dq(y)
 =q(M)-\int_M g^M_{\lambda,q}[\mu](y)\,dq(y)=0.
\]
Thus
$g^M_{\lambda,q}[\mu]=1$
holds
$q$-almost
everywhere.
With
$a=\min_{M\times M}k^M_\lambda>0$
we have
$K^M_\lambda[q]\geq a$,
and hence for any
$y,z\in M$,
\[
 \bigl|g^M_{\lambda,q}[\mu](y)-g^M_{\lambda,q}[\mu](z)\bigr|
 \leq a^{-1}\sup_{x\in M}|k^M_\lambda(x,y)-k^M_\lambda(x,z)|.
\]
Since
$k^M_\lambda$
is uniformly continuous on the compact space
$M\times M$,
$g^M_{\lambda,q}[\mu]$
is continuous.
Its equality set
$\{y\in M\mid g^M_{\lambda,q}[\mu](y)=1\}$
is closed and has full
$q$-measure,
so it contains
$\supp q$.
\end{proof}

\begin{proposition}\label{lem:cost-optimizer}
Let
$\boldsymbol{M}=(M,c_M)$
be a compact space with a continuous semi-metric,
$\lambda>0$,
and
$\mu\in\ProbabilityMeasures(M)$.
If
$q\in\ProbabilityMeasures(M)$
minimizes
$J^M_\lambda(\mu,\cdot)$,
then
$\pi$
defined by \eqref{eq:cost-coupling} is a probability measure with marginals
$\mu,q$.

\end{proposition}
\begin{proof}
For a Borel set
$A\subseteq M$,
take
$E=A\times M$
in \eqref{eq:cost-coupling} to obtain
\[
 \pi_1(A)=\pi(A\times M)
 =\int_A\frac{\int_M k^M_\lambda(x,y)\,dq(y)}{K^M_\lambda[q](x)}\,d\mu(x)
 =\mu(A).
\]
In particular,
$\pi(M\times M)=1$.
Taking
$E=M\times A$
and integrating first with respect to
$x$
yields
\[
 \pi_2(A)=\pi(M\times A)=\int_A g^M_{\lambda,q}[\mu](y)\,dq(y)=q(A).
\]
The last equality follows from \Cref{cor:cost-optimality-equality}.
\end{proof}

For a minimizing measure
$q$,
we call the measure
$\pi$
in \Cref{lem:cost-optimizer} the \emph{Gibbs coupling} associated with
$\mu$
and
$q$.

\begin{lemma}\label{lem:cost-gibbs-identity}
Let
$\boldsymbol{M}=(M,c_M)$
be a compact space with a continuous semi-metric,
$\lambda>0$,
and
$\mu\in\ProbabilityMeasures(M)$.
If
$q\in\ProbabilityMeasures(M)$
minimizes
$J^M_\lambda(\mu,\cdot)$,
then the Gibbs coupling
$\pi$
satisfies
\[
 \RateDistortionValue{\lambda}(\boldsymbol{M},\mu)=D(\pi\Vert\mu\otimes q)+\lambda\int c_M\,d\pi.
\]
\end{lemma}
\begin{proof}
By \eqref{eq:cost-coupling} the density of
$\pi$
relative to
$\mu\otimes q$
is
$k^M_\lambda(x,y)/K^M_\lambda[q](x)$.
Integrate its logarithm against
$\pi$.
Since
$\log K^M_\lambda[q](x)$
depends only on the first coordinate and
$\pi_1=\mu$
by \Cref{lem:cost-optimizer},
we obtain
\[
 \begin{aligned}
 D(\pi\Vert\mu\otimes q)
 &=-\lambda\int_{M^2}c_M\,d\pi-\int_M\log K^M_\lambda[q](x)\,d\mu(x)\\
 &=-\lambda\int_{M^2}c_M\,d\pi+J^M_\lambda(\mu,q).
 \end{aligned}
\]
Since
$q$
minimizes the objective,
the last term equals
$\RateDistortionValue{\lambda}(\boldsymbol{M},\mu)$.
\end{proof}

\begin{corollary}\label{cor:cost-coupling-bound}
Let
$\boldsymbol{M}=(M,c_M)$
be a compact space with a continuous semi-metric,
$\lambda>0$,
and
$\mu\in\ProbabilityMeasures(M)$.
If
$q\in\ProbabilityMeasures(M)$
minimizes
$J^M_\lambda(\mu,\cdot)$,
then the mean distortion of the Gibbs coupling
$\pi$
satisfies
\begin{equation}\label{eq:cost-coupling-bound}
\lambda\int_{M\times M}c_M(x,y)\,d\pi(x,y)
\leq \RateDistortionValue{\lambda}(\boldsymbol{M},\mu).\end{equation}
\end{corollary}
\begin{proof}
By \Cref{thm:gibbs-information},
$D(\pi\Vert\mu\otimes q)\geq0$.
Substitution in the identity of \Cref{lem:cost-gibbs-identity} proves the estimate.
By the definition in \eqref{eq:cost-maximal-value} we also have
$\RateDistortionValue{\lambda}(\boldsymbol{M},\mu)\leq b_{\boldsymbol{M}}(\lambda)$,
so we may use
$\lambda\int c_M\,d\pi\leq b_{\boldsymbol{M}}(\lambda)$
below.
\end{proof}

The coupling obtained from an optimal
$q$
also minimizes mutual information plus
$\lambda$
times mean distortion.
Csisz\'ar identified the optimal kernel from input to reproduction for fixed
$q$
(\cite[Eq.~(1.16), Lemma~1.3 and its corollary, Eq.~(1.19)]{Csiszar1974Extremum}).
For the variational and integral formulas on standard Borel spaces and the identification of an optimal
$q$
with the second marginal,
see also Yang,
Eckstein,
Nutz,
and Mandt (\cite[Eqs.~(3)--(6), proof of Lemma~7.1]{YangEcksteinNutzMandt2023}).

\begin{theorem}[{Csisz\'ar's variational formula, \cite[Eqs.~(1.11), (1.20), pp.~59--60]{Csiszar1974Extremum}}]\label{thm:csiszar-auxiliary}
Let
$X,Y$
be nonempty compact metrizable spaces and let
$P\in\ProbabilityMeasures(X)$.
Assume that
$c\colon X\times Y\to[0,\infty)$
is continuous and satisfies
$\min_{y\in Y}c(x,y)=0$
for every
$x\in X$.
For
$\lambda>0$,
with first marginal fixed at
$P$,
put
\[
 F(\lambda)=
 \inf_{\substack{\pi\in\ProbabilityMeasures(X\times Y)\\ \pi_1=P}}
 \left\{D(\pi\Vert P\otimes\pi_2)+\lambda\int_{X\times Y}c\,d\pi\right\}.
\]
Then the representation in terms of an auxiliary measure
$q$
is
\[
 F(\lambda)=\inf_{q\in\ProbabilityMeasures(Y)}
 \left\{-\int_X\log\left(\int_Y\exp(-\lambda c(x,y))\,dq(y)\right)dP(x)\right\}.
\]
\end{theorem}

\begin{proposition}[Rate--distortion variational formula]\label{prop:rate-distortion}
Let
$\boldsymbol{M}=(M,c_M)$
be a compact space with a continuous semi-metric,
$\mu\in\ProbabilityMeasures(M)$,
and
$\lambda>0$.
Set
$\Pi_1(\mu)=\{\pi\in\ProbabilityMeasures(M\times M)\mid(\operatorname{pr}_1)_*\pi=\mu\}$.
For
$\pi\in\Pi_1(\mu)$
denote the second marginal by
$\pi_2=(\operatorname{pr}_2)_*\pi$
and the mutual information by
$I_\pi=D(\pi\Vert\mu\otimes\pi_2)$.
Then
\begin{equation}\label{eq:cost-variational}
\RateDistortionValue{\lambda}(\boldsymbol{M},\mu)=\min_{\pi\in\Pi_1(\mu)}
\left\{I_\pi+\lambda\int_{M\times M}c_M(x,y)\,d\pi(x,y)\right\}.
\end{equation}
\end{proposition}
\begin{proof}
The function
$c_M$
is continuous and
$c_M(x,x)=0$.
Moreover,
with
$C=\max_{M\times M}c_M$,
for any
$a\in M$
the coupling
$\mu\otimes\delta_a$
has mean distortion at most
$C$
and zero mutual information.
Thus the assumption
$R_{\mu,c_M}(\Delta)<\infty$
in the original theorem holds at
$\Delta=C$.
Apply \Cref{thm:csiszar-auxiliary} with
$X=Y=M$,
$c=c_M$,
and
$P=\mu$.
The value
$F(\lambda)$
in that theorem is the infimum on the right of \eqref{eq:cost-variational}.
The auxiliary-measure representation has integrand
$f^M_{\lambda,q}$,
so the infimum equals
$\inf_{q\in\ProbabilityMeasures(M)} J^M_\lambda(\mu,q)=\RateDistortionValue{\lambda}(\boldsymbol{M},\mu)$.
By \Cref{lem:cost-minimum} there is a minimizing measure
$q$.
Applying \Cref{lem:cost-optimizer,lem:cost-gibbs-identity} shows that the corresponding
$\pi$
attains the infimum on the right.
\end{proof}

We use the following decomposition to characterize the optimal joint measures.
\begin{theorem}[{Csisz\'ar's decomposition of relative entropy, \cite[Lemma~1.3, Eq.~(1.17), p.~60]{Csiszar1974Extremum}}]\label{thm:csiszar-gibbs-decomposition}
Let
$\boldsymbol{M}=(M,c_M)$
be a compact space with a continuous semi-metric,
let
$\lambda>0$,
and let
$\mu,q\in\ProbabilityMeasures(M)$.
Let
$\Gamma$
be the probability measure defined by \eqref{eq:cost-coupling} from
$\mu$
and
$q$.
If
$\pi\in\ProbabilityMeasures(M\times M)$
satisfies
$\pi_1=\mu$
and
$D(\pi\Vert\mu\otimes q)<\infty$,
then
\[
 D(\pi\Vert\mu\otimes q)+\lambda\int_{M\times M}c_M\,d\pi
 =J^M_\lambda(\mu,q)+D(\pi\Vert\Gamma).
\]
\end{theorem}

\begin{corollary}[Characterization of optimal couplings]\label{cor:cost-variational-minimizer}
Let
$\boldsymbol{M}=(M,c_M)$
be a compact space with a continuous semi-metric and let
$\lambda>0$
and
$\mu\in\ProbabilityMeasures(M)$.
Then the minimizers in \eqref{eq:cost-variational} are precisely the Gibbs couplings obtained from \eqref{eq:cost-coupling} as
$q$
ranges over the minimizers of
$J^M_\lambda(\mu,\cdot)$.
\end{corollary}
\begin{proof}
If
$q$
minimizes
$J^M_\lambda(\mu,\cdot)$,
the corresponding Gibbs coupling has marginals
$\mu,q$
and the objective in \eqref{eq:cost-variational} equals its minimum
$\RateDistortionValue{\lambda}(\boldsymbol{M},\mu)$
(\Cref{lem:cost-optimizer,lem:cost-gibbs-identity}).

Conversely,
let
$\pi$
attain the minimum in \eqref{eq:cost-variational} and put
$q=\pi_2$.
Denote by
$\Gamma$
the measure formed from
$\mu,q$
in \eqref{eq:cost-coupling}.
For each
$x$
the density
$k^M_\lambda(x,\cdot)/K^M_\lambda[q](x)$
integrates to
$1$
against
$q$,
so
$\Gamma$
is a probability measure with first marginal
$\mu$.
Fix
$a\in M$.
Reporting
$a$
for every input yields the joint measure
$\mu\otimes\delta_a$,
with zero mutual information and finite objective value
$\lambda\int_M c_M(x,a)\,d\mu(x)$.
The minimizing measure
$\pi$
therefore satisfies
$I_\pi=D(\pi\Vert\mu\otimes q)<\infty$.
We can now apply Csisz\'ar's decomposition (\Cref{thm:csiszar-gibbs-decomposition}) to
$\pi$
and its second marginal
$q$
to obtain
\[
 I_\pi+\lambda\int_{M\times M} c_M\,d\pi
 =J^M_\lambda(\mu,q)+D(\pi\Vert\Gamma).
\]
The left side equals
$\RateDistortionValue{\lambda}(\boldsymbol{M},\mu)$
and the first term on the right is at least this value.
Gibbs' inequality and its equality condition (\Cref{thm:gibbs-information}) show that
$q$
minimizes
$J^M_\lambda(\mu,\cdot)$
and that
$\pi=\Gamma$.
\end{proof}

\subsection{Limits of optimal reproductions and the strict concavity inequality}
We determine the optimal mean distortion as
$\lambda$
decreases to zero.
The comparison value is the least mean distortion obtained by reproducing all inputs at a single fixed point (Polyanskiy and Wu,
\cite[Theorem~24.4(d) and Remark~24.4, p.~418]{PolyanskiyWu2022Draft}).

\begin{proposition}[Optimal mean distortion at small scales]\label{prop:cost-small-scale-distortion}
Let
$\boldsymbol{M}=(M,c_M)$
be a compact space with a continuous semi-metric and let
$\mu\in\ProbabilityMeasures(M)$.
Set
$C=\max_{M\times M}c_M$
and
$\Delta_{\max}=\min_{a\in M}\int_M c_M(x,a)\,d\mu(x)$.
For
$\lambda>0$
let
$\pi^\lambda$
be any coupling attaining the minimum in \eqref{eq:cost-variational}.
Its mutual information
$I_{\pi^\lambda}$
and mean distortion
$\bar c_M(\pi^\lambda)$
satisfy
\[
 0\leq\frac{I_{\pi^\lambda}}{\lambda}\leq\Delta_{\max}-\bar c_M(\pi^\lambda)
 \leq\frac{C^2\lambda}{4}.
\]
\end{proposition}
\begin{proof}
The function
$a\mapsto\int_M c_M(x,a)\,d\mu(x)$
is continuous on the compact space
$M$
and has a minimizer
$a_*$.
The coupling
$\mu\otimes\delta_{a_*}$
has zero mutual information and mean distortion
$\Delta_{\max}$.
Comparing it with
$\pi^\lambda$
in \eqref{eq:cost-variational} yields
$0\leq I_{\pi^\lambda}\leq\lambda(\Delta_{\max}-\bar c_M(\pi^\lambda))$.

Fix
$\lambda$
and
$q=(\pi^\lambda)_2$.
For
$x\in M$
and
$0\leq u\leq\lambda$
set
\[
 \begin{aligned}
 \phi_x(u)&=\log\int_M\exp(-u c_M(x,y))\,dq(y),\\
 \frac{dq_{x,u}}{dq}(y)&=\exp\bigl(-u c_M(x,y)-\phi_x(u)\bigr).
 \end{aligned}
\]
Then
$q_{x,u}$
is a probability measure on
$M$.
Put
$m_x(u)=\int_M c_M(x,y)\,dq_{x,u}(y)$.
The bound
$0\leq c_M\leq C$
permits two differentiations under the integral and yields
$\partial_u\phi_x(u)=-m_x(u)$.
Using
$c_M^2\leq Cc_M$,
we obtain
\begin{equation}\label{eq:cost-tilt-variance}
\begin{aligned}
 0\leq\partial_u^2\phi_x(u)
 &=\int_M c_M(x,y)^2\,dq_{x,u}(y)-m_x(u)^2\\
 &\leq C m_x(u)-m_x(u)^2\leq C^2/4.
\end{aligned}
\end{equation}
Since
$q_{x,0}=q$,
the integral
$\int_M m_x(0)\,d\mu(x)$
is the average,
with respect to
$q$,
of the mean distortion for reproduction at a single point
$y$.
It is therefore at least
$\Delta_{\max}$.
By \Cref{cor:cost-variational-minimizer},
the coupling
$\pi^\lambda$
is the Gibbs coupling formed from
$\mu,q$,
so
$\int_M m_x(\lambda)\,d\mu(x)=\bar c_M(\pi^\lambda)$.
Consequently,
\[
\begin{aligned}
 \Delta_{\max}-\bar c_M(\pi^\lambda)
 &\leq\int_M\bigl(m_x(0)-m_x(\lambda)\bigr)\,d\mu(x)\\
 &=\int_M\int_0^\lambda\partial_u^2\phi_x(u)\,du\,d\mu(x)
 \leq\frac{C^2\lambda}{4}.
\end{aligned}
\]
\end{proof}

\begin{corollary}[Mutual information of an optimal reproduction at small scales]\label{cor:cost-small-scale-information}
Let
$\boldsymbol{M}=(M,c_M)$
be a compact space with a continuous semi-metric,
let
$\mu\in\ProbabilityMeasures(M)$
and
$\lambda>0$,
and set
$C=\max_{M\times M}c_M$.
If
$\pi^\lambda$
attains the minimum in \eqref{eq:cost-variational},
then
$0\leq I_{\pi^\lambda}\leq C^2\lambda^2/8$.
\end{corollary}
\begin{proof}
Fix
$q=(\pi^\lambda)_2$
and take
$\phi_x$
as in the proof of \Cref{prop:cost-small-scale-distortion}.
The log density of
$\pi^\lambda$
with respect to
$\mu\otimes q$
is
$-\lambda c_M(x,y)-\phi_x(\lambda)$.
Integrating it against
$\pi^\lambda$
yields
\[
 I_{\pi^\lambda}=\int_M\bigl(-\lambda m_x(\lambda)-\phi_x(\lambda)\bigr)\,d\mu(x).
\]
By
$\phi_x(0)=0$
and
$m_x(u)=-\partial_u\phi_x(u)$,
the expression in parentheses is
$\int_0^\lambda u\,\partial_u^2\phi_x(u)\,du$.
Integrating the bound in \eqref{eq:cost-tilt-variance} now yields
$0\leq I_{\pi^\lambda}\leq (C^2/4)\int_0^\lambda u\,du=C^2\lambda^2/8$.
\end{proof}

Equip the finite set
$M=\{x_0,\ldots,x_{N-1}\}$
with a semi-metric
$c_M$
and put
$\boldsymbol{M}=(M,c_M)$.
Assume that each input
$x_i$
has probability
$f_i=\mu(\{x_i\})>0$.
If the same point
$a\in M$
is reported for every input,
the mean distortion is
\[
 F_\mu(a)=\sum_{i=0}^{N-1}f_i c_M(x_i,a).
\]
Bavaud calls a point
$a\in M$
minimizing
$F_\mu\colon M\to[0,\infty)$
a \emph{medoid} and denotes the minimum
$\min_{a\in M}F_\mu(a)$
by
$\partial^\star$
(\cite[Section~3.4, Eqs.~(23a)--(23b), pp.~107--108]{Bavaud2022EffectiveEntropy}).
Thus
$\partial^\star=\Delta_{\max}$.
His effective entropy equals
$\RateDistortionValue{\lambda}(\boldsymbol{M},\mu)$
on this finite space,
as we verify using transition matrices in Section~\ref{sec:cost-measures}.
For fixed input frequencies,
Bavaud's theorem yields
$\RateDistortionValue{\lambda}(\boldsymbol{M},\mu)=\lambda\Delta_{\max}+O(\lambda^2)$
as
$\lambda\downarrow0$
(\cite[Theorem~4, Eq.~(25), p.~108]{Bavaud2022EffectiveEntropy}).

By \Cref{prop:cost-small-scale-distortion,cor:cost-small-scale-information},
for any optimal reproduction the mean distortion tends to
$\Delta_{\max}$
and the mutual information to zero as
$\lambda\downarrow0$.
As
$\lambda$
increases,
the optimal coupling approaches the one that reproduces each input exactly.

\begin{lemma}[Weak limit of optimal couplings]\label{lem:cost-diagonal-limit}
Let
$\boldsymbol{M}=(M,c_M)$
be a compact space with a continuous semi-metric and let
$\mu\in\ProbabilityMeasures(M)$.
The pushforward of
$\mu$
under the diagonal map
$\iota\colon M\to M\times M$,
$\iota(x)=(x,x)$,
is called the \emph{diagonal coupling} of
$\mu$.
Choose
$\pi^\lambda\in\Pi_1(\mu)$
for each
$\lambda>0$.
If each
$\pi^\lambda$
attains the minimum in \eqref{eq:cost-variational},
then
$\pi^\lambda$
converges weakly to
$\iota_*\mu$
as
$\lambda\to\infty$.
\end{lemma}
\begin{proof}
By nonnegativity of mutual information and \Cref{lem:cost-sublinear},
\[
 0\leq\int_{M\times M}c_M\,d\pi^\lambda
 \leq\frac{\RateDistortionValue{\lambda}(\boldsymbol{M},\mu)}{\lambda}
 \leq\frac{b_{\boldsymbol{M}}(\lambda)}{\lambda}\longrightarrow0.
\]
Take any positive sequence
$\{\lambda_j\}_{j\geq0}$
with
$\lambda_j\to\infty$.
The space
$\ProbabilityMeasures(M\times M)$
is compact and metrizable in the weak topology (\Cref{lem:probability,lem:probability-metrizable}).
Let
$\pi$
be the limit of a weakly convergent subsequence of
$\{\pi^{\lambda_j}\}_{j\geq0}$.
By continuity of
$c_M$,
we have
$\int_{M\times M}c_M\,d\pi=0$.
The zero set of
$c_M$
is the diagonal,
so
$\iota\circ\operatorname{pr}_1$
agrees with the identity
$\pi$-almost
everywhere.
The first marginal of the limit is still
$\mu$,
whence
$\pi=(\iota\circ\operatorname{pr}_1)_*\pi=\iota_*\mu$.
Every weakly convergent subsequence has this limit,
which proves the assertion.
\end{proof}

\begin{theorem}[{Mutual information of a variable with itself, Polyanskiy and Wu, \cite[Theorem~3.4(a), pp.~40--41]{PolyanskiyWu2022Draft}}]\label{thm:self-mutual-information}
Let
$Z\colon(\Omega,\mathcal F,\PP)\to S$
be a measurable map into a standard Borel space
$S$,
and put
$\nu=Z_*\PP$,
$p_s=\nu(\{s\})$,
and
$A_\nu=\{s\in S\mid p_s>0\}$.
Then
\[
 I(Z;Z)=
 \begin{cases}
  -\displaystyle\sum_{s\in A_\nu}p_s\log p_s,&\nu(A_\nu)=1,\\
  +\infty,&\nu(A_\nu)<1
 \end{cases}.
\]
The sum in the first case may equal
$+\infty$.
\end{theorem}

\begin{corollary}[Limiting mutual information of an optimal reproduction]\label{cor:cost-information-limit}
Let
$\boldsymbol{M}=(M,c_M)$
be a compact space with a continuous semi-metric and let
$\mu\in\ProbabilityMeasures(M)$.
For each
$\lambda>0$
choose
$\pi^\lambda$
attaining the minimum in \eqref{eq:cost-variational}.
Let
$Z\colon M\to M$
be the identity map on the probability space
$(M,\mathcal B(M),\mu)$
and let
$\iota(x)=(x,x)$.
Then
\[
 \lim_{\lambda\to\infty}I_{\pi^\lambda}=D(\iota_*\mu\Vert\mu\otimes\mu)=I(Z;Z).
\]
\end{corollary}
\begin{proof}
Put
$q_\lambda=(\operatorname{pr}_2)_*\pi^\lambda$.
By \Cref{lem:cost-diagonal-limit},
$\pi^\lambda$
converges weakly to
$\iota_*\mu$.
Projection onto the second coordinate implies weak convergence of
$q_\lambda$
to
$\mu$.
For every
$f\in C(M\times M)$
the function
$y\mapsto\int_M f(x,y)\,d\mu(x)$
is continuous,
so
$\mu\otimes q_\lambda$
converges weakly to
$\mu\otimes\mu$.
Lower semicontinuity of relative entropy (\Cref{thm:csiszar-relative-entropy-lsc}) now yields
\[
 I(Z;Z)=D(\iota_*\mu\Vert\mu\otimes\mu)
 \leq\liminf_{\lambda\to\infty}D(\pi^\lambda\Vert\mu\otimes q_\lambda)
 =\liminf_{\lambda\to\infty}I_{\pi^\lambda} .
\]
Mean distortion is nonnegative and the diagonal coupling
$\iota_*\mu$
has mean distortion zero.
Hence \eqref{eq:cost-variational} yields
$I_{\pi^\lambda}\leq\RateDistortionValue{\lambda}(\boldsymbol{M},\mu)\leq I(Z;Z)$.
\end{proof}

By \Cref{thm:self-mutual-information,cor:cost-information-limit},
if
$\mu$
is concentrated on at most countably many points,
the limit is the Shannon entropy of the point masses.
If the nonatomic part has positive mass,
the limit is
$+\infty$.
For example,
equip
$M=[0,1]$
with the metric
$d(x,y)=|x-y|$
and take
$c_M=d$
on
$\MetricSpace{M}{d}$
with the Lebesgue probability measure
$m$.
The diagonal coupling
$\iota_*m$
is the only coupling of mean distortion zero.
The diagonal has
$\iota_*m$-measure
$1$
and
$m\otimes m$-measure
$0$,
so
$R_{m,c_M}(0)=+\infty$.
For
$\mu=(\delta_0+m)/2$
we likewise have
$I_{\pi^\lambda}\to+\infty$.
In Csisz\'ar's paper the finiteness assertion for
$R_{\mu,c}(\Delta)$
is stated for
$\Delta\geq0$
at the start of the theorem and for
$\Delta>0$
at the start of the proof.
The proof of his equation (2.18),
as stated in \Cref{thm:csiszar-zero-distortion-limit},
also covers the value
$+\infty$
at zero exhibited by this example (\cite[Theorem~2.2, Eqs.~(2.18), (2.20a)--(2.23), pp.~65--66]{Csiszar1974Extremum}).

\begin{proposition}\label{lem:cost-strictness}
Let
$\boldsymbol{M}=(M,c_M)$
be a compact space with a continuous semi-metric and let
$\mu_0,\mu_1\in\ProbabilityMeasures(M)$.
If
$\mu_0\ne\mu_1$,
then for every sufficiently large
$\lambda$
and every
$0<t<1$
we have
\[
\RateDistortionValue{\lambda}(\boldsymbol{M},(1-t)\mu_0+t\mu_1)
>(1-t)\RateDistortionValue{\lambda}(\boldsymbol{M},\mu_0)+t\RateDistortionValue{\lambda}(\boldsymbol{M},\mu_1).\]
\end{proposition}
\begin{proof}
We first show that there exists
$\lambda_0>0$
such that,
for each
$\lambda\geq\lambda_0$,
the sets of minimizers of
$J^M_\lambda(\mu_0,\cdot)$
and
$J^M_\lambda(\mu_1,\cdot)$
are disjoint.
For the sake of contradiction,
suppose that there are arbitrarily large values of
$\lambda$
at which the two sets of minimizers intersect.
Choose a strictly increasing sequence
$\{\lambda_j\}_{j\geq0}$
with
$\lambda_j\to\infty$
and,
for each
$j$,
a common minimizer
$q_j$
of
$J^M_{\lambda_j}(\mu_0,\cdot)$
and
$J^M_{\lambda_j}(\mu_1,\cdot)$.
For each
$i=0,1$,
the Gibbs coupling
$\pi_{i,j}$
constructed from
$\mu_i,q_j$
has second marginal
$q_j$
and attains the minimum in \eqref{eq:cost-variational} (\Cref{lem:cost-optimizer,cor:cost-variational-minimizer}).
Apply \Cref{lem:cost-diagonal-limit} for each
$i$
and project to the second coordinate.
Then
$q_j=(\operatorname{pr}_2)_*\pi_{i,j}$
converges weakly to
$\mu_i$.
Uniqueness of the weak limit yields
$\mu_0=\mu_1$,
contrary to the hypothesis.

Fix
$\lambda\geq\lambda_0$.
For
$0<t<1$
put
$\theta_0=1-t$,
$\theta_1=t$,
and
$\mu_t=\theta_0\mu_0+\theta_1\mu_1$.
Choose a minimizer
$q_t$
of
$J^M_\lambda(\mu_t,\cdot)$
(\Cref{lem:cost-minimum}).
Since
$J^M_\lambda(\cdot,q_t)$
is affine,
\[
\begin{aligned}
 &\RateDistortionValue{\lambda}(\boldsymbol{M},\mu_t)
 -\sum_{i=0}^1\theta_i\RateDistortionValue{\lambda}(\boldsymbol{M},\mu_i)\\
 &\qquad=\sum_{i=0}^1\theta_i\bigl(J^M_\lambda(\mu_i,q_t)-\RateDistortionValue{\lambda}(\boldsymbol{M},\mu_i)\bigr)>0.
\end{aligned}
\]
Indeed,
both differences in parentheses on the right are nonnegative.
At least one is positive because
$q_t$
cannot minimize for both input measures,
and both coefficients are positive.
\end{proof}

\subsection{Variation by adding mass outside the support}

To prove full support in the next section,
fix a point
$z$
outside
$\supp\mu$.
We need a lower bound for
$f^M_{\lambda,q}(z)$
that holds uniformly over all minimizers
$q$
of
$J^M_\lambda(\mu,\cdot)$.

\begin{lemma}\label{lem:cost-localization}
Let
$\boldsymbol{M}=(M,c_M)$
be a compact space with a continuous semi-metric.
Choose a metric
$\rho$
compatible with the topology of
$M$
and consider
$\MetricSpace{M}{\rho}$.
Let
$\mu\in\ProbabilityMeasures(M)$
and set
$S=\supp\mu$.
Then for every
$\eta>0$
there exists
$\lambda_0>0$
such that for every
$\lambda\geq\lambda_0$
and every minimizer
$q$
of
$J^M_\lambda(\mu,\cdot)$,
\begin{equation}\label{eq:cost-localization}
\supp q\subseteq\{y\in M\mid\dist_\rho(y,S)<\eta\}.\end{equation}
\end{lemma}
\begin{proof}
Fix
$\eta>0$.
If no pair has
$\rho$-distance
at least
$\eta$,
then \eqref{eq:cost-localization} is immediate.
Otherwise the minimum of
$c_M$
on all such pairs is
$m_\eta>0$.
Choose finitely many
$y_0,\ldots,y_{N-1}$
so that for every
$x\in M$
there exists
$0\leq i<N$
satisfying
$c_M(x,y_i)<m_\eta/2$.
Fix
$\lambda>0$
and any minimizer
$q$
of
$J^M_\lambda(\mu,\cdot)$.
Summing the inequality of \Cref{lem:cost-optimality} over these centers yields
\begin{equation}\label{eq:cost-reciprocal-bound}
\exp(-\lambda m_\eta/2)\int_M\frac{1}{K^M_\lambda[q](x)}\,d\mu(x)
\leq\sum_{i=0}^{N-1} g^M_{\lambda,q}[\mu](y_i)\leq N.\end{equation}
If
$\dist_\rho(y,S)\geq\eta$,
then
$c_M(x,y)\geq m_\eta$
for every
$x\in S$.
Since
$\mu(S)=1$,
it follows from \eqref{eq:cost-reciprocal-bound} that
\[
 g^M_{\lambda,q}[\mu](y)
 \leq\exp(-\lambda m_\eta)\int_M\frac{d\mu(x)}{K^M_\lambda[q](x)}
 \leq N\exp(-\lambda m_\eta/2).
\]
The constants
$N,m_\eta$
are independent of
$q$,
so we may choose
$\lambda_0$
with
$N\exp(-\lambda_0m_\eta/2)<1$.
If
$\lambda\geq\lambda_0$
and
$\dist_\rho(y,S)\geq\eta$,
then
$g^M_{\lambda,q}[\mu](y)<1$.
By \Cref{cor:cost-optimality-equality} this point
$y$
does not belong to
$\supp q$,
proving \eqref{eq:cost-localization}.
\end{proof}

\begin{corollary}\label{cor:cost-off-support}
Let
$\boldsymbol{M}=(M,c_M)$
be a compact space with a continuous semi-metric.
Choose a metric
$\rho$
compatible with the topology of
$M$
and consider
$\MetricSpace{M}{\rho}$.
Let
$\mu\in\ProbabilityMeasures(M)$
and put
$S=\supp\mu$.
If
$z\in M\setminus S$,
then there exist
$\kappa>0$
and
$\lambda_1>0$
such that for every
$\lambda\geq\lambda_1$
and every minimizer
$q$
of
$J^M_\lambda(\mu,\cdot)$,
\begin{equation}\label{eq:cost-insertion-lower}
f^M_{\lambda,q}(z)\geq\lambda\kappa.\end{equation}
\end{corollary}
\begin{proof}
Fix
$z\in M\setminus S$,
put
$\delta=\dist_\rho(z,S)>0$,
and apply \eqref{eq:cost-localization} with
$\eta=\delta/2$.
For sufficiently large
$\lambda$
and every minimizer
$q$
of
$J^M_\lambda(\mu,\cdot)$,
each
$y\in\supp q$
satisfies
$\dist_\rho(y,S)<\delta/2$,
so
$\rho(z,y)\geq\delta-\dist_\rho(y,S)>\delta/2$.
Since
$q(\supp q)=1$,
it follows that
\[
q\{y\in M\mid\rho(z,y)>\delta/2\}=1.\]
Let
$\kappa$
be the minimum of
$y\mapsto c_M(z,y)$
on the compact set
$C_\delta=\{y\in M\mid\rho(z,y)\geq\delta/2\}$.
The preceding estimate implies
$q(C_\delta)=1$,
so
$C_\delta$
is nonempty.
Since
$z\notin C_\delta$
and
$c_M(z,y)>0$
for every
$y\in C_\delta$,
continuity implies
$\kappa>0$.
Thus
$K^M_\lambda[q](z)\leq \exp(-\lambda\kappa)$,
proving \eqref{eq:cost-insertion-lower}.
\end{proof}

For
$z\in M$
and
$0\leq t<1$,
put
$\mu_t=(1-t)\mu+t\delta_z$.
We first show that
$\RateDistortionValue{\lambda}(\boldsymbol{M},\mu_t)-(1-t)\RateDistortionValue{\lambda}(\boldsymbol{M},\mu)$
is nonnegative (\Cref{lem:cost-direction-nonnegative}).
After division by
$t>0$,
the limit as
$t\downarrow0$
is the right derivative of this difference at zero.
Combining the formula for the derivative in \Cref{lem:cost-insertion},
\eqref{eq:cost-insertion-limit},
with \eqref{eq:cost-insertion-lower} bounds it from below when
$z\notin\supp\mu$.

\begin{lemma}\label{lem:cost-direction-nonnegative}
Let
$\boldsymbol{M}=(M,c_M)$
be a compact space with a continuous semi-metric and let
$\lambda>0$.
For
$\mu\in\ProbabilityMeasures(M)$,
$z\in M$,
and
$0<t<1$
set
$\mu_t=(1-t)\mu+t\delta_z$.
Then
$\RateDistortionValue{\lambda}(\boldsymbol{M},\mu_t)-(1-t)\RateDistortionValue{\lambda}(\boldsymbol{M},\mu)\geq0$.
\end{lemma}
\begin{proof}
Concavity and
$\RateDistortionValue{\lambda}(\boldsymbol{M},\delta_z)=0$
imply
\[
\RateDistortionValue{\lambda}(\boldsymbol{M},\mu_t)\geq(1-t)\RateDistortionValue{\lambda}(\boldsymbol{M},\mu)+t\RateDistortionValue{\lambda}(\boldsymbol{M},\delta_z)
=(1-t)\RateDistortionValue{\lambda}(\boldsymbol{M},\mu),
\]
as required.
\end{proof}

\begin{theorem}[{Danskin's theorem in the formulation of Bernhard and Rapaport, \cite[Theorem~1, p.~1163]{BernhardRapaport1995}}]\label{thm:danskin}
Let
$Q$
be a nonempty compact space,
let
$n\geq1$
be an integer,
and let
$g\colon\R^n\times Q\to\R$
be continuous.
Assume that
$x\mapsto g(x,q)$
is differentiable for each
$q\in Q$
and that
$(x,q)\mapsto\nabla_xg(x,q)$
is continuous from
$\R^n\times Q$
with the product topology to
$\R^n$.
Put
$m(x)=\max_{q\in Q}g(x,q)$
and
$Q_x=\{q\in Q\mid g(x,q)=m(x)\}$.
Then for every
$x,h\in\R^n$
we have
\[
 \lim_{t\downarrow0}\frac{m(x+th)-m(x)}t
   =\max_{q\in Q_x}\langle\nabla_xg(x,q),h\rangle.
\]
\end{theorem}

\begin{proposition}\label{lem:cost-insertion}
Let
$\boldsymbol{M}=(M,c_M)$
be a compact space with a continuous semi-metric,
let
$\mu\in\ProbabilityMeasures(M)$
and
$z\in M$,
and fix
$\lambda>0$.
Write
$\mathcal Q^M_\lambda(\mu)$
for the set of minimizers in \eqref{eq:cost-functional}.
For
$0<t<1$
put
$\mu_t=(1-t)\mu+t\delta_z$.
Then
\begin{equation}\label{eq:cost-insertion-limit}
\lim_{t\downarrow0}
\frac{\RateDistortionValue{\lambda}(\boldsymbol{M},\mu_t)-(1-t)\RateDistortionValue{\lambda}(\boldsymbol{M},\mu)}{t}
=\min_{q\in\mathcal Q^M_\lambda(\mu)}f^M_{\lambda,q}(z).\end{equation}
\end{proposition}
\begin{proof}
Set
$v=\RateDistortionValue{\lambda}(\boldsymbol{M},\mu)$.
For
$t\in\R$
and
$q\in\ProbabilityMeasures(M)$
define
\[
G(t,q)=(1-t)(J^M_\lambda(\mu,q)-v)+t f^M_{\lambda,q}(z),
\qquad H(t)=\min_{q\in\ProbabilityMeasures(M)} G(t,q).
\]
Then
$H(0)=0$,
and
$H(t)=\RateDistortionValue{\lambda}(\boldsymbol{M},\mu_t)-(1-t)v$
for
$0<t<1$.
Fixing
$q$
and differentiating with respect to
$t$
yields
\[
 \partial_tG(t,q)=f^M_{\lambda,q}(z)-J^M_\lambda(\mu,q)+v.
\]
The right side depends only on
$q$.
With
$\ProbabilityMeasures(M)$
in its weak topology,
$q\mapsto J^M_\lambda(\mu,q)$
is continuous by \Cref{lem:cost-continuity} and
$q\mapsto f^M_{\lambda,q}(z)$
is continuous by \eqref{eq:cost-uniform-continuity}.
Thus both functions
$G,\partial_tG\colon\R\times\ProbabilityMeasures(M)\to\R$
are continuous in the product topology.

The space
$\ProbabilityMeasures(M)$
is nonempty and compact (\Cref{lem:probability}).
Apply \Cref{thm:danskin} with
$n=1$,
$g=-G$,
$x=0$,
and
$h=1$.
Then
$m=-H$.
Since
$G(0,q)=J^M_\lambda(\mu,q)-v$,
we have
$Q_0=\mathcal Q^M_\lambda(\mu)$.
Hence
\[
\lim_{t\downarrow0}\frac{H(t)-H(0)}{t}=\min_{q\in\mathcal Q^M_\lambda(\mu)}\partial_tG(0,q)
=\min_{q\in\mathcal Q^M_\lambda(\mu)}f^M_{\lambda,q}(z).
\]
The last equality uses
$J^M_\lambda(\mu,q)=v$
and proves \eqref{eq:cost-insertion-limit}.
\end{proof}

By \Cref{lem:cost-sublinear},
the quantity
$\RateDistortionValue{\lambda}(\boldsymbol{M},\mu)/\lambda$
tends to zero as
$\lambda\to\infty$.
In the next section we sum these terms over several scales.
Convergence of the series depends on the choice of scales.

\begin{example}\label{ex:two-point-scale-series}
Let
$\MetricSpace{M}{d}$
be the two-point space with
$M=\{0,1\}$
and
$d(x,y)=\mathbf1_{\{x\ne y\}}$,
and put
$\boldsymbol{M}=(M,d)$.
If
$\mu$
is the uniform probability measure and
$\lambda_j=j+1$,
then the series
$\sum_{j=0}^\infty\RateDistortionValue{\lambda_j}(\boldsymbol{M},\mu)/\lambda_j$
diverges.
\end{example}
\begin{proof}
For every
$q\in\ProbabilityMeasures(M)$
we have
$K^M_\lambda[q](0)+K^M_\lambda[q](1)=1+\exp(-\lambda)$.
For the uniform measure
$\mu$
the value
$J^M_\lambda(\mu,q)$
is
$-1/2$
times the logarithm of the product of these two kernel values.
By the arithmetic--geometric mean inequality,
the product is largest when the two values agree.
Equality is attained at
$q=\mu$.
Hence
\[
 \RateDistortionValue{\lambda}(\boldsymbol{M},\mu)=\log\frac{2}{1+\exp(-\lambda)}
 \ \longrightarrow\ \log 2\qquad(\lambda\to\infty).
\]
Taking
$\lambda_j=j+1$,
for all sufficiently large
$j$
the
$j$th
term is at least
$(\log 2)/(2(j+1))$,
so the series diverges.
\end{proof}

The same uniform two-point space shows that the constants in \Cref{prop:cost-small-scale-distortion,cor:cost-small-scale-information} are sharp.
Here
$C=1$
and
$\Delta_{\max}=1/2$.
Let
$\pi^\lambda$
be the coupling given by \eqref{eq:cost-coupling} for the minimizer
$q=\mu$.
Since distortion is the indicator of a reproduction error,
its mean is
\[
 \bar c_M(\pi^\lambda)=\frac{1}{1+\exp(\lambda)}
 =\frac12-\frac{\lambda}{4}+O(\lambda^2)
 \qquad(\lambda\downarrow0).
\]
Moreover,
$\RateDistortionValue{\lambda}(\boldsymbol{M},\mu)=\log(2/(1+\exp(-\lambda)))=\lambda/2-\lambda^2/8+O(\lambda^3)$
yields
$I_{\pi^\lambda}=\RateDistortionValue{\lambda}(\boldsymbol{M},\mu)-\lambda\bar c_M(\pi^\lambda)=\lambda^2/8+O(\lambda^3)$.
Consequently,
\begin{equation}\label{eq:cost-sharp-binary}
 \lim_{\lambda\downarrow0}\frac{\Delta_{\max}-\bar c_M(\pi^\lambda)}{\lambda}=\frac14,
 \qquad \lim_{\lambda\downarrow0}\frac{I_{\pi^\lambda}}{\lambda^2}=\frac18,
\end{equation}
so neither upper bound allows a smaller coefficient.

If the distance on these two points is replaced by
$a d$
with
$a>0$,
the parameter
$\lambda$
in the exponential kernel becomes
$a\lambda$.
Thus even for the same underlying set
$M$
and the same uniform measure
$\mu$,
the value
$\RateDistortionValue{\lambda}((M,a d),\mu)=\log(2/(1+\exp(-a\lambda)))$
depends on
$a$.
\section{Probability measures compatible with sums of semi-metrics}\label{sec:cost-measures}
We now use the estimates of Section~\ref{sec:cost-information} to select the probability measures for cancellation.
Choose a common sequence
$\lambda_j\to\infty$
for the prescribed at most countable family.
For each
$\boldsymbol{M}=(M,c_M)$,
denote the measure maximizing the sum of
$\RateDistortionValue{\lambda_j}(\boldsymbol{M},\mu)/\lambda_j$
by
$\mu_{\boldsymbol{M}}$.
Its subscript is the pair
$\boldsymbol{M}$,
so distinct semi-metrics on the same underlying set remain distinguishable.
Common scales allow us to compare the same terms on the factors and on their product.
For two distinct input measures,
$\RateDistortionValue{\lambda_j}(\boldsymbol{M},\cdot)$
satisfies the strict concavity inequality for all sufficiently large
$j$.
Each term is concave and each coefficient positive,
so the multiscale sum is strictly concave and its maximizer is unique.
For the product of
$\boldsymbol{A}=(A,c_A)$
and
$\boldsymbol{B}=(B,c_B)$
we prove subadditivity on arbitrary couplings and additivity on product measures.
Consequently
$\mu_{\boldsymbol{A}}\otimes\mu_{\boldsymbol{B}}$
maximizes the functional over all probability measures on the product.
Uniqueness yields both factorization on products and invariance under semi-metric-preserving bijections (\Cref{prop:cost-compatible-finite-family}).
In the next section we use these properties to compare the pushforwards that record the pairwise semi-metric values in each factor.

Let
$\boldsymbol{M}=(M,c_M)$
be a compact space with a continuous semi-metric and let
$\{\lambda_j\}_{j\geq0}$
be an increasing sequence of positive numbers tending to infinity.
For each
$\mu\in\ProbabilityMeasures(M)$
define
$\Psi_{\boldsymbol{M}}\colon\ProbabilityMeasures(M)\to[0,+\infty]$
by
\begin{equation}\label{eq:cost-maximizing-functional}
\Psi_{\boldsymbol{M}}(\mu)=\sum_{j=0}^{\infty}\frac{\RateDistortionValue{\lambda_j}(\boldsymbol{M},\mu)}{\lambda_j},
\end{equation}
and call it the \emph{multiscale rate--distortion functional}.

As \Cref{ex:two-point-scale-series} shows,
the series can diverge for some choices of scales.
We next choose common scales such that the series converges uniformly to a finite function on each prescribed space.

\begin{lemma}\label{lem:cost-common-scales}
Let
$\mathcal F$
be an at most countable family of compact spaces with continuous semi-metrics.
Then there is an increasing sequence
$\{\lambda_j\}_{j\geq0}$
of positive numbers tending to infinity such that for every
$(M,c_M)\in\mathcal F$
the series in \eqref{eq:cost-maximizing-functional} converges uniformly on
$\ProbabilityMeasures(M)$
to a finite function.
\end{lemma}
\begin{proof}
If
$\mathcal F$
is empty,
any increasing sequence tending to infinity will do.
Otherwise enumerate
$\mathcal F$
as
$\{\boldsymbol{M}_i\}_{i\in\Z_{\ge 0}}$,
with
$\boldsymbol{M}_i=(M_i,c_i)$,
repeating terms if the family is finite.
By \Cref{lem:cost-sublinear},
for each
$i$
we have
$b_{\boldsymbol{M}_i}(\lambda)/\lambda\to0$
as
$\lambda\to\infty$.
At stage
$j$,
use this limit for the first
$j+1$
spaces to choose
$\lambda_j$
large enough that
\begin{equation}\label{eq:cost-common-scales}
\lambda_j\geq2^{j+1},\qquad
\max_{0\leq i\leq j}\frac{b_{\boldsymbol{M}_i}(\lambda_j)}{\lambda_j}\leq2^{-(j+1)}.
\end{equation}
For
$j\geq1$,
also require
$\lambda_j>\lambda_{j-1}$.
Fix
$\boldsymbol{M}_i=(M_i,c_i)\in\mathcal F$.
By the definition in \eqref{eq:cost-maximal-value},
$b_{\boldsymbol{M}_i}(\lambda_j)$
is the maximum of
$\RateDistortionValue{\lambda_j}(\boldsymbol{M}_i,\cdot)$.
Thus \eqref{eq:cost-common-scales} yields,
for every
$\mu\in\ProbabilityMeasures(M_i)$
and every
$j\geq i$,
\[
 0\leq\frac{\RateDistortionValue{\lambda_j}(\boldsymbol{M}_i,\mu)}{\lambda_j}
 \leq\frac{b_{\boldsymbol{M}_i}(\lambda_j)}{\lambda_j}\leq 2^{-(j+1)}.
\]
The bound is independent of
$\mu$
and
$\sum_{j=i}^{\infty}2^{-(j+1)}<\infty$.
There are only finitely many terms with
$j<i$
and each is bounded by
$b_{\boldsymbol{M}_i}(\lambda_j)/\lambda_j$.
Hence the series in \eqref{eq:cost-maximizing-functional} converges uniformly on
$\ProbabilityMeasures(M_i)$
to a finite function.
\end{proof}

\begin{lemma}\label{lem:cost-series-continuity}
Let
$\boldsymbol{M}=(M,c_M)$
be a compact space with a continuous semi-metric and let
$\{\lambda_j\}_{j\geq0}$
be an increasing sequence of positive numbers tending to infinity.
If the series in \eqref{eq:cost-maximizing-functional} converges uniformly on
$\ProbabilityMeasures(M)$
to a finite-valued function,
then
$\Psi_{\boldsymbol{M}}$
is continuous.
\end{lemma}
\begin{proof}
Each partial sum is continuous by \Cref{lem:cost-value-continuity}.
The conclusion follows by uniform convergence.
\end{proof}

\begin{lemma}\label{lem:cost-series-strict}
Let
$\boldsymbol{M}=(M,c_M)$
be a compact space with a continuous semi-metric and let
$\{\lambda_j\}_{j\geq0}$
be an increasing sequence of positive numbers tending to infinity.
If the series in \eqref{eq:cost-maximizing-functional} converges uniformly on
$\ProbabilityMeasures(M)$
to a finite-valued function,
then
$\Psi_{\boldsymbol{M}}$
is strictly concave.
\end{lemma}
\begin{proof}
Take distinct
$\mu_0,\mu_1\in\ProbabilityMeasures(M)$
and a weight
$0<t<1$,
and set
$\mu_t=(1-t)\mu_0+t\mu_1$.
By \Cref{lem:cost-concavity},
for every
$j$
we have
\[
 \RateDistortionValue{\lambda_j}(\boldsymbol{M},\mu_t)
 \geq(1-t)\RateDistortionValue{\lambda_j}(\boldsymbol{M},\mu_0)+t\RateDistortionValue{\lambda_j}(\boldsymbol{M},\mu_1).
\]
Since
$\lambda_j\to\infty$,
\Cref{lem:cost-strictness} makes the inequality strict for all sufficiently large
$j$.
The terms
$\RateDistortionValue{\lambda_j}(\boldsymbol{M},\cdot)/\lambda_j$
are nonnegative at
$\mu_t,\mu_0,\mu_1$,
and the corresponding series have finite sums
$\Psi_{\boldsymbol{M}}(\mu_t)$,
$\Psi_{\boldsymbol{M}}(\mu_0)$,
and
$\Psi_{\boldsymbol{M}}(\mu_1)$.
After division by
$\lambda_j$,
the difference between the two sides of the preceding inequality is nonnegative for every
$j$
and positive for all sufficiently large
$j$.
The sum of the differences is therefore positive,
so
\[
\Psi_{\boldsymbol{M}}(\mu_t)>(1-t)\Psi_{\boldsymbol{M}}(\mu_0)+t\Psi_{\boldsymbol{M}}(\mu_1).
\]
\end{proof}

\begin{corollary}\label{lem:cost-maximizer}
Let
$\boldsymbol{M}=(M,c_M)$
be a compact space with a continuous semi-metric and let
$\{\lambda_j\}_{j\geq0}$
be an increasing sequence of positive numbers tending to infinity.
If the series in \eqref{eq:cost-maximizing-functional} converges uniformly on
$\ProbabilityMeasures(M)$
to a finite-valued function,
then
$\Psi_{\boldsymbol{M}}$
has a unique maximizing probability measure.
\end{corollary}
\begin{proof}
Existence follows from \Cref{lem:probability,lem:cost-series-continuity}.
If two distinct measures attained the maximum,
\Cref{lem:cost-series-strict} would make the value at their midpoint greater than the maximum.
\end{proof}

\begin{proposition}\label{lem:cost-maximizer-support}
Let
$\boldsymbol{M}=(M,c_M)$
be a compact space with a continuous semi-metric,
let
$\{\lambda_j\}_{j\geq0}$
be an increasing sequence of positive numbers tending to infinity,
and take
$\mu\in\ProbabilityMeasures(M)$.
If the series in \eqref{eq:cost-maximizing-functional} converges uniformly on
$\ProbabilityMeasures(M)$
to a finite-valued function and
$\mu$
maximizes
$\Psi_{\boldsymbol{M}}$,
then
$\supp\mu=M$.
\end{proposition}
\begin{proof}
If
$M$
is a singleton its only probability measure has full support.

For the sake of contradiction,
suppose that the support of a maximizing measure
$\mu$
omits a point
$z$.
Choose a metric
$\rho$
compatible with the topology of
$M$
and apply \Cref{cor:cost-off-support} on
$\MetricSpace{M}{\rho}$
to obtain
$\kappa>0$
and a threshold for the parameter.
For
$0<t<1$
put
$\mu_t=(1-t)\mu+t\delta_z$.
For
$\lambda>0$
and
$0<t<1$
write
\begin{equation}\label{eq:cost-variation-quotient}
H_\lambda(t)=\frac{\RateDistortionValue{\lambda}(\boldsymbol{M},\mu_t)-(1-t)\RateDistortionValue{\lambda}(\boldsymbol{M},\mu)}{t}.\end{equation}
For every
$0<t<1$,
uniform convergence and \Cref{lem:cost-direction-nonnegative} imply
\begin{equation}\label{eq:cost-maximizer-variation}
\frac{\Psi_{\boldsymbol{M}}(\mu_t)-(1-t)\Psi_{\boldsymbol{M}}(\mu)}{t}
=\sum_{j=0}^{\infty}\frac{H_{\lambda_j}(t)}{\lambda_j}\geq0.\end{equation}
By \Cref{cor:cost-off-support} and \Cref{lem:cost-insertion} there exists
$j_0\in\Z_{\ge 0}$
such that for every
$j\geq j_0$
we have
\begin{equation}\label{eq:cost-variation-lower}
\lim_{t\downarrow0}\frac{H_{\lambda_j}(t)}{\lambda_j}\geq\kappa.\end{equation}
Fix any integer
$N\geq j_0$.
In \eqref{eq:cost-maximizer-variation} keep only the terms from
$j_0$
to
$N$
and use \eqref{eq:cost-variation-lower} to obtain
\[
\liminf_{t\downarrow0}
\frac{\Psi_{\boldsymbol{M}}(\mu_t)-(1-t)\Psi_{\boldsymbol{M}}(\mu)}{t}
\geq(N-j_0+1)\kappa.\]
Letting
$N\to\infty$
shows that this lower limit is infinite.
But maximality of
$\mu$
implies for every
$0<t<1$
that
\[
\frac{\Psi_{\boldsymbol{M}}(\mu_t)-(1-t)\Psi_{\boldsymbol{M}}(\mu)}{t}
\leq\frac{\Psi_{\boldsymbol{M}}(\mu)-(1-t)\Psi_{\boldsymbol{M}}(\mu)}{t}=\Psi_{\boldsymbol{M}}(\mu)<\infty.
\]
This contradiction proves full support.
\end{proof}

Let
$\boldsymbol{M}=(M,c_M)$
be a finite semi-metric space with points
$x_0,\ldots,x_{N-1}$
and positive input frequencies
$f_i=\mu(\{x_i\})$.
Following Bavaud,
put
$d_{ij}=c_M(x_i,x_j)$
and
$\beta=\lambda$.
Let
$\mathcal T_N$
consist of transition matrices
$Z=(z_{ij})_{0\leq i,j<N}$
satisfying
$z_{ij}\geq0$
for
$0\leq i,j<N$
and
$\sum_{j=0}^{N-1}z_{ij}=1$
for
$0\leq i<N$.
Put
$\rho_j=\sum_{i=0}^{N-1}f_i z_{ij}$
for the probability of reproducing
$x_j$.
Bavaud's \emph{effective entropy} is the following minimum (\cite[Eqs.~(2)--(6)]{Bavaud2022EffectiveEntropy}).
\[
E(f)=\min_{Z\in\mathcal T_N}\left\{
 \sum_{\substack{0\leq i,j<N\\z_{ij}>0}} f_i z_{ij}\log\frac{z_{ij}}{\rho_j}
 +\lambda\sum_{0\leq i,j<N}f_i z_{ij}\,d_{ij}\right\}.
\]
Joint measures with first marginal
$f$
correspond bijectively to transition matrices by
$\pi_{ij}=f_i z_{ij}$.
The first term is the mutual information of
$\pi$
and the second is
$\lambda$
times the mean distortion.
Hence \eqref{eq:cost-variational} yields
$E(f)=\RateDistortionValue{\lambda}(\boldsymbol{M},\mu)$.
Bavaud defined the similarity matrix of a product as the Kronecker product of the factor matrices (\cite[Eq.~(31)]{Bavaud2022EffectiveEntropy}) and proved subadditivity of
$E$
and additivity on product measures (\cite[Theorem~11]{Bavaud2022EffectiveEntropy}).

For the sum distortion \eqref{eq:sum-cost},
the product of optimal reproduction measures on the factors yields an upper bound for an arbitrary joint input measure.
For a product input measure the two input coordinates are independent,
and tensorization of mutual information yields the reverse inequality.

\begin{proposition}\label{lem:cost-tensor}
Let
$\boldsymbol{A}=(A,c_A)$
and
$\boldsymbol{B}=(B,c_B)$
be compact spaces with continuous semi-metrics and let
$\lambda>0$.
Write
$\alpha,\beta$
for the marginals of
$\nu\in\ProbabilityMeasures(A\times B)$.
Then
\begin{equation}\label{eq:cost-subadditivity}
\RateDistortionValue{\lambda}(\boldsymbol{A}\times\boldsymbol{B},\nu)\leq \RateDistortionValue{\lambda}(\boldsymbol{A},\alpha)+\RateDistortionValue{\lambda}(\boldsymbol{B},\beta).\end{equation}
\end{proposition}
\begin{proof}
Let
$\nu\in\ProbabilityMeasures(A\times B)$
have marginals
$\alpha,\beta$.
Take minimizers
$q_0,q_1$
of
$J^{A}_\lambda(\alpha,\cdot)$
and
$J^{B}_\lambda(\beta,\cdot)$,
respectively.
Equip
$A\times B$
with the sum of the semi-metrics in \eqref{eq:sum-cost}.
For each
$(x,y)\in A\times B$,
the integral in \eqref{eq:cost-kernel-integral} factors as
\[
 K^{A\times B}_\lambda[q_0\otimes q_1](x,y)=K^{A}_\lambda[q_0](x)K^{B}_\lambda[q_1](y).
\]
Taking negative logarithms and integrating against
$\nu$
yields
\[
J^{A\times B}_\lambda(\nu,q_0\otimes q_1)
=J^{A}_\lambda(\alpha,q_0)+J^{B}_\lambda(\beta,q_1).
\]
By our choice of
$q_0,q_1$
the right side is the sum of the minima on the factors.
The measure
$q_0\otimes q_1$
is an admissible candidate on the product,
so
$\RateDistortionValue{\lambda}(\boldsymbol{A}\times\boldsymbol{B},\nu)\leq J^{A\times B}_\lambda(\nu,q_0\otimes q_1)$.
This proves \eqref{eq:cost-subadditivity}.
\end{proof}

\begin{proposition}\label{lem:cost-tensor-additivity}
Let
$\boldsymbol{A}=(A,c_A)$
and
$\boldsymbol{B}=(B,c_B)$
be compact spaces with continuous semi-metrics and let
$\lambda>0$.
Then for
$\alpha\in\ProbabilityMeasures(A)$
and
$\beta\in\ProbabilityMeasures(B)$
we have
\begin{equation}\label{eq:cost-additivity}
\RateDistortionValue{\lambda}(\boldsymbol{A}\times\boldsymbol{B},\alpha\otimes\beta)
=\RateDistortionValue{\lambda}(\boldsymbol{A},\alpha)+\RateDistortionValue{\lambda}(\boldsymbol{B},\beta).\end{equation}
\end{proposition}
\begin{proof}
Let
$\pi$
be any coupling on
$(A\times B)^2$
with first marginal
$\alpha\otimes\beta$.
On the probability space
$((A\times B)^2,\mathcal B((A\times B)^2),\pi)$,
let
$X,Y,\widehat X,\widehat Y$
be the measurable coordinate projections sending
$((x,y),(a,b))$
to
$x,y,a,b$,
respectively,
and put
$U=(\widehat X,\widehat Y)$.
Since
$(X,Y)_*\pi=\alpha\otimes\beta$,
the maps
$X,Y$
are independent.
Tensorization of mutual information (\Cref{thm:information-tensorization}) and the data processing inequality (\Cref{thm:information-processing}) for the coordinate projections of
$U$
yield
\[
 I((X,Y);U)\geq I(X;U)+I(Y;U)
 \geq I(X;\widehat X)+I(Y;\widehat Y).
\]
By \eqref{eq:sum-cost} the mean distortion also splits as the sum of its two coordinate means.
The first marginals of
$(X,\widehat X)_*\pi$
and
$(Y,\widehat Y)_*\pi$
are
$\alpha,\beta$,
respectively.
By \Cref{prop:rate-distortion} the objective at
$\pi$
is therefore at least
$\RateDistortionValue{\lambda}(\boldsymbol{A},\alpha)+\RateDistortionValue{\lambda}(\boldsymbol{B},\beta)$.
Taking the infimum over
$\pi$
yields the reverse of the inequality in \Cref{lem:cost-tensor} and proves \eqref{eq:cost-additivity}.
\end{proof}

For minimizers
$q_A,q_B$
on the two factors,
the kernel product formula in the proof of \Cref{lem:cost-tensor} shows that
$J^{A\times B}_\lambda(\alpha\otimes\beta,q_A\otimes q_B)$
equals the right side of \eqref{eq:cost-additivity}.
Hence
$q_A\otimes q_B$
is a minimizer on the product.

Let
$\mathcal F$
be an at most countable family of compact spaces with continuous semi-metrics.
For each
$\boldsymbol{A}=(A,c_A)\in\mathcal F$
denote by
$\mu_{\boldsymbol{A}}$
a probability measure of full support on
$A$.
We call the family
$\{\mu_{\boldsymbol{A}}\}_{\boldsymbol{A}\in\mathcal F}$
\emph{product-compatible} if it satisfies the following two conditions.
\begin{enumerate}[label=\textup{(C\arabic*)},ref=\textup{(C\arabic*)}]
\item\label{item:cost-compatible-bijection}
For any
$\boldsymbol{A}=(A,c_A),\,\boldsymbol{B}=(B,c_B)\in\mathcal F$
and any semi-metric-preserving bijection
$v\colon A\to B$,
we have
$v_*\mu_{\boldsymbol{A}}=\mu_{\boldsymbol{B}}$.
\item\label{item:cost-compatible-product}
For any
$\boldsymbol{A}=(A,c_A),\,\boldsymbol{B}=(B,c_B),\,\boldsymbol{C}=(C,c_C)\in\mathcal F$
and any bijection
$u\colon A\times B\to C$
preserving the sum of the semi-metrics,
we have
$u_*(\mu_{\boldsymbol{A}}\otimes\mu_{\boldsymbol{B}})=\mu_{\boldsymbol{C}}$.
\end{enumerate}

\begin{theorem}\label{prop:cost-compatible-finite-family}
Let
$\mathcal F$
be an at most countable family of compact spaces
$\boldsymbol{A}=(A,c_A)$
with continuous semi-metrics.
Then there exists a product-compatible family
$\{\mu_{\boldsymbol{A}}\}_{\boldsymbol{A}\in\mathcal F}$
of probability measures of full support.
\end{theorem}
\begin{proof}
If
$\mathcal F=\emptyset$,
both conditions are vacuous.
Otherwise use \Cref{lem:cost-common-scales} to choose common scales such that on every space the series \eqref{eq:cost-maximizing-functional} converges uniformly to a finite function.
On each space take its maximizing measure,
which is unique and has full support by \Cref{lem:cost-maximizer,lem:cost-maximizer-support}.
By \Cref{lem:cost-homeomorphism},
a semi-metric-preserving bijection between such spaces is a homeomorphism.
Take
$\boldsymbol{A}=(A,c_A),\,\boldsymbol{B}=(B,c_B)\in\mathcal F$
and such a bijection
$v\colon A\to B$.
By \eqref{eq:cost-invariance} and the common choice of coefficients,
$\Psi_{\boldsymbol{B}}(v_*\nu)=\Psi_{\boldsymbol{A}}(\nu)$
for
$\nu\in\ProbabilityMeasures(A)$.
Since
$v_*$
is a bijection between
$\ProbabilityMeasures(A)$
and
$\ProbabilityMeasures(B)$,
\[
\Psi_{\boldsymbol{B}}(v_*\mu_{\boldsymbol{A}})=\max_{\nu\in\ProbabilityMeasures(A)}\Psi_{\boldsymbol{A}}(\nu)
=\max_{\rho\in\ProbabilityMeasures(B)}\Psi_{\boldsymbol{B}}(\rho).
\]
Uniqueness of the maximizer yields
$v_*\mu_{\boldsymbol{A}}=\mu_{\boldsymbol{B}}$,
proving condition~\ref{item:cost-compatible-bijection}.

Fix
$\boldsymbol{A}=(A,c_A),\,\boldsymbol{B}=(B,c_B),\,\boldsymbol{C}=(C,c_C)\in\mathcal F$
and a bijection
$u\colon A\times B\to C$
preserving the sum of the semi-metrics.
Let
$\nu\in\ProbabilityMeasures(A\times B)$
have first and second marginals
$\alpha,\beta$,
respectively.
By \eqref{eq:cost-invariance},
for each
$N\in\Z_{\ge 0}$
we have
\[
 \sum_{j=0}^{N}\frac{\RateDistortionValue{\lambda_j}(\boldsymbol{A}\times\boldsymbol{B},\nu)}{\lambda_j}
 =\sum_{j=0}^{N}\frac{\RateDistortionValue{\lambda_j}(\boldsymbol{C},u_*\nu)}{\lambda_j}.
\]
Since
$\boldsymbol{C}\in\mathcal F$,
the partial sums on
$\ProbabilityMeasures(C)$
converge uniformly to
$\Psi_{\boldsymbol{C}}$.
Composing with
$u_*\colon\ProbabilityMeasures(A\times B)\to\ProbabilityMeasures(C)$,
we see that both sides,
as functions of
$\nu\in\ProbabilityMeasures(A\times B)$,
converge uniformly to
$\nu\mapsto\Psi_{\boldsymbol{C}}(u_*\nu)$.
Applying \eqref{eq:cost-subadditivity} term by term yields
\begin{equation}\label{eq:cost-maximal-product-bound}
\begin{aligned}
 \Psi_{\boldsymbol{C}}(u_*\nu)=\Psi_{\boldsymbol{A}\times\boldsymbol{B}}(\nu)
 &\leq\Psi_{\boldsymbol{A}}(\alpha)+\Psi_{\boldsymbol{B}}(\beta)\\
 &\leq\Psi_{\boldsymbol{A}}(\mu_{\boldsymbol{A}})+\Psi_{\boldsymbol{B}}(\mu_{\boldsymbol{B}}),
\end{aligned}
\end{equation}
where the last inequality uses maximality on each factor.
By \eqref{eq:cost-additivity} the rightmost value is attained at
$\nu=\mu_{\boldsymbol{A}}\otimes\mu_{\boldsymbol{B}}$.
For every
$\sigma\in\ProbabilityMeasures(C)$,
taking
$\nu=(u^{-1})_*\sigma$
yields
$u_*\nu=\sigma$.
Thus
$u_*(\mu_{\boldsymbol{A}}\otimes\mu_{\boldsymbol{B}})$
maximizes
$\Psi_{\boldsymbol{C}}$
and equals
$\mu_{\boldsymbol{C}}$
by uniqueness.
This proves condition~\ref{item:cost-compatible-product}.
\end{proof}

Equip finite ordered products with the sum of the factor semi-metrics.
For
$\boldsymbol{A}=(A,c_A)$
and
$\boldsymbol{B}=(B,c_B)$,
identify the products by concatenating coordinates.
Compatibility with product measures then reads
\begin{equation}\label{eq:cost-compatible-product}
\mu_{\boldsymbol{A}\times\boldsymbol{B}}=\mu_{\boldsymbol{A}}\otimes\mu_{\boldsymbol{B}},\end{equation}
and compatibility with a semi-metric-preserving bijection
$u\colon A\to B$
reads
\begin{equation}\label{eq:cost-compatible-bijection}
u_*\mu_{\boldsymbol{A}}=\mu_{\boldsymbol{B}}.\end{equation}

\begin{corollary}\label{prop:cost-compatible-measures}
Let
$\{(M_i,c_i)\}_{i\in I}$
be an at most countable family of compact spaces with continuous semi-metrics.
Form all ordered products of a positive finite number of its members,
allowing repetition,
and use the sum of their semi-metrics.
Then there exists a family of full-support probability measures on all these products satisfying \eqref{eq:cost-compatible-product} and \eqref{eq:cost-compatible-bijection} simultaneously.
\end{corollary}
\begin{proof}
The set
$\mathcal I=\bigcup_{k=1}^{\infty}I^k$
of finite words is at most countable.
For a word
$\boldsymbol i=(i_0,\ldots,i_{k-1})$
put
$M_{\boldsymbol i}=\prod_{a=0}^{k-1}M_{i_a}$,
and for
$x,y\in M_{\boldsymbol i}$
define
$c_{\boldsymbol i}(x,y)=\sum_{a=0}^{k-1}c_{i_a}(x_a,y_a)$.
Set
$\boldsymbol{M}_{\boldsymbol i}=(M_{\boldsymbol i},c_{\boldsymbol i})$
and apply \Cref{prop:cost-compatible-finite-family} to the family
$\{\boldsymbol{M}_{\boldsymbol i}\}_{\boldsymbol i\in\mathcal I}$.
Compatibility with bijections yields \eqref{eq:cost-compatible-bijection}.
For any two words
$\boldsymbol i,\boldsymbol j\in\mathcal I$,
the bijection obtained by concatenating coordinates,
\[
\begin{aligned}
\iota_{\boldsymbol i,\boldsymbol j}\colon M_{\boldsymbol i}\times M_{\boldsymbol j}&\to M_{\boldsymbol i\boldsymbol j},\\
((x_0,\ldots,x_{k-1}),(y_0,\ldots,y_{l-1}))&\mapsto(x_0,\ldots,x_{k-1},y_0,\ldots,y_{l-1})
\end{aligned}
\]
preserves the sum semi-metric.
Product compatibility yields
$(\iota_{\boldsymbol i,\boldsymbol j})_*(\mu_{\boldsymbol{M}_{\boldsymbol i}}\otimes\mu_{\boldsymbol{M}_{\boldsymbol j}})=\mu_{\boldsymbol{M}_{\boldsymbol i\boldsymbol j}}$,
which under this identification is \eqref{eq:cost-compatible-product}.
\end{proof}

For each
$\boldsymbol{A}=(A,c_A)$
we call the measure
$\mu_{\boldsymbol{A}}$
selected in this corollary a \emph{product-compatible maximizing measure} for the prescribed family.
Together the measures form a \emph{product-compatible system of maximizing measures}.
The common scales may depend on the family.
For cancellation and uniqueness of roots we start with the finite family of factors that occur in the isometry.
\section{Cancellation and uniqueness of finite roots for products reducible to sums}\label{sec:general-products}
We now use the measures selected in the previous section to prove \Cref{thm:general-cancellation,prop:general-roots}.
We need quantities that multiply on products and determine the isometry class of a factor.
For a space
$\boldsymbol{M}=(M,c_M)$
with a continuous semi-metric,
push the product measure
$\mu^{\otimes m}$
on
$M^m$
forward under the map recording pairwise semi-metric values and take the Laplace transform
$L_t(\boldsymbol{M},\mu)$
of this pushforward.
The transform for the common factor is positive,
so we can divide by it.
For finite powers we take positive roots.
The resulting transform values determine the pushforward under the semi-metric matrix map.
On the image of
$h$,
the inverse
$h^{-1}$
sends each transformed distance to the original distance.
Pushing the measure of the transformed matrix forward under this entrywise inverse recovers the measure induced by the original distance matrix map.
We then apply the theorems to metrical functions with an additive generator and to
$\ell^p$
products with
$1\leq p<\infty$.

For a compact space
$\boldsymbol{M}=(M,c_M)$
with a continuous semi-metric,
a probability measure
$\mu\in\ProbabilityMeasures(M)$,
an integer
$m\geq2$,
and a nonnegative vector
$t=(t_{ij})_{0\leq i<j<m}$,
put
\begin{equation}\label{eq:cost-laplace}
L_t(\boldsymbol{M},\mu)=\int_{M^m}
\exp\left(-\sum_{0\leq i<j<m}t_{ij}c_M(z_i,z_j)\right)
\,d\mu^{\otimes m}(z_0,\ldots,z_{m-1}).\end{equation}
Define the semi-metric matrix map
$C_m^{c_M}\colon M^m\to[0,\infty)^{\binom m2}$
and the pushforward
$\nu_m$
of the product measure by
\[
C_m^{c_M}(z_0,\ldots,z_{m-1})=\bigl(c_M(z_i,z_j)\bigr)_{0\leq i<j<m},
\qquad \nu_m=(C_m^{c_M})_*(\mu^{\otimes m}).
\]
Then
$t\mapsto L_t(\boldsymbol{M},\mu)$
is the Laplace--Stieltjes transform of
$\nu_m$,
and
\[
L_t(\boldsymbol{M},\mu)=\int_{[0,\infty)^{\binom m2}}
 \exp\left(-\sum_{0\leq i<j<m}t_{ij}v_{ij}\right)\,d\nu_m((v_{ij})_{0\leq i<j<m})>0.
\]
When
$c_M$
is a metric and
$\supp\mu=M$,
this is the semicharacter
$\chi_t((M,c_M,\mu))$
of Evans and Molchanov (\cite[Eq.~(3.1)]{EvansMolchanov2014}).
As a function of the measured triple
$(M,c_M,\mu)$
we also call
$L_t$
a \emph{Laplace semicharacter}.
After proving multiplicativity,
we recover the pushforward under the distance matrix map from the values on the positive integer lattice.

\begin{proposition}\label{lem:cost-laplace-product}
Let
$\boldsymbol{A}=(A,c_A)$
and
$\boldsymbol{B}=(B,c_B)$
be compact spaces with continuous semi-metrics,
let
$\alpha\in\ProbabilityMeasures(A)$
and
$\beta\in\ProbabilityMeasures(B)$
be probability measures,
and fix an integer
$m\geq2$
and a vector
$t\in[0,\infty)^{\binom m2}$.
Then
\begin{equation}\label{eq:cost-laplace-product}
L_t(\boldsymbol{A}\times\boldsymbol{B},\alpha\otimes\beta)
=L_t(\boldsymbol{A},\alpha)L_t(\boldsymbol{B},\beta).
\end{equation}
\end{proposition}
\begin{proof}
Let
$\tau\colon(A\times B)^m\to A^m\times B^m$
reorder the coordinates,
taking
$((x_i,y_i))_{0\leq i<m}$
to
$((x_i)_{0\leq i<m},(y_i)_{0\leq i<m})$.
By definition of product measures,
\[
\tau_*\bigl((\alpha\otimes\beta)^{\otimes m}\bigr)
=\alpha^{\otimes m}\otimes\beta^{\otimes m}.
\]
By \eqref{eq:sum-cost} the integrand in these coordinates is
\[
\exp\left(-\sum_{0\leq i<j<m}t_{ij}c_A(x_i,x_j)\right)
\exp\left(-\sum_{0\leq i<j<m}t_{ij}c_B(y_i,y_j)\right).
\]
The first factor depends only on the
$A^m$
coordinates and the second only on the
$B^m$
coordinates.
Thus the integral is
$L_t(\boldsymbol{A},\alpha)L_t(\boldsymbol{B},\beta)$.
\end{proof}

\begin{proposition}\label{lem:cost-laplace-reconstruction}
Let
$\MetricSpace{X}{d}$
and
$\MetricSpace{Y}{e}$
be compact metric spaces,
and let
$h\colon[0,\infty)\to[0,\infty)$
be continuous and strictly increasing with
$h(0)=0$.
Put
$\boldsymbol{X}=(X,h\circ d)$
and
$\boldsymbol{Y}=(Y,h\circ e)$,
and let
$\alpha\in\ProbabilityMeasures(X)$
and
$\beta\in\ProbabilityMeasures(Y)$
have full support on their respective spaces.
If
$L_t(\boldsymbol{X},\alpha)=L_t(\boldsymbol{Y},\beta)$
for every integer
$m\geq2$
and every
$t\in\Z_{>0}^{\binom m2}$,
then
$\MetricSpace{X}{d}\cong\MetricSpace{Y}{e}$.
\end{proposition}
\begin{proof}
Fix
$m\geq2$
and set
$I=\{(i,j)\mid 0\leq i<j<m\}$.
Let
$(M,\delta,\sigma)$
stand for either
$(X,d,\alpha)$
or
$(Y,e,\beta)$,
and denote the pushforward under the transformed matrix map by
$\eta_m^{\delta,\sigma}=(C_m^{h\circ\delta})_*(\sigma^{\otimes m})$.
For each
$k\in\Z_{>0}^{I}$
we have
\begin{equation}\label{eq:cost-laplace-integer-moments}
 L_k((M,h\circ\delta),\sigma)
 =\int_{[0,\infty)^I}\exp\left(-\sum_{0\leq i<j<m}k_{ij}v_{ij}\right)\,d\eta_m^{\delta,\sigma}(v).
\end{equation}
By hypothesis the Laplace transforms of
$\eta_m^{d,\alpha}$
and
$\eta_m^{e,\beta}$
agree on
$\Z_{>0}^{I}$.
Applying \Cref{thm:lin-dou-laplace} with
$n=|I|=\binom m2$
yields
$\eta_m^{d,\alpha}=\eta_m^{e,\beta}$.
Set
$D=\max\{\diam_d X,\diam_e Y\}$
and
$Q=[0,h(D)]^I$.
Since
$C_m^{h\circ\delta}$
takes values in
$Q$,
the restriction
$\eta_m^{\delta,\sigma}|_Q$
of
$\eta_m^{\delta,\sigma}$
to
$Q$
is a probability measure on
$Q$.
The function
$h$
is a homeomorphism from
$[0,D]$
onto
$[0,h(D)]$.
Hence the map
$G\colon Q\to\R^I$
defined by
$G(v)=(h^{-1}(v_{ij}))_{0\leq i<j<m}$
satisfies
$G\circ C_m^{h\circ\delta}=D_m^\delta$.
Consequently,
\[
 \mathcal L_m(\MetricSpace{X}{d},\alpha)=G_*(\eta_m^{d,\alpha}|_Q)
 =G_*(\eta_m^{e,\beta}|_Q)=\mathcal L_m(\MetricSpace{Y}{e},\beta).
\]
This holds for every
$m\geq2$.
Full support and \Cref{lem:reconstruction} imply
$\MetricSpace{X}{d}\cong\MetricSpace{Y}{e}$.
\end{proof}

The index set
$\bigcup_{m=2}^{\infty}(\{m\}\times\Z_{>0}^{\binom m2})$
used for reconstruction is countable.
We show that isometry of products implies equality of the factor semicharacters at all these indices.

\begin{proof}[Proof of \Cref{thm:general-cancellation}]
Let
$u\colon \MetricSpace{X\times K}{d\times_F \rho}\to \MetricSpace{Y\times K}{e\times_F \rho}$
be an isometry.
Equip the three factors with the semi-metrics
$c_X=h\circ d$,
$c_Y=h\circ e$,
and
$c_K=h\circ\rho$.
By assumption
$d\times_F\rho$
and
$e\times_F\rho$
are metrics.
Since
$F$
is continuous,
\Cref{lem:product-topology} shows that they induce the respective product topologies.
Thus
$u$
is a homeomorphism in those topologies.
For
$z,w\in X\times K$,
preservation of distance reads
\[
\psi(c_{Y\times K}(u(z),u(w)))=\psi(c_{X\times K}(z,w)).\]
By injectivity of
$\psi$,
the map
$u$
preserves the sum of the semi-metrics.
Apply \Cref{prop:cost-compatible-measures} to the factors
$\boldsymbol{X}=(X,c_X)$,
$\boldsymbol{Y}=(Y,c_Y)$,
and
$\boldsymbol{K}=(K,c_K)$.
For each integer
$m\geq2$
and vector
$t\in\Z_{>0}^{\binom m2}$
we compare semicharacters.
By \eqref{eq:cost-compatible-product} and \eqref{eq:cost-compatible-bijection} we have
$u_*(\mu_{\boldsymbol{X}}\otimes\mu_{\boldsymbol{K}})=\mu_{\boldsymbol{Y}}\otimes\mu_{\boldsymbol{K}}$.
Since
$u$
preserves the sum of the semi-metrics,
we can apply \Cref{lem:sample-array-pushforward} to the two product spaces and
$u$.
Integrating
$v\mapsto\exp(-\sum_{0\leq i<j<m}t_{ij}v_{ij})$
against the resulting pushforwards yields
$L_t(\boldsymbol{X}\times\boldsymbol{K},\mu_{\boldsymbol{X}}\otimes\mu_{\boldsymbol{K}})=L_t(\boldsymbol{Y}\times\boldsymbol{K},\mu_{\boldsymbol{Y}}\otimes\mu_{\boldsymbol{K}})$.
By \eqref{eq:cost-laplace-product},
\[
L_t(\boldsymbol{X},\mu_{\boldsymbol{X}})L_t(\boldsymbol{K},\mu_{\boldsymbol{K}})
=L_t(\boldsymbol{Y},\mu_{\boldsymbol{Y}})L_t(\boldsymbol{K},\mu_{\boldsymbol{K}}).\]
The common factor satisfies
$L_t(\boldsymbol{K},\mu_{\boldsymbol{K}})>0$,
so division yields
$L_t(\boldsymbol{X},\mu_{\boldsymbol{X}})=L_t(\boldsymbol{Y},\mu_{\boldsymbol{Y}})$.
By \Cref{lem:cost-laplace-reconstruction} we conclude
$\MetricSpace{X}{d}\cong \MetricSpace{Y}{e}$.
\end{proof}

\begin{proof}[Proof of \Cref{prop:general-roots}]
Equip
$X$
and
$Y$
with the continuous semi-metrics
$h\circ d,h\circ e$,
respectively.
Since
$F_n$
is continuous,
\Cref{lem:product-topology} shows that
$d_{F_n}$
and
$e_{F_n}$
induce the product topologies.
By injectivity of
$\psi$,
the isometry
$u\colon\MetricSpace{X^n}{d_{F_n}}\to\MetricSpace{Y^n}{e_{F_n}}$
between the two
$n$-fold
products preserves the sum of the semi-metrics.
Apply \Cref{prop:cost-compatible-measures} to the factors
$\boldsymbol{X}=(X,h\circ d)$
and
$\boldsymbol{Y}=(Y,h\circ e)$.
Equip their finite ordered products with the product topology and the sum of the coordinate semi-metrics.
Denote the two
$n$th
powers with this structure by
$\boldsymbol{X}^n,\boldsymbol{Y}^n$.
For each
$m\geq2$
and each vector
$t\in\Z_{>0}^{\binom m2}$
we compare semicharacters.
Iterating \eqref{eq:cost-compatible-product} and applying \eqref{eq:cost-compatible-bijection} to
$u$
yields
$u_*(\mu_{\boldsymbol{X}}^{\otimes n})=\mu_{\boldsymbol{Y}}^{\otimes n}$.
Apply \Cref{lem:sample-array-pushforward} to the product measures and
$u$,
and take Laplace transforms of the pushforwards to obtain
$L_t(\boldsymbol{X}^n,\mu_{\boldsymbol{X}}^{\otimes n})=L_t(\boldsymbol{Y}^n,\mu_{\boldsymbol{Y}}^{\otimes n})$.
Repeated application of \eqref{eq:cost-laplace-product} to both sides yields
\[
L_t(\boldsymbol{X},\mu_{\boldsymbol{X}})^n=L_t(\boldsymbol{Y},\mu_{\boldsymbol{Y}})^n.\]
Taking positive
$n$th
roots and applying \Cref{lem:cost-laplace-reconstruction} proves the assertion.
\end{proof}

\begin{corollary}\label{thm:general-square}
Let
$h,\psi\colon[0,\infty)\to[0,\infty)$
be continuous strictly increasing functions vanishing at zero and put
$F(s,t)=\psi(h(s)+h(t))$.
Let
$\MetricSpace{X}{d}$
and
$\MetricSpace{Y}{e}$
be nonempty compact metric spaces and assume that
$d\times_F d$
and
$e\times_F e$
are metrics on
$X^2$
and
$Y^2$,
respectively.
If
$\MetricSpace{X^2}{d\times_F d}\cong\MetricSpace{Y^2}{e\times_F e}$,
then
$\MetricSpace{X}{d}\cong\MetricSpace{Y}{e}$.
\end{corollary}
\begin{proof}
Take
$n=2$
in \Cref{prop:general-roots} and use
$F_2(s,t)=\psi(h(s)+h(t))=F(s,t)$.
\end{proof}

\subsection{Associative metrical functions}
The metrical functions used by Avgustinovich and Fon-Der-Flaass admit additive generators.
This representation allows us to apply \Cref{thm:general-cancellation} to their two-factor products.
We also show that the metric on the iterated
$n$th
power agrees with the metric defined directly from the coordinates in \Cref{prop:general-roots}.

\begin{definition}[{Avgustinovich and Fon-Der-Flaass, \cite[Definition~2]{Avgustinovich2000}}]\label{def:metrical}
A function
$F\colon[0,\infty)^2\to[0,\infty)$
is a \emph{metrical function} if for all nonnegative
$s,t,u,v$
the following conditions hold.
\begin{enumerate}[label=\textup{(M\arabic*)},ref=\textup{(M\arabic*)}]
\item\label{item:metrical-identity}
We have
$F(s,0)=F(0,s)=s$.
\item\label{item:metrical-strict}
The function
$F$
is strictly increasing in each coordinate.
\item\label{item:metrical-subadditive}
We have
$F(s+u,t+v)\leq F(s,t)+F(u,v)$.
\item\label{item:metrical-symmetric}
We have
$F(s,t)=F(t,s)$.
\item\label{item:metrical-associative}
We have
$F(F(s,t),u)=F(s,F(t,u))$.
\end{enumerate}
\end{definition}

Normalization on the axes and monotonicity in each coordinate already imply
$F(s,t)\geq\max\{s,t\}$
for every
$s,t\geq0$,
since
$F(s,t)\geq F(s,0)=s$
and
$F(s,t)\geq F(0,t)=t$.

\begin{lemma}[{Avgustinovich and Fon-Der-Flaass, \cite[p.~849, after Definition~3]{Avgustinovich2000}}]\label{lem:metrical-product}
Every metrical function is metric preserving in the sense of \Cref{def:metric-product}.
\end{lemma}
Homogeneity is not required in \Cref{def:metrical}.
Normalization,
coordinatewise monotonicity,
and subadditivity already imply continuity.

\begin{lemma}\label{lem:metrical-bounds}
Let
$F\colon[0,\infty)^2\to[0,\infty)$
satisfy
$F(s,0)=F(0,s)=s$.
If
$F$
is subadditive,
then for all
$s,t\geq0$
we have
\begin{equation}\label{eq:metrical-bounds}
F(s,t)\leq s+t.
\end{equation}
\end{lemma}
\begin{proof}
Indeed,
$F(s,t)\leq F(s,0)+F(0,t)=s+t$.
\end{proof}

\begin{lemma}\label{lem:metrical-continuity}
Let
$F\colon[0,\infty)^2\to[0,\infty)$
be nondecreasing in each coordinate.
If for all
$s,t,u,v\geq0$
we have
\[
F(s,0)=F(0,s)=s,\qquad
F(s+u,t+v)\leq F(s,t)+F(u,v),
\]
then for all
$s,t,u,v\geq0$
we have
\begin{equation}\label{eq:metrical-continuity}
|F(s,t)-F(u,v)|\leq|s-u|+|t-v|.\end{equation}
\end{lemma}
\begin{proof}
For nonnegative
$s,t,u,v$,
monotonicity,
subadditivity,
and \eqref{eq:metrical-bounds} imply
\begin{align*}
F(s,t)&\leq F(u+|s-u|,v+|t-v|)\\
&\leq F(u,v)+F(|s-u|,|t-v|)\\
&\leq F(u,v)+|s-u|+|t-v|.\end{align*}
Interchanging the pairs proves \eqref{eq:metrical-continuity}.
\end{proof}

This Lipschitz bound implies continuity of
$F$.

For a metrical function,
strict increase in each coordinate and associativity yield an additive representation.

\begin{proposition}\label{lem:metrical-generator}
Let
$F$
be a metrical function.
Then there exists a strictly increasing homeomorphism
$h\colon[0,\infty)\to[0,\infty)$
satisfying
$h(0)=0$
and,
for every
$s,t\geq0$,
the identity
\begin{equation}\label{eq:metrical-generator}
h(F(s,t))=h(s)+h(t).\end{equation}
\end{proposition}
\begin{proof}
By \Cref{lem:metrical-continuity} the function
$F$
is continuous,
and by \Cref{def:metrical} it is associative and strictly increasing in each argument.
Applying Acz\'el's representation theorem to this operation on the half-open interval
$[0,\infty)$
yields a continuous strictly increasing function
$h\colon[0,\infty)\to\R$
satisfying \eqref{eq:metrical-generator} (\cite[p.~59]{Aczel1948}).
Since
$F(0,0)=0$,
we have
$h(0)=2h(0)$,
hence
$h(0)=0$.
The image is an interval containing
$0$
and the positive number
$h(1)$,
and is closed under addition by \eqref{eq:metrical-generator}.
It therefore contains
$nh(1)$
for every integer
$n\geq1$.
By monotonicity of
$h$
the image equals
$[0,\infty)$,
and
$h$
is a homeomorphism of the half-line onto itself.
\end{proof}

For a metrical function
$F$,
a compact metric space
$\MetricSpace{X}{d}$,
and an integer
$n\geq1$,
write
$\MetricSpace{X^n}{d^{\times_F n}}$
for the
$n$th
power formed by iterating
$F$.
By associativity the distance is independent of parenthesization.

\begin{corollary}\label{cor:metrical-cancellation}
Let
$F$
be a metrical function and let
$\MetricSpace{X}{d}$,
$\MetricSpace{Y}{e}$,
and
$\MetricSpace{K}{\rho}$
be nonempty compact metric spaces.
If
$\MetricSpace{X\times K}{d\times_F \rho}\cong \MetricSpace{Y\times K}{e\times_F \rho}$,
then
$\MetricSpace{X}{d}\cong \MetricSpace{Y}{e}$.
\end{corollary}
\begin{proof}
Choose
$h$
as in \Cref{lem:metrical-generator} and apply \Cref{thm:general-cancellation} with
$\psi=h^{-1}$.
\end{proof}

\begin{corollary}\label{cor:metrical-roots}
Let
$F$
be a metrical function,
$n\geq2$
an integer,
and
$\MetricSpace{X}{d}$
and
$\MetricSpace{Y}{e}$
nonempty compact metric spaces.
If
$\MetricSpace{X^n}{d^{\times_F n}}\cong \MetricSpace{Y^n}{e^{\times_F n}}$,
then
$\MetricSpace{X}{d}\cong \MetricSpace{Y}{e}$.
\end{corollary}
\begin{proof}
Let
$v=h^{-1}$
be the inverse of the homeomorphism
$h$
in \Cref{lem:metrical-generator}.
Substituting
$s=v(a)$
and
$t=v(b)$
in \eqref{eq:metrical-generator} yields,
for every
$a,b\geq0$,
\begin{equation}\label{eq:dyadic-generator}
 v(a+b)=F(v(a),v(b)).
\end{equation}
For a compact metric space
$\MetricSpace{M}{d}$
and
$z,w\in M^n$
put
$a_i=h(d(z_i,w_i))$
for each
$0\leq i<n$.
Since
$v(a_i)=d(z_i,w_i)$,
iteration of \eqref{eq:dyadic-generator} yields
\[
 d^{\times_F n}(z,w)=v\left(\sum_{i=0}^{n-1} h(d(z_i,w_i))\right).
\]
By \Cref{lem:metrical-product} each step in the binary iteration defines a metric.
We can therefore apply \Cref{prop:general-roots} with
$\psi=v$.
\end{proof}

For compact metric spaces
$\MetricSpace{X}{d}$
and
$\MetricSpace{Y}{e}$
and for
$1\leq p<\infty$,
write
$\MetricSpace{X\times Y}{d\times_p e}$
for the product with metric
$(d^p+e^p)^{1/p}$.
For each integer
$n\geq1$
write
$\MetricSpace{X^n}{d^{\times_p n}}$
for the corresponding iterated power.
The following conclusions cover every finite
$p$
in this range.

\begin{corollary}\label{cor:finite-p-cancellation}
Let
$1\leq p<\infty$
and let
$\MetricSpace{X}{d}$,
$\MetricSpace{Y}{e}$,
and
$\MetricSpace{K}{\rho}$
be nonempty compact metric spaces.
If
$\MetricSpace{X\times K}{d\times_p \rho}\cong \MetricSpace{Y\times K}{e\times_p \rho}$,
then
$\MetricSpace{X}{d}\cong \MetricSpace{Y}{e}$.
\end{corollary}
\begin{proof}
By Minkowski's inequality the function
$F(s,t)=(s^p+t^p)^{1/p}$
defining the
$\ell^p$
product metric preserves metrics (see Kazukawa,
\cite[Example~3.7(1), p.~193]{Kazukawa2021}).
With
$h(t)=t^p$
and
$\psi(u)=u^{1/p}$
we have
$F(s,t)=\psi(h(s)+h(t))$,
and
$h,\psi$
are continuous strictly increasing functions vanishing at zero.
Hence \Cref{thm:general-cancellation} applies.
\end{proof}

Compactness is needed here.
Herburt constructed metric spaces for which a common factor cannot be cancelled even for
$p=2$
(\cite[Example~1.3, pp.~157--158]{Herburt1994}).

\begin{corollary}\label{cor:finite-p-roots}
Let
$1\leq p<\infty$,
let
$n\geq2$
be an integer,
and let
$\MetricSpace{X}{d}$
and
$\MetricSpace{Y}{e}$
be nonempty compact metric spaces.
If
$\MetricSpace{X^n}{d^{\times_p n}}\cong \MetricSpace{Y^n}{e^{\times_p n}}$,
then
$\MetricSpace{X}{d}\cong \MetricSpace{Y}{e}$.
\end{corollary}
\begin{proof}
Iterating the
$\ell^p$
product metric yields
$(\sum_{i=0}^{n-1}s_i^p)^{1/p}$
for
$n$
factors.
Apply \Cref{prop:general-roots} with
$h(t)=t^p$
and
$\psi(u)=u^{1/p}$.
\end{proof}
\clearpage
\part{Cancellation and finite roots for maximum products}\label{part:maximum}
\begin{quote}
\small
\noindent\textbf{Overview.} For maximum products of nonempty compact metric spaces we prove cancellation of a common factor and show that, for every integer $n\geq2$, isometric $n$th powers have isometric base spaces. In particular, the case $n=2$ answers Ulam's square problem for the maximum product metric affirmatively on compact metric spaces. At several scales we use the mutual information associated with open covers whose members have small diameter to select product-compatible measures of full support on a prescribed at most countable family. For each sample size the threshold probabilities of the distance matrices multiply on products. This allows us to cancel a common factor and recover a space from a finite power.

\end{quote}
\section{Introduction to Part II}\label{sec:intro-maximum}
Two points in a maximum product have distance at most
$r$
precisely when every coordinate distance is at most
$r$.
Under a product measure the probability of this event is the product of the factor probabilities.
To use this formula,
the given isometry of products must transport the selected product measures.
We therefore use finite open covers to construct an information quantity invariant under isometries and additive on product measures.

For metric spaces
$\MetricSpace{X}{d}$
and
$\MetricSpace{Y}{e}$,
equip
$X\times Y$
with the distance defined,
for
$(x,y),(z,w)\in X\times Y$,
by
\[
(d\boxt e)((x,y),(z,w))=\max\{d(x,z),e(y,w)\}.
\]
We denote the space with this metric by
$\MetricSpace{X\times Y}{d\boxt e}$
and call it the \emph{maximum product}.
For a positive integer
$n$,
write
$\MetricSpace{X^n}{d^{\boxt n}}$
for the maximum product whose
$n$
factors are all
$\MetricSpace{X}{d}$.
Given another metric space
$\MetricSpace{K}{\rho}$,
the \emph{cancellation law} asserts that
$\MetricSpace{X\times K}{d\boxt \rho}\cong \MetricSpace{Y\times K}{e\boxt \rho}$
implies
$\MetricSpace{X}{d}\cong \MetricSpace{Y}{e}$.
By \emph{uniqueness of finite roots} we mean that,
for the same integer
$n\geq2$,
the condition
$\MetricSpace{X^n}{d^{\boxt n}}\cong \MetricSpace{Y^n}{e^{\boxt n}}$
implies
$\MetricSpace{X}{d}\cong \MetricSpace{Y}{e}$.
Here
$\cong$
denotes isometry of metric spaces.

\subsection*{Main results}

Since
$\max\{0,1\}=\max\{1/2,1\}$,
the maximum has no representation by strictly increasing functions
$h,\psi$
of the form
$\psi(h(s)+h(t))$.
For the maximum product we prove the following two theorems.

\begin{theorem}\label{thm:cancellation}
Let
$\MetricSpace{X}{d}$,
$\MetricSpace{Y}{e}$,
and
$\MetricSpace{K}{\rho}$
be nonempty compact metric spaces.
If
$\MetricSpace{X\times K}{d\boxt \rho}\cong \MetricSpace{Y\times K}{e\boxt \rho}$,
then
$\MetricSpace{X}{d}\cong \MetricSpace{Y}{e}$.
\end{theorem}

\begin{theorem}\label{thm:roots}
Let
$n\geq2$
be an integer and let
$\MetricSpace{X}{d}$
and
$\MetricSpace{Y}{e}$
be nonempty compact metric spaces.
If
$\MetricSpace{X^n}{d^{\boxt n}}\cong \MetricSpace{Y^n}{e^{\boxt n}}$,
then
$\MetricSpace{X}{d}\cong \MetricSpace{Y}{e}$.
\end{theorem}

We prove \Cref{thm:cancellation,thm:roots} in Section~\ref{sec:cancellation}.

\subsection*{Relation to earlier work}
Fanning and Aktas asked whether their theory of roots for spaces with finitely many distance values could extend to uniqueness of square roots for compact metric spaces (\cite[Section~1, p.~7]{FanningAktas2026}).
For a finite metric space
$\MetricSpace{M}{d}$
with at least two points,
they consider a distance value
$r\in d(M\times M)$
with two properties.
The graph joining pairs at distance at most
$r$
is connected,
and closed balls of radius
$r$
with distinct centers are distinct.
Under these hypotheses,
for an integer
$n\geq2$
an
$n$th
root under the maximum product exists precisely when each multiplicity of an irreducible factor is divisible by
$n$.
Dividing each multiplicity by
$n$
specifies the isometry type of the root (\cite[Theorem~4.44, Lemmas~4.50--4.51]{FanningAktas2026}).
\Cref{thm:roots} shows that for every nonempty compact metric space an
$n$th
root under the maximum product,
if it exists,
has a unique isometry type.

Kelly stated uniqueness of finite roots for the maximum product when one of the two base spaces is isometric to a bounded subset of the real line attaining its diameter (\cite[Theorem~3]{Kelly1948}).
The category of nonempty finite metric spaces and
$1$-Lipschitz
maps is locally finite,
and its categorical product is the maximum product.
Both base spaces admit constant maps to the common factor,
so Lov\'asz's cancellation theorem (\cite[Theorem~2]{Lovasz1972DirectProduct}) yields cancellation,
and his theorem on powers (\cite[Theorem~1]{Lovasz1972DirectProduct}) implies uniqueness of finite roots.
Malone proved that an isometry of finite maximum products of nontrivial path-connected locally uniquely geodesic spaces decomposes into a permutation of factors and factor isometries (\cite[Main Theorem]{Malone2009}).

Moszy\'nska studied cancellation and uniqueness of finite roots for compact subsets of Euclidean spaces and a class of product metrics that includes the maximum metric (\cite[Corollaries~5.3 and~5.4, p.~157]{Moszynska1992}).
For the maximum metric,
both conclusions follow from \Cref{thm:cancellation,thm:roots} for arbitrary nonempty compact metric spaces.

\subsection*{Selection of measures by cover information}
Cancellation for maximum products also requires measures of full support compatible with the product.
Invariance under isometries between open subsets can preclude full support.
Put
$M=\{0\}\cup\{1/n\mid n\in\Z_{\geq1}\}\subset\R$
and
$d(s,t)=|s-t|$.
On the space
$\MetricSpace{M}{d}$
considered by Larrieu,
the only probability measure invariant under all isometries between open subsets is
$\delta_0$
(\cite[pp.~5--6]{Larrieu2014InvariantProbabilities}).
We instead select measures compatible with isometries between entire spaces and with maximum products,
using products and projections of sets of small diameter.
For metric spaces
$\MetricSpace{A}{d}$
and
$\MetricSpace{B}{e}$
and nonempty sets
$U\subseteq A$,
$V\subseteq B$,
and
$W\subseteq A\times B$,
we have
\[
\begin{aligned}
\diam_{d\boxt e}(U\times V)&=\max\{\diam_d U,\diam_e V\},\\
\diam_d(\operatorname{pr}_A W)&\leq\diam_{d\boxt e}W,
\end{aligned}
\]
and the projection onto
$B$
satisfies the analogous inequality.
Fix a compact metric space
$\MetricSpace{M}{d}$,
a measure
$\mu\in\ProbabilityMeasures(M)$,
and a scale
$r>0$.
For every finite open cover
$\mathcal U=\{U_j\}_{j=1}^L$
by sets of diameter less than
$r$,
use the label space
$\mathcal J_L=\{1,\ldots,L\}$.
Take a probability measure
$\pi$
on
$M\times\mathcal J_L$
with first marginal
$\mu$.
The measurable coordinate projections
$Z(z,j)=z$
and
$J(z,j)=j$
represent the input point and its reproduction label.
The label
$j$
specifies the reproduction set
$U_j$.
The distortion
\[
c_{\mathcal U}(z,j)=\mathbf1_{M\setminus U_j}(z)
\qquad (z\in M,\ 1\leq j\leq L)
\]
is zero if
$z\in U_j$
and one otherwise.
Its mean is the probability that the reproduction set misses the input point,
\[
 \int_{M\times\mathcal J_L}c_{\mathcal U}\,d\pi
 =\pi\{(z,j)\in M\times\mathcal J_L\mid z\notin U_j\}.
\]
At zero mean distortion,
$Z\in U_J$
almost surely and
$I(Z;J)$
measures how much the label tells us about the input.
The infimum over label assignments and covers is the \emph{cover information} at scale
$r$
(\Cref{def:cover-information} and \Cref{lem:cover-admissibility}).
Thus we may first compute the zero-distortion rate
$R_{\mu,c_{\mathcal U}}(0)$
for each cover and then take the infimum over covers.
We prove this identity in \Cref{prop:cover-zero-distortion}.

On each factor,
take a finite open cover whose members have diameter less than
$r$.
Assign each member of the product cover the product of the weights of its two factors.
The product cover satisfies the same diameter bound,
and the integrand in \Cref{lem:cover-variational} is the sum of the two factor integrands.
Hence a joint measure
$\gamma$
with marginals
$\alpha,\beta$
satisfies
\[
H_r(\MetricSpace{A\times B}{d\boxt e},\gamma)\leq H_r(\MetricSpace{A}{d},\alpha)+H_r(\MetricSpace{B}{e},\beta)
\]
by \Cref{lem:product-information}.
For the product measure
$\gamma=\alpha\otimes\beta$,
project a cover of the maximum product onto each factor.
A single label then specifies each input coordinate to within an open set of diameter less than
$r$.
Independence of the two coordinates and tensorization of mutual information (\Cref{thm:information-tensorization}) yield the reverse inequality (\Cref{lem:product-information-additivity}).

To select measures using this additivity,
prescribe an at most countable family
$\{\MetricSpace{M_i}{d_i}\}_{i\in I}$
of nonempty compact metric spaces.
Consider all finite ordered maximum products of these factors,
allowing repetitions.
Their index set
$\bigcup_{k\geq1}I^k$
is at most countable.
Choose positive scales
$r_l\to0$
and coefficients
$a_l>0$
common to the whole family and,
for each
$\MetricSpace{M}{d}$,
put
\[
\Phi_d(\mu)=\sum_{l=0}^\infty a_l H_{r_l}(\MetricSpace{M}{d},\mu).
\]
The coefficients can be chosen so that this series converges uniformly on
$\ProbabilityMeasures(M)$
for each space (\Cref{prop:compatible-finite-family,prop:compatible-measures}).
Then
$\Phi_d$
is upper semicontinuous and has a maximizer.
Given two distinct input measures and a weight
$0<t<1$,
the functional
$H_{r_l}(\MetricSpace{M}{d},\cdot)$
satisfies the strict concavity inequality for all sufficiently small
$r_l$
(\Cref{lem:strict-information}).
Since the terms are concave and
$a_l>0$,
their sum
$\Phi_d$
is strictly concave and the maximizing measure
$\CoverMaxMeasure{d}$
is unique.

If a point
$p$
lies outside the support,
then at a scale smaller than the distance from
$p$
to the support the label determines whether the input equals
$p$
(\Cref{cor:cover-separated-mixture}).
Adding a small mass at
$p$
would therefore increase
$\Phi_d$,
contradicting maximality.
Thus
$\CoverMaxMeasure{d}$
has full support (\Cref{lem:maximizer-support}).
Concatenating coordinates identifies the maximum product of two finite ordered products
$\MetricSpace{A}{d}$
and
$\MetricSpace{B}{e}$
with another member of the same family.
Summing the single-scale upper bounds and the equalities for product measures with the common coefficients shows that
$\CoverMaxMeasure{d}\otimes\CoverMaxMeasure{e}$
also attains the maximum on the product.
Hence
$\CoverMaxMeasure{d\boxt e}=\CoverMaxMeasure{d}\otimes\CoverMaxMeasure{e}$,
and isometries within the family transport the unique maximizing measures (\Cref{prop:compatible-measures}).

\subsection*{Cancellation and reconstruction by threshold probabilities}
Let
$\MetricSpace{X}{d}$,
$\MetricSpace{Y}{e}$,
and
$\MetricSpace{K}{\rho}$
be the spaces in \Cref{thm:cancellation}.
For the isometry
$u\colon \MetricSpace{X\times K}{d\boxt \rho}\to \MetricSpace{Y\times K}{e\boxt \rho}$
the selected measures satisfy
$u_*(\CoverMaxMeasure{d}\otimes\CoverMaxMeasure{\rho})=\CoverMaxMeasure{e}\otimes\CoverMaxMeasure{\rho}$.
To compare their pushforwards under the distance matrix maps,
fix an integer
$m\geq2$
and a threshold vector
$s=(s_{ij})_{0\leq i<j<m}\in\R^{\binom m2}$.
For a compact metric space
$\MetricSpace{M}{d}$
and a probability measure
$\mu\in\ProbabilityMeasures(M)$,
the tuples in
$M^m$
with each pairwise distance at most its specified threshold form the set
\[
E_s^{d}=\{(z_0,\ldots,z_{m-1})\in M^m\mid
 d(z_i,z_j)\leq s_{ij}\ (0\leq i<j<m)\}.
\]
Each coordinate projection
$Z_i\colon M^m\to M$
on the probability space
$(M^m,\mathcal B(M^m),\mu^{\otimes m})$
is the measurable map sending
$(z_0,\ldots,z_{m-1})$
to
$z_i$.
We put
\[
\begin{aligned}
T_s(\MetricSpace{M}{d},\mu)
&=\mu^{\otimes m}(E_s^{d})
 =\mathcal L_m(\MetricSpace{M}{d},\mu)\!\left(\prod_{0\leq i<j<m}(-\infty,s_{ij}]\right)\\
&=\mu^{\otimes m}\!\left(\bigcap_{0\leq i<j<m}\{d(Z_i,Z_j)\leq s_{ij}\}\right),
\end{aligned}
\]
and call it the \emph{distance matrix threshold probability}.
If a component
$s_{ij}$
is negative,
$E_s^d$
is empty and the probability is zero.
A distance in the maximum product is at most
$s_{ij}$
precisely when both coordinate distances are at most
$s_{ij}$.
Identifying
$(A\times B)^m$
with
$A^m\times B^m$
therefore yields
$E_s^{d\boxt e}=E_s^{d}\times E_s^{e}$
and
\[
T_s(\MetricSpace{A\times B}{d\boxt e},\CoverMaxMeasure{d}\otimes\CoverMaxMeasure{e})=T_s(\MetricSpace{A}{d},\CoverMaxMeasure{d})T_s(\MetricSpace{B}{e},\CoverMaxMeasure{e}).
\]
Applying this product formula to
$u$
yields
\[
T_s(\MetricSpace{X}{d},\CoverMaxMeasure{d})T_s(\MetricSpace{K}{\rho},\CoverMaxMeasure{\rho})=T_s(\MetricSpace{Y}{e},\CoverMaxMeasure{e})T_s(\MetricSpace{K}{\rho},\CoverMaxMeasure{\rho}).
\]
If every
$s_{ij}$
is a positive rational number,
\Cref{lem:threshold-positive} yields
$T_s(\MetricSpace{K}{\rho},\CoverMaxMeasure{\rho})>0$,
so the common factor can be cancelled.
The distance matrix entries are nonnegative,
and the rectangles corresponding to these countably many thresholds form a
$\pi$-system
generating the Borel sets of
$[0,\infty)^{\binom m2}$.
An isometry between powers yields
$T_s(\MetricSpace{X}{d},\CoverMaxMeasure{d})^n=T_s(\MetricSpace{Y}{e},\CoverMaxMeasure{e})^n$,
so we take nonnegative
$n$th
roots.
In either case the two pushforwards under the distance matrix maps agree on the rectangles and hence agree as measures.
Since both factor measures have full support,
\Cref{lem:reconstruction} yields
$\MetricSpace{X}{d}\cong \MetricSpace{Y}{e}$.

\subsection*{Organization of Part II}
Section~\ref{sec:information} defines cover information at a single scale and proves concavity,
upper semicontinuity,
and the product formula for maximum products.
Section~\ref{sec:maximizers} constructs the system of measures maximizing the multiscale cover information functional.
Section~\ref{sec:cancellation} uses threshold probabilities to prove cancellation and uniqueness of finite roots.
\section{Information associated with finite open covers}\label{sec:information}
To select a measure for the maximum product,
we use a functional adapted to covers by sets of small diameter.
For nonempty subsets
$U\subseteq A$
and
$V\subseteq B$
of metric spaces
$\MetricSpace{A}{d}$
and
$\MetricSpace{B}{e}$,
respectively,
we have
\[
 \diam_{d\boxt e}(U\times V)=\max\{\diam_d U,\diam_e V\}.
\]
Conversely,
if
$W$
is a nonempty subset of the maximum product
$\MetricSpace{A\times B}{d\boxt e}$,
both
$\diam_d(\operatorname{pr}_A W)$
and
$\diam_e(\operatorname{pr}_B W)$
are at most
$\diam_{d\boxt e}W$.
We use a finite label to specify a small open set containing the input point.
Let
$H_r(\MetricSpace{M}{d},\mu)$
denote the infimum of the mutual information that such a label must retain.
We prove that this quantity is concave and upper semicontinuous in the input measure.
A dual formula identifies it with the exponential growth rate of the covering numbers for independent inputs at this scale.
The cover information of a maximum product is at most the sum of the values for the factors.
For a product measure,
independence of the input coordinates and projection of the cover yield equality.
Finally,
we calculate the limiting gain in information under mixing as
$r\downarrow0$.
For distinct measures the limit is positive,
so the strict concavity inequality holds for all sufficiently small
$r$.
In the next section we use these properties to select a unique maximizing measure.

\subsection{Coding by finite open covers and graph entropy}

The \emph{entropy} of a finite probability vector
$a=(a_1,\ldots,a_L)$
is
$h(a)=-\sum_{j=1}^L a_j\log a_j$.
For a finite-valued random variable
$J$,
we write
$h(J)$
for the entropy of the vector with entries
$\PP(J=j)$
indexed by the possible values
$j$.
For
$t\in[0,1]$,
write
$h_2(t)=h((t,1-t))=-t\log t-(1-t)\log(1-t)$
for the \emph{binary entropy}.
Fix a compact metric space
$\MetricSpace{M}{d}$
and a probability measure
$\mu\in\ProbabilityMeasures(M)$.
To specify one code,
take an integer
$L\geq1$
and use the finite set
$\mathcal J=\{1,\ldots,L\}$
as the label space.
A \emph{Borel probability kernel}
$p=\{p_j\}_{j=1}^L$
from
$M$
to
$\mathcal J$
is a family of Borel measurable functions
$p_j\colon M\to[0,1]$
such that
$\sum_{j=1}^L p_j(z)=1$
for every
$z\in M$.
Write
$p(z)=(p_1(z),\ldots,p_L(z))$.
Let
$\pi$
be the probability measure on
$M\times\mathcal J$
satisfying
\[
\pi(E\times\{j\})=\int_E p_j(z)\,d\mu(z)
\]
for every Borel set
$E\subseteq M$
and every
$j\in\mathcal J$.
The random input
$Z\colon M\times\mathcal J\to M$
and label
$J\colon M\times\mathcal J\to\mathcal J$
are measurable coordinate projections.
At
$(z,j)$
their values are the input point
$Z(z,j)=z$
and its label
$J(z,j)=j$.
Their image measures satisfy
$Z_*\pi=\mu$
and,
on writing
$b=J_*\pi$,
$b_j=b(\{j\})=\int_M p_j\,d\mu$.
We identify
$b$
with the probability vector
$(b_1,\ldots,b_L)$.
Given
$Z=z$,
the conditional probabilities of the values of
$J$
are the entries of
$p(z)$.
The \emph{mutual information} equals the relative entropy
$D(\pi\Vert\mu\otimes b)$
introduced in the introduction and has the following expression.
\begin{equation}\label{eq:information}
I(Z;J)=h(b)-\int_M h(p(z))\,d\mu(z)
 =\sum_{\substack{1\leq j\leq L\\b_j>0}}\int_M p_j(z)\log\frac{p_j(z)}{b_j}\,d\mu(z).\end{equation}
If
$b_j=0$,
then
$p_j=0$
holds
$\mu$-almost
everywhere,
and we set the corresponding summand to zero.
In \eqref{eq:information},
the term
$h(b)$
is the entropy of the label and
$\int_M h(p(z))\,d\mu(z)$
is its conditional entropy given the input.

\begin{definition}[Cover information]\label{def:cover-information}
Let
$\MetricSpace{M}{d}$
be a compact metric space,
$\mu\in\ProbabilityMeasures(M)$,
and
$r>0$.
An \emph{admissible code} at scale
$r$
consists,
for some integer
$L\geq1$,
of a finite open cover
$\mathcal U=\{U_j\}_{j=1}^L$
and a Borel probability kernel
$p=\{p_j\}_{j=1}^L$
such that for each
$j\in\{1,\ldots,L\}$
we have
$\diam U_j<r$
and
$p_j=0$
holds on
$M\setminus U_j$
$\mu$-almost
everywhere.
For each code,
equip
$M\times\mathcal J$
with the joint measure determined by
$\mu$
and
$p$,
and let
$Z$
and
$J$
be its coordinate projections.
Define
\[
H_r(\MetricSpace{M}{d},\mu)=\inf\{I(Z;J)\mid (\mathcal U,p)\text{ is admissible at scale }r\}.\]
We call this value the \emph{cover information} at scale
$r$.
\end{definition}

In rate--distortion theory one specifies the reproduction alphabet and the distortion function as well as the input alphabet.
For a fixed cover
$\mathcal U$,
take its set of labels
$\mathcal J_L=\{1,\ldots,L\}$
as the reproduction alphabet and use the distortion
$c_{\mathcal U}(z,j)=\mathbf1_{M\setminus U_j}(z)$.
Then
$R_{\mu,c_{\mathcal U}}(0)$
is the infimum of the mutual information required to report a set containing the input point almost surely.
Cover information takes the further infimum over covers whose members have diameter less than
$r$.
We now prove this description.

\begin{lemma}\label{lem:cover-admissibility}
Let
$\MetricSpace{M}{d}$
be a compact metric space,
let
$\mu\in\ProbabilityMeasures(M)$,
and let
$r>0$.
Let
$\mathcal U=\{U_j\}_{j=1}^L$
be a finite open cover with
$\diam U_j<r$
for each member,
and set
$\mathcal J=\{1,\ldots,L\}$.
Let
$p$
be a Borel probability kernel from
$M$
to
$\mathcal J$,
and let
$\pi$
be the joint measure on
$M\times\mathcal J$
induced by
$\mu$
and
$p$.
Then
$(\mathcal U,p)$
is admissible at scale
$r$
if and only if
$\int_{M\times\mathcal J}c_{\mathcal U}\,d\pi=0$.
\end{lemma}
\begin{proof}
Since
$c_{\mathcal U}(z,j)=\mathbf1_{M\setminus U_j}(z)$,
we have
\[
\int_{M\times\mathcal J}c_{\mathcal U}\,d\pi
=\pi\{(z,j)\in M\times\mathcal J\mid z\notin U_j\}
=\sum_{j=1}^L\int_{M\setminus U_j}p_j(z)\,d\mu(z).
\]
All terms are nonnegative,
so their sum vanishes precisely when for each
$j$
we have
$p_j=0$
on
$M\setminus U_j$
$\mu$-almost
everywhere.
\end{proof}

\begin{lemma}\label{lem:cover-kernel-version}
Let
$\MetricSpace{M}{d}$
be a compact metric space,
$\mu\in\ProbabilityMeasures(M)$,
and
$r>0$.
If
$(\mathcal U,p)$
is admissible at scale
$r$,
then there exists a Borel probability kernel
$\widetilde p$
agreeing with
$p$
$\mu$-almost
everywhere such that for every
$j$
and
$z\notin U_j$
we have
$\widetilde p_j(z)=0$.
\end{lemma}
\begin{proof}
The Borel set
$N=\bigcup_{j=1}^L\{z\in M\setminus U_j\mid p_j(z)>0\}$
satisfies
$\mu(N)=0$.
Set
$\ell(z)=\min\{j\in\{1,\ldots,L\}\mid z\in U_j\}$
and define
\[
\widetilde p_j(z)=
\begin{cases}
p_j(z)&z\notin N,\\
\mathbf1_{\{\ell(z)=j\}}&z\in N
\end{cases}.
\]
Since
$\{\ell=j\}=U_j\setminus\bigcup_{k=1}^{j-1}U_k$
is Borel,
$\widetilde p$
is a Borel probability kernel.
If
$z\notin U_j$,
then
$z\notin N$
implies
$p_j(z)=0$,
and
$z\in N$
implies
$\ell(z)\ne j$.
Thus
$\widetilde p_j(z)=0$
in either case.
Since
$p=\widetilde p$
holds
$\mu$-almost
everywhere,
the two kernels induce the same joint measure of
$(Z,J)$.
\end{proof}

To recover an admissible code from a joint measure,
we need the probability of each label given the input point.
We obtain these probabilities by disintegrating the joint measure along the projection onto the first coordinate.

\begin{theorem}[{Disintegration theorem on a product space, proved by Dudley in \cite[Theorems~10.2.1(I) and~10.2.2, pp.~343--345]{Dudley2002}}]\label{thm:dudley-conditional-law}
Let
$(S,\mathcal S)$
be a measurable space,
let
$\MetricSpace{T}{\rho}$
be a complete separable metric space,
and let
$\pi$
be a probability measure on
$(S\times T,\mathcal S\otimes\mathcal B(T))$.
Write
$X(s,t)=s$
and
$Y(s,t)=t$
for the coordinate projections and set
$\alpha=X_*\pi$.
Then there exists a family
$\{\kappa_s\}_{s\in S}$
of Borel probability measures on
$T$
such that
$s\mapsto\kappa_s(B)$
is
$\mathcal S$-measurable
for every
$B\in\mathcal B(T)$
and,
for every
$E\in\mathcal S$
and
$B\in\mathcal B(T)$,
\[
 \pi(E\times B)=\int_E\kappa_s(B)\,d\alpha(s).
\]
\end{theorem}

The probability kernel
$s\mapsto\kappa_s$
is a \emph{regular conditional probability} of the second coordinate
$Y$
given the first coordinate
$X$.

\begin{proposition}[Cover information at zero distortion]\label{prop:cover-zero-distortion}
Let
$\MetricSpace{M}{d}$
be a nonempty compact metric space,
let
$\mu\in\ProbabilityMeasures(M)$,
and let
$r>0$.
For a finite open cover
$\mathcal U=\{U_j\}_{j=1}^L$,
write
$\mathcal J_L=\{1,\ldots,L\}$
for its label set and put
$c_{\mathcal U}(z,j)=\mathbf1_{M\setminus U_j}(z)$.
Then
\begin{equation}\label{eq:intro-cover-zero-distortion}
H_r(\MetricSpace{M}{d},\mu)
=\inf_{\substack{L\geq1,\ \mathcal U=\{U_j\}_{j=1}^L\\
                 \text{finite open cover}\\
                 \max_{1\leq j\leq L}\diam_d U_j<r}}
 \inf_{\substack{\pi\in\ProbabilityMeasures(M\times\mathcal J_L),\ \pi_1=\mu\\
                 \int c_{\mathcal U}\,d\pi=0}}
 D(\pi\Vert\mu\otimes\pi_2).
\end{equation}
For a fixed cover,
the inner infimum is
$R_{\mu,c_{\mathcal U}}(0)$.
\end{proposition}
\begin{proof}
Fix a finite open cover
$\mathcal U=\{U_j\}_{j=1}^L$
whose members have diameter less than
$r$.
By \Cref{lem:cover-admissibility},
every admissible code induces a joint measure with zero mean distortion.
Conversely,
let
$\mathcal J=\{1,\ldots,L\}$
and take a joint measure
$\pi$
on
$M\times\mathcal J$
with first marginal
$\mu$
and zero mean distortion.
The measurable coordinate projections
$Z(z,j)=z$
and
$J(z,j)=j$
satisfy
$Z_*\pi=\mu$.
Equip the label space with the discrete metric
$\delta$
that assigns distance
$1$
to distinct points.
The finite metric space
$\MetricSpace{\mathcal J}{\delta}$
is complete and separable.
Apply \Cref{thm:dudley-conditional-law} to the coordinates
$Z$
and
$J$,
in that order,
and denote the resulting probability kernel by
$z\mapsto\kappa_z$.
Put
$p_j(z)=\kappa_z(\{j\})$.
Each function
$p_j\colon M\to[0,1]$
is Borel measurable,
and
$\sum_{j=1}^L p_j(z)=1$
for every
$z\in M$.
Moreover,
for every Borel set
$E\subseteq M$
and every
$j\in\mathcal J$,
\[
 \pi(E\times\{j\})=\int_Ep_j(z)\,d\mu(z).
\]
Hence
$\mu$
and the kernel
$p=\{p_j\}_{j=1}^L$
induce the joint measure
$\pi$.
Its mean distortion is zero,
so \Cref{lem:cover-admissibility} shows that
$(\mathcal U,p)$
is admissible and its mutual information equals the value calculated from
$\pi$.
Taking the infimum over the covers now yields \eqref{eq:intro-cover-zero-distortion}.
\end{proof}

On a finite metric space the open sets of small diameter are independent sets in a graph.

Let
$\MetricSpace{M}{d}$
be a nonempty finite metric space,
let
$\mu\in\ProbabilityMeasures(M)$,
and let
$r>0$.
Form a graph with vertex set
$M$
and edge set
\[
\mathcal E_r=\{\{x,y\}\subseteq M\mid x\ne y,\ d(x,y)\geq r\}.
\]
Denote this graph by
$G_r$.
The \emph{open Vietoris--Rips complex} consists of the finite subsets of diameter less than
$r$
(Adamaszek and Adams,
\cite[Section~1]{AdamaszekAdams2017}).
The graph
$G_r$
is the complement of its
$1$-skeleton.
Thus the nonempty independent sets of
$G_r$
are precisely the nonempty simplices of the complex.
Write
$\mathcal I(G_r)$
for their family.
We use natural logarithms for the graph entropy
$H(G_r,\mu)$.
Csisz\'ar,
K\"orner,
Lov\'asz,
Marton,
and Simonyi attribute the following formula to K\"orner's conference paper (\cite{Korner1973GraphEntropy}).
We use the formula in their joint paper.
They take logarithms to base
$2$,
so multiplication by
$\log 2$
yields the formula in our units.

\begin{theorem}[{K\"orner's variational representation, \cite[Eq.~(4), p.~33]{CsiszarEtAl1990}}]\label{lem:graph-entropy-variational}
Let
$\MetricSpace{M}{d}$
be a nonempty finite metric space,
let
$r>0$,
and let
$\mu\in\ProbabilityMeasures(M)$.
Write
$Z(z,U)=z$
and
$A(z,U)=U$
for the coordinate projections on
$M\times\mathcal I(G_r)$.
Then,
taking the minimum over all probability measures
$\PP$
on this product for which
$Z_*\PP=\mu$
and
$\PP(Z\in A)=1$,
we have
\[
H(G_r,\mu)=\min I(Z;A).
\]
\end{theorem}

\begin{proposition}[Cover information on finite spaces]\label{prop:cover-graph-entropy}
Let
$\MetricSpace{M}{d}$
be a nonempty finite metric space,
let
$\mu\in\ProbabilityMeasures(M)$,
and let
$r>0$.
Then the cover information at scale
$r$
equals the entropy of the graph
$G_r$.
More precisely,
\begin{equation}\label{eq:cover-graph-entropy}
H_r(\MetricSpace{M}{d},\mu)=H(G_r,\mu).
\end{equation}
\end{proposition}
\begin{proof}
For a finite set
$U\subseteq M$,
membership
$U\in\mathcal I(G_r)$
is equivalent to the two conditions
$U\ne\emptyset$
and
$\diam U<r$.
Given an admissible code
$(\mathcal U,p)$,
use \Cref{lem:cover-kernel-version} to choose a version of the kernel subordinate to the cover at every point.
Every component with
$U_j=\emptyset$
vanishes identically.
After removing these labels,
the probabilities still sum to
$1$
at each point.
The remaining labels carry the full mass of the joint measure
$\pi$
and preserve the mutual information.
The map
$j\mapsto U_j$
from the finite label set to the independent sets is measurable.
Set
$A=U_J$.
Then
$\pi(Z\in A)=1$,
so \Cref{lem:graph-entropy-variational} applied to
$(Z,A)_*\pi$
yields
$H(G_r,\mu)\leq I(Z;A)$.
Since
$J$
determines
$A$,
applying \Cref{thm:information-processing} to
$Z,J,A$
yields
\[
H(G_r,\mu)\leq I(Z;U_J)\leq I(Z;J).
\]
Taking the infimum yields
$H(G_r,\mu)\leq H_r(\MetricSpace{M}{d},\mu)$.
Conversely,
$\mathcal I(G_r)$
is finite and contains every singleton,
so it covers
$M$
by open sets.
Take a joint measure
$\PP$
attaining the minimum in \Cref{lem:graph-entropy-variational}.
At every point with
$\mu(\{z\})>0$,
set
$p_U(z)=\PP(A=U\mid Z=z)$.
At a point with
$\mu(\{z\})=0$,
put
$p_U(z)=\mathbf1_{\{U=\{z\}\}}$.
Then
$p$
defines an admissible code subordinate to this cover.
Hence
\[
H_r(\MetricSpace{M}{d},\mu)\leq I(Z;A)=H(G_r,\mu),
\]
as required.
\end{proof}

\begin{lemma}\label{lem:cover-nonnegative}
Let
$\MetricSpace{M}{d}$
be a nonempty compact metric space and let
$r>0$.
Then for every
$\mu\in\ProbabilityMeasures(M)$
we have
$H_r(\MetricSpace{M}{d},\mu)\geq0$.
\end{lemma}
\begin{proof}
By \Cref{thm:gibbs-information},
the mutual information of every admissible code is nonnegative.
Its infimum is therefore nonnegative.
\end{proof}

\begin{lemma}\label{lem:cover-properties}
Let
$\MetricSpace{M}{d}$
be a nonempty compact metric space and let
$r>0$.
If
$M$
has an open cover of
$L$
sets each of diameter less than
$r$,
then
$H_r(\MetricSpace{M}{d},\mu)\leq\log L$
for every
$\mu\in\ProbabilityMeasures(M)$.
\end{lemma}
\begin{proof}
Write
$\{U_j\}_{j=1}^L$
for the given cover and put
$\ell(z)=\min\{j\in\{1,\ldots,L\}\mid z\in U_j\}$.
The measurable function
$\ell$
defines the kernel
$p_j(z)=\mathbf1_{\{\ell(z)=j\}}$,
which is subordinate to this cover.
Since the label
$J=\ell(Z)$
is determined by the input
$Z$,
formula \eqref{eq:information} yields
$I(Z;J)=h(J)\leq\log L$.
Take the infimum over admissible codes.
\end{proof}

\begin{corollary}\label{lem:cover-dirac}
Let
$\MetricSpace{M}{d}$
be a nonempty compact metric space and let
$r>0$.
Then for each
$x\in M$
we have
$H_r(\MetricSpace{M}{d},\delta_x)=0$.
\end{corollary}
\begin{proof}
Take a finite open cover whose members have diameter less than
$r$
and use the code
$J=\ell(Z)$
from the proof of \Cref{lem:cover-properties}.
For
$\mu=\delta_x$,
we have
$J=\ell(x)$
almost surely,
and hence
$I(Z;J)=h(J)=0$.
The conclusion follows from \Cref{lem:cover-nonnegative}.
\end{proof}

\begin{proposition}\label{lem:cover-isometry}
Let
$\MetricSpace{M}{d}$
and
$\MetricSpace{N}{e}$
be compact metric spaces and let
$r>0$.
If
$F\colon\MetricSpace{M}{d}\to\MetricSpace{N}{e}$
is an isometry,
then for every
$\mu\in\ProbabilityMeasures(M)$
we have
\begin{equation}\label{eq:information-isometry}
H_r(\MetricSpace{N}{e},F_*\mu)=H_r(\MetricSpace{M}{d},\mu).\end{equation}
\end{proposition}
\begin{proof}
For an admissible code on
$M$
set
$V_j=F(U_j)$
and
$v_j=p_j\circ F^{-1}$.
Since
$\diam V_j=\diam U_j$
this is an admissible code for
$F_*\mu$.
Writing
$v(y)=(v_1(y),\ldots,v_L(y))$
we have
\[
\begin{aligned}
I(F(Z);J)&=h(b)-\int_Nh(v(y))\,d(F_*\mu)(y)\\
&=h(b)-\int_Mh(p(z))\,d\mu(z)=I(Z;J).
\end{aligned}
\]
Applying the inverse procedure under
$F^{-1}$
and taking infima yields \eqref{eq:information-isometry}.
\end{proof}

\subsection{Minimization for a fixed cover}
Fix a finite open cover.
To select an admissible label,
it suffices to know which members of the cover contain the input.
Recording these memberships reduces the problem to one of zero distortion on a finite set,
even when the input space is infinite.

For a distortion function taking the values zero and one,
the rate at zero distortion can be computed from the inputs allowed for each reproduction.
For a subset
$B$
of a finite set
$V$,
its \emph{indicator vector}
$\mathbf1_B\in\{0,1\}^V$
has
$x$-coordinate
one if
$x\in B$
and zero otherwise.
For instance,
when
$V=\{a,b,c\}$
and
$B=\{a,c\}$,
listing the coordinates in the order
$a,b,c$
yields
$\mathbf1_B=(1,0,1)$.

\begin{lemma}[{Csisz\'ar, K\"orner, Lov\'asz, Marton, and Simonyi, \cite[Lemma~15, p.~38]{CsiszarEtAl1990}}]\label{lem:csiszar-simonyi-zero-distortion}
Let
$V,U$
be nonempty finite sets,
let
$\eta$
be a probability measure on
$V$,
and let
$c\colon V\times U\to\{0,1\}$
be such that for each
$x\in V$
there is some
$u\in U$
with
$c(x,u)=0$.
For each
$u\in U$
put
$F_u=\{x\in V\mid c(x,u)=0\}$.
Let
$\mathcal F_c$
consist of the subsets of
$V$
contained in at least one
$F_u$,
and let
$C(\mathcal F_c)$
be the convex hull of
$\{\mathbf1_B\mid B\in\mathcal F_c\}$.
Writing
$\eta_x=\eta(\{x\})$
and
$-\log 0=+\infty$,
we have
\[
 R_{\eta,c}(0)=\min_{v\in C(\mathcal F_c)}
     \sum_{\substack{x\in V\\\eta_x>0}}-\eta_x\log v_x.
\]
\end{lemma}

The right side is the entropy of
$\eta$
with respect to
$C(\mathcal F_c)$
in the terminology of the authors (\cite[p.~28]{CsiszarEtAl1990}).
The left side is the minimum mutual information among joint measures with first marginal
$\eta$
and zero mean distortion (\cite[Eq.~(9) and the following display, p.~38]{CsiszarEtAl1990}).
We express both sides using natural logarithms.

\begin{corollary}[Variational formula for cover labels]\label{thm:finite-cover-zero}
Let
$\mathcal J=\{1,\ldots,L\}$,
let
$\mathcal S$
be a nonempty family of nonempty subsets of
$\mathcal J$,
and let
$\theta\in\ProbabilityMeasures(\mathcal S)$.
Write
$\theta_s=\theta(\{s\})$.
Let
$\nu$
range over the probability measures on
$\mathcal S\times\mathcal J$
with first marginal
$\theta$
and satisfying
$\nu\{(s,j)\mid j\in s\}=1$.
Let
$\nu_2$
denote the second marginal.
Then
\[
 \min_\nu D(\nu\Vert\theta\otimes\nu_2)
 =\min_{\substack{a_j\geq0\\\sum_{j=1}^L a_j=1}}
   \sum_{\substack{s\in\mathcal S\\\theta_s>0}}
    -\theta_s\log\left(\sum_{j\in s}a_j\right).
\]
\end{corollary}
\begin{proof}
On
$\mathcal S\times\mathcal J$
with probability measure
$\nu$,
take the measurable coordinate projections
$X(s,j)=s$
and
$Y(s,j)=j$,
and set
$c(s,j)=\mathbf1_{\{j\notin s\}}$.
The condition
$\nu(Y\in X)=1$
is equivalent to zero mean distortion,
so the left side is
$R_{\theta,c}(0)$.
Each
$s\in\mathcal S$
contains at least one label.
We may therefore apply \Cref{lem:csiszar-simonyi-zero-distortion},
with
$F_j=\{s\in\mathcal S\mid j\in s\}$.

Write
$v\in C(\mathcal F_c)$
as a convex combination of indicator vectors.
Replacing each
$\mathbf1_B$
by
$\mathbf1_{F_j}$
for some
$j$
with
$B\subseteq F_j$
can only increase the coordinates and hence can only decrease the objective in the lemma.
Conversely,
each
$F_j$
belongs to
$\mathcal F_c$,
so the same minimum is attained on the convex hull of
$\{\mathbf1_{F_j}\}_{j=1}^L$.
The
$s$-coordinate
of
$v=\sum_{j=1}^L a_j\mathbf1_{F_j}$
is
$\sum_{j\in s}a_j$,
as asserted.
\end{proof}

To compare mutual information on this finite input set with mutual information on the original space,
we use the following identity.

\begin{theorem}[{Decomposition of mutual information (the golden formula), Polyanskiy and Wu, \cite[Theorem~4.1, Eq.~(4.2)]{PolyanskiyWu2022Draft}}]\label{thm:information-golden}
Let
$X,Y$
be measurable maps from a probability space
$(\Omega,\mathcal F,\PP)$
to the standard Borel spaces
$S,T$,
respectively.
Put
$P_X=X_*\PP$
and
$P_Y=Y_*\PP$,
and let
$x\mapsto p_x$
be a regular conditional probability of
$Y$
given
$X$.
Then for every probability measure
$a$
on
$T$,
\[
 \int_S D(p_x\Vert a)\,dP_X(x)=I(X;Y)+D(P_Y\Vert a).
\]
\end{theorem}

\begin{proposition}\label{lem:cover-variational}
Let
$\MetricSpace{M}{d}$
be a nonempty compact metric space,
let
$\mu\in\ProbabilityMeasures(M)$,
and let
$r>0$.
Fix a finite open cover
$\mathcal U=\{U_j\}_{j=1}^L$
whose members have diameter less than
$r$.
Write
$\Sigma_L=\{a\in[0,1]^L\mid\sum_{j=1}^{L}a_j=1\}$
for the probability simplex and
$\Sigma_L^\circ$
for its subset of vectors with strictly positive entries.
For
$a\in\Sigma_L$
and
$z\in M$,
use the convention
$-\log 0=+\infty$
and set
\[
 f_{\mathcal U,a}(z)=-\log\left(\sum_{\substack{1\leq j\leq L\\z\in U_j}}a_j\right).
\]
Then the minimum over the admissible probability kernels
$p$
subordinate to
$\mathcal U$
satisfies
\begin{equation}\label{eq:variational}
 \min_p I(Z;J)
 =\min_{a\in\Sigma_L}\int_M f_{\mathcal U,a}\,d\mu
 =\inf_{a\in\Sigma_L^\circ}\int_M f_{\mathcal U,a}\,d\mu.
\end{equation}
\end{proposition}
\begin{proof}
Set
$T(z)=\{j\in\mathcal J\mid z\in U_j\}$
and
$\mathcal S=T(M)$.
The fiber
$T^{-1}(\{s\})$
is the intersection of the sets
$U_j$
for
$j\in s$
and
$M\setminus U_j$
for
$j\notin s$.
Thus
$T\colon M\to\mathcal S$
is a Borel measurable map into a finite discrete space.
Put
$\theta=T_*\mu$.
By \Cref{lem:cover-kernel-version} we may take a version of every admissible kernel for which
$p_j(z)>0$
implies
$j\in T(z)$.
Hence the image measure of
$(T(Z),J)$
satisfies the hypotheses of \Cref{thm:finite-cover-zero}.
Since
$T(Z)$
is a function of
$Z$,
the data processing inequality (\Cref{thm:information-processing}) yields
$I(T(Z);J)\leq I(Z;J)$.

Conversely,
take a measure
$\nu$
satisfying the conditions of \Cref{thm:finite-cover-zero}.
If
$\theta_s>0$,
put
$Q_s(\{j\})=\nu(\{(s,j)\})/\theta_s$.
If
$\theta_s=0$,
put
$Q_s=\delta_{\min s}$.
Each
$Q_s$
is concentrated on
$s$,
so
$p_j(z)=Q_{T(z)}(\{j\})$
defines a Borel probability kernel subordinate to
$\mathcal U$.
Under the joint measure induced by
$\mu$
and
$p$,
the image measure of
$(T(Z),J)$
is
$\nu$
and that of
$J$
is
$b=\nu_2$.
Apply \Cref{thm:information-golden} to
$(Z,J)$
and
$(T(Z),J)$
with the same reference measure
$b$
to obtain
\begin{equation}\label{eq:relative-expansion}
 I(Z;J)=\int_M D(Q_{T(z)}\Vert b)\,d\mu(z)
 =\sum_{\substack{s\in\mathcal S\\\theta_s>0}}\theta_sD(Q_s\Vert b)=I(T(Z);J).
\end{equation}
Thus a minimizing measure for the finite problem provides a kernel attaining the minimum for the fixed cover.

Minimize the right-hand side of \Cref{thm:finite-cover-zero} over
$a$.
On each fiber with
$z\in T^{-1}(\{s\})$,
we have
$\sum_{j\in s}a_j=\sum_{\substack{1\leq j\leq L\\z\in U_j}}a_j$.
Fibers with
$\theta_s=0$
contribute nothing to the integral.
Hence the finite objective equals
$\int_M f_{\mathcal U,a}\,d\mu$
for every
$a\in\Sigma_L$,
including vectors with zero entries.
The objective is finite at the uniform weights.
Let
$a$
minimize the objective on the closed simplex.
For
$0<\delta<1$
put
$a_\delta=(1-\delta)a+\delta(1/L,\ldots,1/L)$.
Every
$a_{\delta,j}$
is positive,
and
$\sum_{j\in s}a_{\delta,j}\geq(1-\delta)\sum_{j\in s}a_j$,
so the objective increases by at most
$-\log(1-\delta)$.
Letting
$\delta\downarrow0$
yields the same infimum over positive weights and proves \eqref{eq:variational}.
\end{proof}

\begin{corollary}\label{lem:cover-usc}
Let
$\MetricSpace{M}{d}$
be a nonempty compact metric space and let
$r>0$.
Then
$H_r(\MetricSpace{M}{d},\cdot)$
is upper semicontinuous on
$\ProbabilityMeasures(M)$.
\end{corollary}
\begin{proof}
Use the formula in \Cref{lem:cover-variational} with positive weights
$a\in\Sigma_L^\circ$.
The sum inside the logarithm defining
$f_{\mathcal U,a}$
is lower semicontinuous and lies between
$\min_{1\leq j\leq L}a_j$
and
$1$.
Thus
$f_{\mathcal U,a}$
is bounded and upper semicontinuous.
By \Cref{lem:probability-usc},
its integral is an upper semicontinuous affine function of
$\mu$.
Taking the infimum first over
$a$
and then over the covers yields upper semicontinuity of
$H_r(\MetricSpace{M}{d},\cdot)$.
\end{proof}

\begin{corollary}\label{lem:cover-concavity}
Let
$\MetricSpace{M}{d}$
be a nonempty compact metric space and let
$r>0$.
Then
$H_r(\MetricSpace{M}{d},\cdot)$
is concave on
$\ProbabilityMeasures(M)$.
\end{corollary}
\begin{proof}
For
$a\in\Sigma_L^\circ$
in \Cref{lem:cover-variational},
the integrand is bounded and its integral is affine in
$\mu$.
Taking the infimum over
$a$
and the finite open covers
$\mathcal U$
equals
$H_r(\MetricSpace{M}{d},\mu)$,
which is therefore concave.
\end{proof}

\subsection{Exponential growth of covering numbers under a diameter bound}
Fix a compact metric space
$\MetricSpace{M}{d}$,
an input measure
$\mu\in\ProbabilityMeasures(M)$,
and a scale
$r>0$.
For a block of length
$\ell\geq1$
we count the rectangles needed to cover a subset of
$M^\ell$
of
$\mu^{\otimes\ell}$-measure
at least
$1-\varepsilon$,
where
$0<\varepsilon<1$.
Each side of a rectangle is an open subset of
$M$
of diameter less than
$r$.
Write
$\mathcal I_r(M,d)$
for the family of nonempty open sets
$U\subseteq M$
of diameter less than
$r$.
For a family
$\mathcal I$
of measurable sets,
write
$\operatorname{VP}(\mathcal I)$
for the set of finite convex combinations of the indicator functions
$\mathbf1_U$
with
$U\in\mathcal I$,
and put
\[
 \varphi_\mu(v)=\int_M-\log v(z)\,d\mu(z),\qquad
\overline H_{\mathrm{fin}}(\mathcal I,\mu)
=\inf_{v\in\operatorname{VP}(\mathcal I)}\varphi_\mu(v).
\]
We use the notation of Harangi,
Niu,
and Bai (\cite[Definitions~2.5 and~2.8, Eq.~(3)]{HarangiNiuBai2023GraphonEntropy}).
Here
$v\colon M\to[0,1]$
is measurable and we set
$-\log0=+\infty$.
Let
$K(\mathcal I,\mu)$
consist of the Borel measurable functions
$v\colon M\to(0,1]$
such that
$\int_U v^{-1}\,d\mu\leq1$
for every
$U\in\mathcal I$
(\cite[Definition~2.8, p.~8]{HarangiNiuBai2023GraphonEntropy}).

For an integer
$\ell\geq1$
and
$0<\varepsilon<1$,
let
$N_\ell(\varepsilon)$
be the least number of rectangles
$\prod_{i=0}^{\ell-1}U_i$
with
$U_i\in\mathcal I_r(M,d)$
whose union in
$M^\ell$
has
$\mu^{\otimes\ell}$-measure
at least
$1-\varepsilon$
(\cite[Definition~2.3]{HarangiNiuBai2023GraphonEntropy}).
This number is finite because
$\mathcal I_r(M,d)$
contains a finite open cover of
$M$.
Equivalently,
$N_\ell(\varepsilon)$
is the least number of open sets of diameter less than
$r$
in the maximum product
$\MetricSpace{M^\ell}{d^{\boxt\ell}}$
whose union has
$\mu^{\otimes\ell}$-measure
at least
$1-\varepsilon$.
Indeed,
each such rectangle satisfies the diameter bound.
Conversely,
every nonempty open set satisfying the bound is contained in the product of its coordinate projections.
These projections are open and have diameter at most that of the original set.

\begin{theorem}[{Covering number bounds of Harangi, Niu, and Bai, \cite[Theorem~2.10, Eqs.~(3)--(4)]{HarangiNiuBai2023GraphonEntropy}}]\label{thm:cover-number-bounds}
Let
$\MetricSpace{M}{d}$
be a nonempty compact metric space,
and let
$\mu\in\ProbabilityMeasures(M)$,
$r>0$,
and
$0<\varepsilon<1$.
Then for every
$v\in K(\mathcal I_r(M,d),\mu)$,
\[
 \varphi_\mu(v)\leq\liminf_{\ell\to\infty}\frac{\log N_\ell(\varepsilon)}{\ell}
 \leq\limsup_{\ell\to\infty}\frac{\log N_\ell(\varepsilon)}{\ell}
 \leq\overline H_{\mathrm{fin}}(\mathcal I_r(M,d),\mu).
\]
\end{theorem}

\begin{theorem}[{Minimization theorem of Harangi, Niu, and Bai, \cite[Theorem~2.15, first assertion]{HarangiNiuBai2023GraphonEntropy}}]\label{thm:cover-entropy-minimizer}
Let
$\MetricSpace{M}{d}$
be a nonempty compact metric space,
let
$\mu\in\ProbabilityMeasures(M)$,
and let
$\mathcal I$
be a family of Borel subsets of
$M$.
If finitely many members of
$\mathcal I$
have a union of
$\mu$-measure
$1$,
then in the
$L^1(\mu)$-closure
$C$
of
$\operatorname{VP}(\mathcal I)$
we have
\[
 \min_{v\in C}\varphi_\mu(v)=\overline H_{\mathrm{fin}}(\mathcal I,\mu).
\]
\end{theorem}

Harangi,
Niu,
and Bai identify the limit of
$\ell^{-1}\log N_\ell(\varepsilon)$
as
$\ell\to\infty$
when the minimizer
$v$
satisfies
$1/v\in L^2(\mu)$.
For minimization over countable convex combinations,
they ask whether there is an example without this assumption for which
$\int_U v^{-1}\,d\mu>1$
(\cite[Theorem~2.15, Remark~2.16 and Question~2.17, p.~10]{HarangiNiuBai2023GraphonEntropy}).
Our set system
$\mathcal I_r(M,d)$
contains a finite open cover,
so the minimum
$\varphi_\mu(v)$
is finite.
In \Cref{prop:cover-dual} we use this finiteness to compare
$v$
with
$w=(v+\mathbf1_U)/2$
for every
$U\in\mathcal I_r(M,d)$
and prove
$\int_U v^{-1}\,d\mu\leq1$.
The upper and lower bounds then agree and determine the exponential growth rate of the covering numbers (\Cref{cor:cover-operational-rate}).

The integral inequality needed for the lower covering bound follows from the following property of a function maximizing an expected logarithm.

\begin{theorem}[{Maximization of an expected logarithm, Cover and Thomas, \cite[Theorem~15.2.2, p.~464]{CoverThomas1991}}]\label{thm:log-optimal-ratio}
Let
$(\Omega,\mathcal F,\PP)$
be a probability space and let
$v,w\colon\Omega\to(0,1]$
be measurable functions such that
$\log v,\log w$
are integrable.
If,
for every
$0\leq t\leq1$,
\[
 \int_\Omega\log((1-t)v+tw)\,d\PP\leq\int_\Omega\log v\,d\PP,
\]
then
$\int_\Omega (w/v)\,d\PP\leq1$.
\end{theorem}

We now relate cover information to the growth of the covering numbers
$N_\ell(\varepsilon)$
as the block length
$\ell$
increases.
We first identify it with a variational quantity over finite convex combinations.

\begin{proposition}\label{lem:cover-entropy-equality}
Let
$\MetricSpace{M}{d}$
be a nonempty compact metric space and let
$r>0$.
Then for every
$\mu\in\ProbabilityMeasures(M)$
we have
$H_r(\MetricSpace{M}{d},\mu)=\overline H_{\mathrm{fin}}(\mathcal I_r(M,d),\mu)$.
\end{proposition}
\begin{proof}
By \Cref{lem:cover-kernel-version},
we may take each admissible kernel to be subordinate to its cover at every point.
The components indexed by empty sets vanish identically.
Removing them leaves the sum of probabilities equal to
$1$
at each point and preserves the mutual information.
If
$\{U_j\}_{j=1}^L$
is the resulting cover,
then
$\sum_{j=1}^L a_j\mathbf1_{U_j}\in\operatorname{VP}(\mathcal I_r(M,d))$
for every
$a\in\Sigma_L$.
Taking the infimum of the minimum in \eqref{eq:variational} over the covers yields
$H_r(\MetricSpace{M}{d},\mu)\geq\overline H_{\mathrm{fin}}(\mathcal I_r(M,d),\mu)$.
Conversely,
express
$v\in\operatorname{VP}(\mathcal I_r(M,d))$
as a finite convex combination.
By compactness,
$\mathcal I_r(M,d)$
contains a finite open cover.
Adding its members with weight zero expresses
$v$
as a convex combination of the indicator functions of a finite open cover of
$M$.
The closed-simplex formula in \eqref{eq:variational} now yields
$H_r(\MetricSpace{M}{d},\mu)\leq\varphi_\mu(v)$.
Taking the infimum over
$v$
yields the reverse inequality.
\end{proof}

\begin{proposition}[A dual formula for cover information]\label{prop:cover-dual}
Let
$\MetricSpace{M}{d}$
be a nonempty compact metric space,
let
$\mu\in\ProbabilityMeasures(M)$,
and let
$r>0$.
Then
\[
 H_r(\MetricSpace{M}{d},\mu)=\max_{v\in K(\mathcal I_r(M,d),\mu)}\varphi_\mu(v).
\]
\end{proposition}
\begin{proof}
Set
$\mathcal I=\mathcal I_r(M,d)$
and take a finite open cover
$\{U_i\}_{i=1}^m$
with members in
$\mathcal I$.
For
$u\in K(\mathcal I,\mu)$
we have
$\int_M u^{-1}\,d\mu\leq\sum_{i=1}^m\int_{U_i}u^{-1}\,d\mu\leq m$,
so
$\varphi_\mu(u)$
is finite.
Each
$a\in\operatorname{VP}(\mathcal I)$
is a finite convex combination of indicator functions.
By the definition of
$K(\mathcal I,\mu)$,
we have
$\int_M(a/u)\,d\mu\leq1$.
In the terminology of Harangi,
Niu,
and Bai,
this means that
$1/u$
belongs to the \emph{antiblocker} of
$\operatorname{VP}(\mathcal I)$
(\cite[Section~4.3, Lemma~4.3, p.~15]{HarangiNiuBai2023GraphonEntropy}).
If
$\varphi_\mu(a)<\infty$,
then
$a>0$
almost everywhere.
By
$\log t\leq t-1$,
\[
 \varphi_\mu(u)-\varphi_\mu(a)
 =\int_M\log(a/u)\,d\mu\leq\int_M(a/u)\,d\mu-1\leq0.
\]
If
$\varphi_\mu(a)=+\infty$,
the inequality
$\varphi_\mu(u)\leq\varphi_\mu(a)$
also holds.
Taking the infimum over
$a$
and applying \Cref{lem:cover-entropy-equality} yields
$\varphi_\mu(u)\leq H_r(\MetricSpace{M}{d},\mu)$.

We construct a function attaining equality.
Let
$C$
be the
$L^1(\mu)$-closure
of
$\operatorname{VP}(\mathcal I)$.
The average of the indicator functions of the cover above is at least
$1/m$
at every point,
so
$\overline H_{\mathrm{fin}}(\mathcal I,\mu)\leq\log m$.
By \Cref{thm:cover-entropy-minimizer} there exists
$v$
minimizing
$\varphi_\mu$
on
$C$
and satisfying
$\varphi_\mu(v)=\overline H_{\mathrm{fin}}(\mathcal I_r(M,d),\mu)$.
Members of
$C$
take values in
$[0,1]$
almost everywhere.
Since
$\varphi_\mu(v)<\infty$,
we may choose a measurable representative with
$0<v\leq1$
everywhere.

Fix
$U\in\mathcal I_r(M,d)$
and set
$w=(v+\mathbf1_U)/2$.
Since
$C$
is convex and
$v,w\in C$,
we have
$(1-t)v+tw$
in
$C$
for every
$0\leq t\leq1$.
This function lies between
$v/2$
and
$1$,
so its logarithm is integrable.
The minimizing property of
$v$
yields
$\int_M\log((1-t)v+tw)\,d\mu\leq\int_M\log v\,d\mu$.
Applying \Cref{thm:log-optimal-ratio} to
$v,w$
on
$(M,\mathcal B(M),\mu)$
yields
\[
 \frac12+\frac12\int_U\frac{1}{v}\,d\mu
 =\int_M\frac{w}{v}\,d\mu\leq1.
\]
Thus
$\int_U v^{-1}\,d\mu\leq1$
for every
$U\in\mathcal I_r(M,d)$.
Hence
$v\in K(\mathcal I_r(M,d),\mu)$,
with
$\varphi_\mu(v)=\overline H_{\mathrm{fin}}(\mathcal I_r(M,d),\mu)=H_r(\MetricSpace{M}{d},\mu)$.
\end{proof}

\begin{corollary}[Exponential growth rate of the covering numbers]\label{cor:cover-operational-rate}
Let
$\MetricSpace{M}{d}$
be a nonempty compact metric space,
let
$\mu\in\ProbabilityMeasures(M)$,
and let
$r>0$.
For
$0<\varepsilon<1$,
let
$N_\ell(\varepsilon)$
be the least number of rectangles,
each a product of
$\ell$
members of
$\mathcal I_r(M,d)$,
whose union in
$M^\ell$
has
$\mu^{\otimes\ell}$-measure
at least
$1-\varepsilon$.
Then
\[
 \lim_{\ell\to\infty}\frac{\log N_\ell(\varepsilon)}{\ell}
 = H_r(\MetricSpace{M}{d},\mu).
\]
\end{corollary}
\begin{proof}
Take
$v$
attaining the maximum in \Cref{prop:cover-dual}.
By \Cref{prop:cover-dual,lem:cover-entropy-equality},
the lower bound
$\varphi_\mu(v)$
and the upper bound
$\overline H_{\mathrm{fin}}(\mathcal I_r(M,d),\mu)$
in \Cref{thm:cover-number-bounds} both equal
$H_r(\MetricSpace{M}{d},\mu)$.
This yields the conclusion for every
$0<\varepsilon<1$.
\end{proof}

If
$\lim_{\ell\to\infty}\ell^{-1}\log N_\ell(\varepsilon)$
exists and is the same for every
$0<\varepsilon<1$,
Harangi,
Niu,
and Bai call it the \emph{entropy of the set system}
$\mathcal I$
with respect to
$\mu$
and write
$H(\mathcal I,\mu)$
(\cite[Definition~2.3, p.~7]{HarangiNiuBai2023GraphonEntropy}).
Using natural logarithms on both sides,
\Cref{cor:cover-operational-rate} yields
\[
 H_r(\MetricSpace{M}{d},\mu)=H(\mathcal I_r(M,d),\mu).
\]
The corresponding identification with graph entropy on finite metric spaces is given in \Cref{prop:cover-graph-entropy}.

\subsection{Additivity of cover information for maximum products}

To bound the cover information of a general joint measure from above,
we apply \Cref{lem:cover-variational} to covers of the two factors and to their product cover.
For a product measure,
we use the label of an admissible code on the product for both projected covers and apply tensorization of mutual information to obtain the reverse inequality.

\begin{proposition}\label{lem:product-information}
Let
$\MetricSpace{A}{d}$
and
$\MetricSpace{B}{e}$
be compact metric spaces,
let
$r>0$,
and let
$\nu\in\ProbabilityMeasures(A\times B)$
have marginals
$\alpha\in\ProbabilityMeasures(A)$
and
$\beta\in\ProbabilityMeasures(B)$.
Then
\begin{equation}\label{eq:subadditivity}
H_r(\MetricSpace{A\times B}{d\boxt e},\nu)\leq H_r(\MetricSpace{A}{d},\alpha)+H_r(\MetricSpace{B}{e},\beta).\end{equation}
\end{proposition}
\begin{proof}
Choose finite open covers
$\mathcal U=\{U_j\}_{j=1}^L$
and
$\mathcal V=\{V_k\}_{k=1}^\ell$
of
$\MetricSpace{A}{d}$
and
$\MetricSpace{B}{e}$,
respectively,
whose members have diameter less than
$r$.
For strictly positive probability vectors
$a,b$,
equip the product cover
$\mathcal W=\{U_j\times V_k\}_{1\leq j\leq L,\,1\leq k\leq\ell}$
with the weights
$w_{jk}=a_jb_k$.
Each member has
$d\boxt e$-diameter
less than
$r$,
and for every
$(x,y)\in A\times B$
we have
\[
\begin{aligned}
 f_{\mathcal W,w}(x,y)
 &=-\log\left[\left(\sum_{j=1}^L a_j\mathbf1_{U_j}(x)\right)
               \left(\sum_{k=1}^{\ell} b_k\mathbf1_{V_k}(y)\right)\right]\\
 &=f_{\mathcal U,a}(x)+f_{\mathcal V,b}(y).
\end{aligned}
\]
By \Cref{lem:cover-variational},
the integral of the left-hand side with respect to
$\nu$
bounds
$H_r(\MetricSpace{A\times B}{d\boxt e},\nu)$
from above.
The integral of the right-hand side is
$\int_A f_{\mathcal U,a}\,d\alpha+\int_B f_{\mathcal V,b}\,d\beta$.
Taking the infimum independently over the covers and weights for each factor yields \eqref{eq:subadditivity} by the same variational formula.
\end{proof}

For finite metric spaces
$\MetricSpace{A}{d}$
and
$\MetricSpace{B}{e}$,
denote the graphs in \Cref{prop:cover-graph-entropy} by
$G_r(A,d)$
and
$G_r(B,e)$,
respectively.
Two points in the maximum product are at distance at least
$r$
exactly when their coordinates in at least one factor are at distance at least
$r$.
Hence
\[
 G_r(A\times B,d\boxt e)=G_r(A,d)\vee G_r(B,e).
\]
Here
$\vee$
denotes the graph \emph{OR product},
in which two vertices are adjacent if their coordinates are adjacent in at least one factor.
Alon and Orlitsky proved that the K\"orner entropy of the OR product of two finite graphs with the product measure on the vertex set is the sum of the entropies of the factors (\cite[Lemma~9, pp.~16--17 of the authors' version]{AlonOrlitsky1996}).
Multiplying both sides of their identity by
$\log 2$
converts it to natural logarithms.
Applying \Cref{prop:cover-graph-entropy} to both factors and to their maximum product then yields the finite metric case of the next identity.

\begin{proposition}\label{lem:product-information-additivity}
Let
$\MetricSpace{A}{d}$
and
$\MetricSpace{B}{e}$
be compact metric spaces and let
$r>0$.
Then for
$\alpha\in\ProbabilityMeasures(A)$
and
$\beta\in\ProbabilityMeasures(B)$
we have
\begin{equation}\label{eq:additivity}
H_r(\MetricSpace{A\times B}{d\boxt e},\alpha\otimes\beta)=H_r(\MetricSpace{A}{d},\alpha)+H_r(\MetricSpace{B}{e},\beta).\end{equation}
\end{proposition}
\begin{proof}
Take any code admissible at scale
$r$
for
$\alpha\otimes\beta$
on the maximum product
$\MetricSpace{A\times B}{d\boxt e}$.
By \Cref{lem:cover-kernel-version},
choose a version of its kernel subordinate to the cover at every point.
The kernel component for each empty cover member then vanishes identically.
Removing these labels preserves both the sum of the probabilities at every input and the mutual information.
Denote the remaining cover by
$\{W_j\}_{j=1}^L$.
Put
$\mathcal J=\{1,\ldots,L\}$
and
$\Omega=(A\times B)\times\mathcal J$.
The code and
$\alpha\otimes\beta$
induce a probability measure
$\pi$
on
$\Omega$.
Let
$X,Y,S$
be the measurable coordinate projections from
$(\Omega,\mathcal B(\Omega),\pi)$
onto
$A,B,\mathcal J$,
respectively.
They satisfy
$(X,Y)_*\pi=\alpha\otimes\beta$.
For each
$j$
put
$U_j=\operatorname{pr}_A W_j$
and
$V_j=\operatorname{pr}_B W_j$.
These projections form finite open covers of the respective factors and satisfy
$\diam_d U_j<r$
and
$\diam_e V_j<r$.
Since
$(X,Y)\in W_S$
holds
$\pi$-almost
surely,
we have
$X\in U_S$
and
$Y\in V_S$
almost surely.
Thus
$(X,S)_*\pi$
and
$(Y,S)_*\pi$
satisfy the zero-distortion condition in \eqref{eq:intro-cover-zero-distortion} for their respective factors.
By independence of
$X,Y$,
applying \Cref{thm:information-tensorization} and the same zero-distortion formula yields
\[
 I((X,Y);S)\geq I(X;S)+I(Y;S)
 \geq H_r(\MetricSpace{A}{d},\alpha)+H_r(\MetricSpace{B}{e},\beta).
\]
Taking the infimum on the left over all admissible codes and using the upper bound in \Cref{lem:product-information} yields \eqref{eq:additivity}.
\end{proof}

\subsection{The limit of the information gain under mixing and strict concavity}

Take two input measures
$\mu_0,\mu_1$
on a compact metric space
$\MetricSpace{M}{d}$
and a mixing parameter
$0<t<1$.
Put
$\theta_0=1-t$,
$\theta_1=t$,
and
$\mu_t=\theta_0\mu_0+\theta_1\mu_1$.
Equip
$\{0,1\}\times M$
with the probability measure
$\gamma=\sum_{i=0}^1\theta_i\delta_i\otimes\mu_i$.
The coordinate projections
$E(i,z)=i$
and
$Z(i,z)=z$
record the component index and the input point.
We have
$E_*\gamma=\theta_0\delta_0+\theta_1\delta_1$
and
$Z_*\gamma=\mu_t$.
On
$\{i\}\times M$,
the density of
$\gamma$
relative to
$(E_*\gamma)\otimes\mu_t$
equals
$d\mu_i/d\mu_t$.
Hence
\begin{equation}\label{eq:cover-jensen-shannon}
 I(E;Z)=J_t,\qquad J_t=\sum_{i=0}^1\theta_i D(\mu_i\Vert\mu_t).
\end{equation}
We call
$J_t$
the \emph{weighted Jensen--Shannon divergence}.
On a finite set it equals
$\log 2$
times the value defined by Lin using logarithms to base
$2$
(\cite[Eq.~(4.1), p.~147]{Lin1991JensenShannon}).
Since
$\theta_i\mu_i\leq\mu_t$,
we have
$D(\mu_i\Vert\mu_t)\leq-\log\theta_i$,
and hence
$J_t$
is finite.

\begin{proposition}[Limit of the gain in cover information under mixing]\label{prop:cover-mixture-limit}
Let
$\MetricSpace{M}{d}$
be a compact metric space,
let
$\mu_0,\mu_1\in\ProbabilityMeasures(M)$,
and let
$0<t<1$.
Put
$\theta_0=1-t$,
$\theta_1=t$,
and
$\mu_t=\sum_{i=0}^1\theta_i\mu_i$.
Then
\begin{equation}\label{eq:cover-gap-liminf}
 \lim_{r\downarrow0}\left(H_r(\MetricSpace{M}{d},\mu_t)
 -\sum_{i=0}^1\theta_iH_r(\MetricSpace{M}{d},\mu_i)\right)=J_t.
\end{equation}
\end{proposition}
\begin{proof}
We first show that the expression in parentheses is at most
$J_t$
for every
$r>0$.
Fix
$\varepsilon>0$.
For
$i=0,1$,
choose an admissible code
$(\{U_{i,j}\}_{j=1}^{L_i},p_i)$
whose mutual information under
$\mu_i$
is at most
$H_r(\MetricSpace{M}{d},\mu_i)+\varepsilon$.
Attach the component index to each label and put
$\mathcal L=\{(i,j)\mid i\in\{0,1\},\ 1\leq j\leq L_i\}$.
Equip
$M\times\mathcal L$
with the probability measure specified,
for Borel
$B\subseteq M$
and
$(i,j)\in\mathcal L$,
by
\[
 \PP(B\times\{(i,j)\})=\theta_i\int_B p_{i,j}(z)\,d\mu_i(z).
\]
On this probability space define the measurable maps
$Z(z,(i,j))=z$,
$E(z,(i,j))=i$,
and
$S(z,(i,j))=j$.
We have
$Z_*\PP=\mu_t$,
and
$Z\in U_{E,S}$
holds almost surely.
This joint measure thus satisfies the inner constraint in \eqref{eq:intro-cover-zero-distortion} for the labeled finite open cover
$\{U_{i,j}\}_{(i,j)\in\mathcal L}$.
Moreover,
$(E,Z)_*\PP=\gamma$,
and conditional on
$E=i$
the joint measure of
$(Z,S)$
is the one induced by code
$i$.
The chain rule (\Cref{thm:information-chain}) and \eqref{eq:cover-jensen-shannon} yield
\[
 \begin{aligned}
 H_r(\MetricSpace{M}{d},\mu_t)
 &\leq I(Z;(E,S))=J_t+\sum_{i=0}^1\theta_i I(Z;S\mid E=i)\\
 &\leq J_t+\sum_{i=0}^1\theta_i H_r(\MetricSpace{M}{d},\mu_i)+\varepsilon.
 \end{aligned}
\]
Letting
$\varepsilon\downarrow0$,
we obtain,
for every
$r>0$,
\begin{equation}\label{eq:cover-mixture-upper}
 H_r(\MetricSpace{M}{d},\mu_t)
 -\sum_{i=0}^1\theta_i H_r(\MetricSpace{M}{d},\mu_i)\leq J_t.
\end{equation}

For the lower limit,
take any sequence of positive scales
$r_j\to0$.
For each scale choose an admissible code whose mutual information under
$\mu_t$
is at most
$H_{r_j}(\MetricSpace{M}{d},\mu_t)+2^{-j}$.
Write
$\mathcal J_j$
for its finite label set and
$\kappa_j$
for its kernel.
On
$\{0,1\}\times M\times\mathcal J_j$
define the probability measure
\[
 \PP_j(\{i\},dz,ds)=\theta_i\mu_i(dz)\kappa_j(z,ds).
\]
First choose a component
$i$
with probability
$\theta_i$,
then choose the input
$z$
according to
$\mu_i$,
and finally choose the label
$s$
according to
$\kappa_j(z,\cdot)$.
The measurable coordinate projections recording these three choices are
\[
 E_j(i,z,s)=i,\qquad Z_j(i,z,s)=z,\qquad S_j(i,z,s)=s.
\]
Since
$\kappa_j(z,\mathcal J_j)=1$,
the first two coordinates have joint measure
$\gamma=\sum_{i=0}^1\theta_i\delta_i\otimes\mu_i$,
and the input measure is
$\mu_t$.

Once the input point
$z$
is given,
the rule for choosing its label is the same for both components.
Indeed,
put
$h_i=d(\theta_i\mu_i)/d\mu_t$.
For every Borel set
$A\subseteq M$
and every
$B\subseteq\mathcal J_j$,
\[
 \PP_j(E_j=i,\,Z_j\in A,\,S_j\in B)
 =\int_A h_i(z)\,\kappa_j(z,B)\,d\mu_t(z).
\]
Given
$Z_j=z$,
the two factors on the right are the conditional probabilities of
$E_j=i$
and
$S_j\in B$,
respectively.
For
$\mu_t$-almost
every
$z$,
their product is the conditional probability that both events occur.
Thus
$E_j$
and
$S_j$
are conditionally independent given
$Z_j$.
Since
$\mu_i\ll\mu_t$,
the same code is admissible for each
$\mu_i$.
Thus \eqref{eq:mixture-chain} yields
\[
 H_{r_j}(\MetricSpace{M}{d},\mu_t)-\sum_{i=0}^1\theta_iH_{r_j}(\MetricSpace{M}{d},\mu_i)
 \geq I(E_j;S_j)-2^{-j}.
\]

For each label
$s\in\mathcal J_j$
whose cover member
$U_{j,s}$
is nonempty,
choose
$g_j(s)\in U_{j,s}$.
For a label of an empty member,
which has probability zero,
choose
$g_j(s)$
arbitrarily in
$M$.
Since
$\mathcal J_j$
is finite and discrete,
$g_j\colon\mathcal J_j\to M$
is measurable.
Put
$W_j=g_j(S_j)$.
Admissibility and
$\diam U_{j,s}<r_j$
imply
$d(Z_j,W_j)<r_j$
almost surely.

Put
$\xi_j=(E_j,W_j)_*\PP_j$,
$\nu_j=(W_j)_*\PP_j$,
and
$\theta=\theta_0\delta_0+\theta_1\delta_1$.
Every
$f\in C(\{0,1\}\times M)$
is uniformly continuous.
By
$d(Z_j,W_j)<r_j$,
the difference between the integrals of
$f(E_j,W_j)$
and
$f(E_j,Z_j)$
with respect to
$\PP_j$
tends to zero as
$r_j\to0$.
Since
$(E_j,Z_j)_*\PP_j=\gamma$,
the measures
$\xi_j$
converge weakly to
$\gamma$.
Projecting onto the second coordinate implies weak convergence of
$\nu_j$
to
$\mu_t$.
Since
$\theta$
is a measure on two points,
$\theta\otimes\nu_j$
converges weakly to
$\theta\otimes\mu_t$.
Lower semicontinuity of relative entropy (\Cref{thm:csiszar-relative-entropy-lsc}) and \eqref{eq:cover-jensen-shannon} yield
\[
 J_t=D(\gamma\Vert\theta\otimes\mu_t)
 \leq\liminf_{j\to\infty}D(\xi_j\Vert\theta\otimes\nu_j)
 =\liminf_{j\to\infty} I(E_j;W_j).
\]
Since
$W_j=g_j(S_j)$,
the data processing inequality (\Cref{thm:information-processing}) yields
$I(E_j;W_j)\leq I(E_j;S_j)$.
Thus,
along every sequence
$r_j\to0$,
the lower limit of the expression in parentheses in \eqref{eq:cover-gap-liminf} is at least
$J_t$.
Together with \eqref{eq:cover-mixture-upper} this proves the equality.
\end{proof}

If the two supports are at distance at least
$r$,
the label of every admissible code identifies the mixture component.
Equality then holds at that scale.

\begin{corollary}[Mixing two measures with separated supports]\label{cor:cover-separated-mixture}
Let
$\MetricSpace{M}{d}$
be a compact metric space,
let
$\mu_0,\mu_1\in\ProbabilityMeasures(M)$,
and put
$S_i=\supp\mu_i$.
If
$r>0$
satisfies
$\dist_d(S_0,S_1)=\inf_{x\in S_0,\,y\in S_1}d(x,y)\geq r$,
then,
for every
$0<t<1$
and the mixture
$\mu_t=(1-t)\mu_0+t\mu_1$,
\[
 H_r(\MetricSpace{M}{d},\mu_t)
 =(1-t)H_r(\MetricSpace{M}{d},\mu_0)+tH_r(\MetricSpace{M}{d},\mu_1)+h_2(t).
\]
\end{corollary}
\begin{proof}
Put
$\theta_0=1-t$
and
$\theta_1=t$.
Since
$S_0,S_1$
are disjoint,
$d\mu_i/d\mu_t=\mathbf1_{S_i}/\theta_i$
holds
$\mu_t$-almost
everywhere.
Thus
$J_t$
in \eqref{eq:cover-jensen-shannon} equals
$h_2(t)$,
and \eqref{eq:cover-mixture-upper} yields the upper bound.

For the reverse inequality,
take any code
$(\{U_j\}_{j\in\mathcal J},\{p_j\}_{j\in\mathcal J})$
admissible for
$\mu_t$.
On
$\{0,1\}\times M\times\mathcal J$
define a probability measure by requiring,
for
$B\in\mathcal B(M)$,
that
\[
 \PP(\{i\}\times B\times\{j\})=\theta_i\int_B p_j(z)\,d\mu_i(z).
\]
Let
$E,Z,J$
be the measurable coordinate projections that record the component index,
input point,
and label,
respectively.
We have
$Z\in S_E\cap U_J$
almost surely.
By
$\diam U_j<r$,
no
$U_j$
meets both supports.
Thus
$E=\mathbf1_{\{U_J\cap S_1\ne\emptyset\}}$
almost surely,
so
$I(E;J)=h_2(t)$.
Conditional on
$Z$,
the variables
$E,J$
are independent.
Since
$\mu_i\ll\mu_t$,
the same code is admissible for each
$\mu_i$.
Formula \eqref{eq:mixture-chain} yields
\[
 I(Z;J)=h_2(t)+\sum_{i=0}^1\theta_i I(Z;J\mid E=i)
 \geq h_2(t)+\sum_{i=0}^1\theta_i H_r(\MetricSpace{M}{d},\mu_i).
\]
Taking the infimum over admissible codes proves the result.
\end{proof}

For an example with overlapping supports,
take the two-point metric space
$\MetricSpace{M}{d}$
with
$M=\{0,1\}$
and
$d(0,1)=1$.
On
$M$
take the two probability measures determined by
$\mu_0(\{0\})=3/4$
and
$\mu_1(\{0\})=1/4$,
and take
$t=1/2$.
For
$0<r\leq1$,
each nonempty cover member is a singleton,
so the label of an admissible code determines the input.
Thus the cover information equals the entropy of the input,
and throughout this range the expression in parentheses in \eqref{eq:cover-gap-liminf} already equals
$J_t=\log 2-h_2(1/4)$.

For any two distinct measures,
we now use total variation distance to quantify the strict concavity inequality furnished by this limit.

\begin{corollary}[Strict concavity inequality at small scales]\label{lem:strict-information}
Let
$\MetricSpace{M}{d}$
be a compact metric space,
let
$\mu_0,\mu_1\in\ProbabilityMeasures(M)$
and
$0<t<1$,
and put
$\mu_t=(1-t)\mu_0+t\mu_1$.
If
$\mu_0\ne\mu_1$,
then there exists
$r_0>0$
such that,
with
$c=t(1-t)\operatorname{TV}(\mu_0,\mu_1)^2>0$,
every
$0<r\leq r_0$
satisfies
\begin{equation}\label{eq:strict-gap}
H_r(\MetricSpace{M}{d},\mu_t)\geq(1-t)H_r(\MetricSpace{M}{d},\mu_0)+tH_r(\MetricSpace{M}{d},\mu_1)+c.\end{equation}
\end{corollary}
\begin{proof}
Set
$T=\operatorname{TV}(\mu_0,\mu_1)>0$.
We have
$\operatorname{TV}(\mu_0,\mu_t)=tT$
and
$\operatorname{TV}(\mu_1,\mu_t)=(1-t)T$.
Applying Pinsker's inequality (\Cref{thm:pinsker}) to each term of \eqref{eq:cover-jensen-shannon} yields
$J_t\geq 2t(1-t)T^2=2c$.
By \Cref{prop:cover-mixture-limit},
for all sufficiently small
$r>0$
the expression in parentheses in \eqref{eq:cover-gap-liminf} is at least
$c$.
This yields \eqref{eq:strict-gap}.
\end{proof}
\section{Maximizing probability measures compatible with products}\label{sec:maximizers}
We use
$H_r(\MetricSpace{M}{d},\mu)$
from the preceding section to construct the measures needed for cancellation of maximum products.
A maximizer at one scale need not be unique or have full support,
so we take a positively weighted sum over scales tending to zero.
We first fix the scales and weights and prove that,
when the sum converges uniformly,
it has a unique maximizing input measure.
Denote this measure by
$\CoverMaxMeasure{d}$.
Adding a small mass outside its support shows that
$\CoverMaxMeasure{d}$
assigns positive measure to every nonempty open set.
We then choose common scales and weights that ensure uniform convergence on every space in a prescribed at most countable family.
For the family of finite ordered maximum products of the given factors,
this choice yields
$\CoverMaxMeasure{d\boxt e}=\CoverMaxMeasure{d}\otimes\CoverMaxMeasure{e}$,
and every isometry carries the selected measure to the selected measure.
In the next section this product identity factors the threshold probabilities.
When all thresholds are positive,
\Cref{lem:threshold-positive} yields positivity for the common factor,
so its contribution cancels.
Full support on the two remaining factors then allows us to apply \Cref{lem:reconstruction} to reconstruct them from the image measures of their distance-matrix maps.

Let
$\MetricSpace{M}{d}$
be a compact metric space,
let
$\{r_l\}_{l\in\Z_{\ge 0}}$
be a positive sequence tending to zero,
and assume
$a_l>0$
for every
$l\in\Z_{\ge 0}$.
Define
$\Phi_d\colon\ProbabilityMeasures(M)\to[0,\infty]$
at each
$\mu\in\ProbabilityMeasures(M)$
by
\begin{equation}\label{eq:phi-definition}
 \Phi_d(\mu)=\sum_{l=0}^{\infty}a_lH_{r_l}(\MetricSpace{M}{d},\mu).\end{equation}
We call
$\Phi_d$
the \emph{multiscale cover information functional}.

\begin{lemma}\label{lem:cover-series-usc}
Let
$\MetricSpace{M}{d}$
be a nonempty compact metric space and let
$r_l>0$,
$r_l\to0$,
and
$a_l>0$.
If the series in \eqref{eq:phi-definition} converges uniformly on
$\ProbabilityMeasures(M)$
to a finite-valued function,
then
$\Phi_d$
is upper semicontinuous.
\end{lemma}
\begin{proof}
By \Cref{lem:cover-usc} every partial sum is upper semicontinuous.
Its uniform limit is upper semicontinuous.
\end{proof}

\begin{lemma}\label{lem:cover-series-strict}
Let
$\MetricSpace{M}{d}$
be a nonempty compact metric space and let
$r_l>0$,
$r_l\to0$,
and
$a_l>0$.
If the series in \eqref{eq:phi-definition} converges uniformly on
$\ProbabilityMeasures(M)$
to a finite-valued function,
then
$\Phi_d$
is strictly concave.
\end{lemma}
\begin{proof}
Fix distinct
$\mu_0,\mu_1\in\ProbabilityMeasures(M)$
and
$0<t<1$,
and put
$\mu_t=(1-t)\mu_0+t\mu_1$.
Since
$r_l\to0$,
we can choose an index
$l_0$
for which \eqref{eq:strict-gap} of \Cref{lem:strict-information} holds.
Multiply this inequality by
$a_{l_0}$.
For every other index
$l$,
multiply the concavity inequality of \Cref{lem:cover-concavity} by
$a_l$,
and sum.
At
$\mu_t,\mu_0,\mu_1$
the three series have nonnegative terms and finite sums
$\Phi_d(\mu_t)$,
$\Phi_d(\mu_0)$,
and
$\Phi_d(\mu_1)$,
respectively.
The difference between the two sides of the concavity inequality is nonnegative at every scale and positive at
$l_0$.
The sum of these differences with the positive weights
$a_l$
is therefore positive.
More precisely,
\[
\Phi_d(\mu_t)\geq (1-t)\Phi_d(\mu_0)+t\Phi_d(\mu_1)
     +a_{l_0}t(1-t)\operatorname{TV}(\mu_0,\mu_1)^2.
\]
The last term on the right is positive.
Hence
$\Phi_d$
is strictly concave.
\end{proof}

\begin{corollary}\label{lem:maximizer}
Let
$\MetricSpace{M}{d}$
be a nonempty compact metric space and let
$r_l>0$,
$r_l\to0$,
and
$a_l>0$.
If the series in \eqref{eq:phi-definition} converges uniformly on
$\ProbabilityMeasures(M)$
to a finite-valued function,
then
$\Phi_d$
has a unique maximizing probability measure.
\end{corollary}
\begin{proof}
A maximizing measure exists by \Cref{lem:probability,lem:cover-series-usc}.
If two distinct measures maximized the functional,
\Cref{lem:cover-series-strict} would make the value at their midpoint exceed the maximum.
\end{proof}

\begin{proposition}\label{lem:maximizer-support}
Let
$\MetricSpace{M}{d}$
be a nonempty compact metric space and let
$r_l>0$,
$r_l\to0$,
and
$a_l>0$.
Take
$\CoverMaxMeasure{d}\in\ProbabilityMeasures(M)$.
If the series in \eqref{eq:phi-definition} converges uniformly on
$\ProbabilityMeasures(M)$
to a finite-valued function and
$\CoverMaxMeasure{d}$
maximizes
$\Phi_d$,
then
$\supp\CoverMaxMeasure{d}=M$.
\end{proposition}
\begin{proof}
Set
$S=\supp\CoverMaxMeasure{d}$.
For the sake of contradiction,
suppose that there is a point
$p\in M\setminus S$.
Since
$S$
is closed and
$r_l\to0$,
we can fix an index
$l$
with
$r_l<\dist_d(p,S)$.
For every
$0<t<1$
put
$\mu_t=(1-t)\CoverMaxMeasure{d}+t\delta_p$.
By \Cref{cor:cover-separated-mixture} and the value at a point mass (\Cref{lem:cover-dirac}),
\[
 H_{r_l}(\MetricSpace{M}{d},\mu_t)
 =(1-t)H_{r_l}(\MetricSpace{M}{d},\CoverMaxMeasure{d})+h_2(t).
\]
At each other index
$k\ne l$,
concavity (\Cref{lem:cover-concavity}) yields
$H_{r_k}(\MetricSpace{M}{d},\mu_t)\geq(1-t)H_{r_k}(\MetricSpace{M}{d},\CoverMaxMeasure{d})$.
Multiplying the estimates by the corresponding weights and summing yields
\begin{equation}\label{eq:full-support-gap}
 \Phi_d(\mu_t)\geq(1-t)\Phi_d(\CoverMaxMeasure{d})+a_lh_2(t).
\end{equation}
The index
$l$
is independent of
$t$,
and
$a_l>0$.
Since
$h_2(t)/t\geq-\log t\to+\infty$
as
$t\downarrow0$,
for all sufficiently small
$t>0$
we have
$\Phi_d(\mu_t)>\Phi_d(\CoverMaxMeasure{d})$,
contradicting maximality.
\end{proof}

We now choose common weights for an at most countable family.
Isometries preserve the functional defined with these weights.
Its value on a joint measure is bounded above by the sum of the values on the marginals.
The product measure attains this sum,
so uniqueness yields the required identity of measures.

Let
$\mathcal F=\{\MetricSpace{M_i}{d_i}\}_{i\in I}$
be an at most countable family of nonempty compact metric spaces.
Denote the measure assigned to each
$\MetricSpace{A}{d}\in\mathcal F$
by
$\CoverMaxMeasure{d}$.
We say that a family
$\{\CoverMaxMeasure{d}\}_{(A,d)\in\mathcal F}$
of full-support measures is \emph{compatible with maximum products} if every isometry
$v\colon\MetricSpace{A}{d}\to\MetricSpace{B}{e}$
between members
$\MetricSpace{A}{d},\MetricSpace{B}{e}\in\mathcal F$
satisfies
$v_*\CoverMaxMeasure{d}=\CoverMaxMeasure{e}$
and,
for any
$\MetricSpace{A}{d},\MetricSpace{B}{e},\MetricSpace{C}{\rho}\in\mathcal F$,
every isometry
$u\colon \MetricSpace{A\times B}{d\boxt e}\to\MetricSpace{C}{\rho}$
satisfies
$u_*(\CoverMaxMeasure{d}\otimes\CoverMaxMeasure{e})=\CoverMaxMeasure{\rho}$.

\begin{theorem}\label{prop:compatible-finite-family}
Let
$\mathcal F=\{\MetricSpace{M_i}{d_i}\}_{i\in I}$
be an at most countable family of nonempty compact metric spaces.
Then one can assign to each
$\MetricSpace{A}{d}\in\mathcal F$
a probability measure
$\CoverMaxMeasure{d}$
of full support on
$A$
so that the resulting family is compatible with maximum products.
\end{theorem}
\begin{proof}
The case
$\mathcal F=\emptyset$
is immediate.
Otherwise enumerate the members as
$\{\MetricSpace{M_i}{d_i}\}_{i\in\Z_{\ge 0}}$,
allowing repetitions for finite families.
Set
$r_l=2^{-(l+1)}$
and cover
$M_i$
by open sets of diameter less than
$r_l$,
using
$L_i(l)$
sets.
By \Cref{lem:cover-properties},
the number
$B_i(l)=\log L_i(l)$
is a finite upper bound on
$H_{r_l}(\MetricSpace{M_i}{d_i},\cdot)$.
Set the common coefficients to be
\begin{equation}\label{eq:common-weights}
a_l=\frac{2^{-(l+1)}}{1+\max_{0\leq i\leq l} B_i(l)}.
\end{equation}
Fix
$\MetricSpace{A}{d}=\MetricSpace{M_i}{d_i}$.
For
$l\geq i$,
every
$\mu\in\ProbabilityMeasures(A)$
satisfies
$0\leq a_lH_{r_l}(\MetricSpace{A}{d},\mu)\leq2^{-(l+1)}$.
The finitely many terms with
$l<i$
are bounded by
$a_l B_i(l)$,
so \eqref{eq:phi-definition} converges uniformly on
$\ProbabilityMeasures(A)$.
Let
$\CoverMaxMeasure{d}$
be the unique maximizing probability measure with full support given by \Cref{lem:maximizer,lem:maximizer-support}.
For an isometry
$v\colon\MetricSpace{A}{d}\to\MetricSpace{B}{e}$
between members
$\MetricSpace{A}{d},\MetricSpace{B}{e}\in\mathcal F$,
formula \eqref{eq:information-isometry} and the use of common weights yield
$\Phi_e(v_*\mu)=\Phi_d(\mu)$
for every
$\mu\in\ProbabilityMeasures(A)$.
Since
$v_*$
is a bijection between the spaces of probability measures,
$v_*\CoverMaxMeasure{d}$
maximizes
$\Phi_e$.
Uniqueness yields
$v_*\CoverMaxMeasure{d}=\CoverMaxMeasure{e}$.

Take
$\MetricSpace{A}{d},\MetricSpace{B}{e},\MetricSpace{C}{\rho}\in\mathcal F$
and an isometry
$u\colon\MetricSpace{A\times B}{d\boxt e}\to\MetricSpace{C}{\rho}$.
Let
$\alpha,\beta$
be the marginals of
$\gamma\in\ProbabilityMeasures(A\times B)$.
By \eqref{eq:information-isometry},
for every
$l\in\Z_{\ge 0}$
we have
$H_{r_l}(\MetricSpace{A\times B}{d\boxt e},\gamma)=H_{r_l}(\MetricSpace{C}{\rho},u_*\gamma)$.
Since
$\MetricSpace{C}{\rho}\in\mathcal F$,
the series on the product converges to
$\Phi_\rho(u_*\gamma)$
uniformly in
$\gamma$.
Applying \eqref{eq:subadditivity} term by term and then using maximality on each factor yields
\begin{equation}\label{eq:product-maximal-bound}
\Phi_\rho(u_*\gamma)=\Phi_{d\boxt e}(\gamma)
\leq\Phi_d(\alpha)+\Phi_e(\beta)
\leq\Phi_d(\CoverMaxMeasure{d})+\Phi_e(\CoverMaxMeasure{e}).\end{equation}
By \eqref{eq:additivity},
the rightmost value is attained at
$\gamma=\CoverMaxMeasure{d}\otimes\CoverMaxMeasure{e}$.
Since
$u_*\colon\ProbabilityMeasures(A\times B)\to\ProbabilityMeasures(C)$
is a bijection,
uniqueness of the maximizing measure for
$\Phi_\rho$
yields
$u_*(\CoverMaxMeasure{d}\otimes\CoverMaxMeasure{e})=\CoverMaxMeasure{\rho}$.
\end{proof}

Identifying finite ordered products by concatenation,
write product compatibility as
\begin{equation}\label{eq:compatible-product}
 \CoverMaxMeasure{d\boxt e}=\CoverMaxMeasure{d}\otimes\CoverMaxMeasure{e}.\end{equation}
Compatibility with isometries means that every isometry
$F\colon\MetricSpace{A}{d}\to\MetricSpace{B}{e}$
between members of the family satisfies
\begin{equation}\label{eq:compatible-isometry}
F_*\CoverMaxMeasure{d}=\CoverMaxMeasure{e}.\end{equation}

\begin{corollary}\label{prop:compatible-measures}
Let
$\{\MetricSpace{M_i}{d_i}\}_{i\in I}$
be an at most countable family of nonempty compact metric spaces.
Consider all ordered maximum products of a positive finite number of its members,
allowing repetition.
Then there is a family of full-support probability measures on all these products satisfying \eqref{eq:compatible-product} and \eqref{eq:compatible-isometry} simultaneously.
\end{corollary}
\begin{proof}
For each word
$\boldsymbol i=(i_0,\ldots,i_{k-1})$
in the at most countable set
$\mathcal I=\bigcup_{k=1}^{\infty}I^k$,
put
$M_{\boldsymbol i}=\prod_{a=0}^{k-1}M_{i_a}$
and equip it with the maximum product metric
$d_{\boldsymbol i}(x,y)=\max_{0\leq a<k}d_{i_a}(x_a,y_a)$.
Apply \Cref{prop:compatible-finite-family} to the family
$\{\MetricSpace{M_{\boldsymbol i}}{d_{\boldsymbol i}}\mid\boldsymbol i\in\mathcal I\}$.
Compatibility with isometries yields \eqref{eq:compatible-isometry}.
For any two words
$\boldsymbol i,\boldsymbol j\in\mathcal I$,
apply compatibility with maximum products to the isometry
$\iota_{\boldsymbol i,\boldsymbol j}\colon \MetricSpace{M_{\boldsymbol i}}{d_{\boldsymbol i}}\boxt\MetricSpace{M_{\boldsymbol j}}{d_{\boldsymbol j}}\to\MetricSpace{M_{\boldsymbol i\boldsymbol j}}{d_{\boldsymbol i\boldsymbol j}}$
that concatenates coordinates.
This yields
$(\iota_{\boldsymbol i,\boldsymbol j})_*(\CoverMaxMeasure{d_{\boldsymbol i}}\otimes\CoverMaxMeasure{d_{\boldsymbol j}})=\CoverMaxMeasure{d_{\boldsymbol i\boldsymbol j}}$
and,
under this identification,
\eqref{eq:compatible-product}.
\end{proof}

\begin{remark}\label{rem:weights}
We call the measure
$\CoverMaxMeasure{d}$
selected in this corollary a \emph{product-compatible maximizing measure} for the given family.
Together these measures form a \emph{product-compatible system of maximizing measures}.
Both the common weights and the measures may depend on the prescribed at most countable family.
We use the simultaneous choice on the spaces involved in a given isometry.
\end{remark}
\section{Cancellation and finite roots for maximum products}\label{sec:cancellation}
We use the measures constructed in the preceding section to prove cancellation and uniqueness of finite roots for maximum products.
We consider the probability that each pairwise distance is at most a prescribed threshold.
For the maximum product,
the event is the intersection of the corresponding coordinate events,
so its probability under a product measure factors.
For cancellation,
it suffices to consider threshold vectors with positive rational entries.
At every such vector the threshold probability of the common factor is positive,
so we can divide by it.
For uniqueness of roots,
equality of the
$n$th
powers of the two probabilities allows us to take their nonnegative
$n$th
roots.
Varying all thresholds determines the measure of each lower rectangle under the distance-matrix map for every sample size.
We then apply \Cref{lem:reconstruction} to recover the underlying spaces up to isometry.

Fix an integer
$m\geq2$,
a compact metric space
$\MetricSpace{M}{d}$,
and a probability measure
$\mu\in\ProbabilityMeasures(M)$.
For a vector
$s=(s_{ij})_{0\leq i<j<m}\in\R^{\binom m2}$
of real thresholds,
put
\[
E_s^{d}=\{(z_0,\ldots,z_{m-1})\in M^m\mid
 d(z_i,z_j)\leq s_{ij}\ (0\leq i<j<m)\}.
\]
The measure of this event is
\begin{equation}\label{eq:lower-distribution}
T_s(\MetricSpace{M}{d},\mu)=\mu^{\otimes m}(E_s^{d})
=\mathcal L_m(\MetricSpace{M}{d},\mu)\!\left(\prod_{0\leq i<j<m}(-\infty,s_{ij}]\right).
\end{equation}
We call this value the \emph{distance-matrix threshold probability}.
Varying
$s$
yields the value of
$\mathcal L_m(\MetricSpace{M}{d},\mu)$
on every lower rectangle.

\begin{proposition}\label{lem:distribution-product}
Let
$\MetricSpace{A}{d}$
and
$\MetricSpace{B}{e}$
be compact metric spaces with probability measures
$\alpha\in\ProbabilityMeasures(A)$
and
$\beta\in\ProbabilityMeasures(B)$,
respectively.
Then for every integer
$m\geq2$
and every threshold vector
$s\in\R^{\binom m2}$
we have
\begin{equation}\label{eq:distribution-product}
T_s(\MetricSpace{A\times B}{d\boxt e},\alpha\otimes\beta)=T_s(\MetricSpace{A}{d},\alpha)T_s(\MetricSpace{B}{e},\beta).\end{equation}
\end{proposition}
\begin{proof}
Rearrange the coordinates of
$(A\times B)^m$
in the order
$A^m\times B^m$.
The pushforward of
$(\alpha\otimes\beta)^{\otimes m}$
under this map is
$\alpha^{\otimes m}\otimes\beta^{\otimes m}$.
For any
$a_i\in A,b_i\in B$
we have
\[
\begin{aligned}
&\max\{d(a_i,a_j),e(b_i,b_j)\}\leq s_{ij}\\
&\quad\Longleftrightarrow\quad
 d(a_i,a_j)\leq s_{ij},\quad e(b_i,b_j)\leq s_{ij}.
\end{aligned}
\]
Hence this rearrangement identifies the events by
$E_s^{d\boxt e}=E_s^{d}\times E_s^{e}$.
Taking measures yields
$T_s(\MetricSpace{A\times B}{d\boxt e},\alpha\otimes\beta)=\alpha^{\otimes m}(E_s^{d})\beta^{\otimes m}(E_s^{e})$
and thus \eqref{eq:distribution-product}.
\end{proof}

\begin{lemma}\label{lem:threshold-positive}
Let
$\MetricSpace{B}{d}$
be a compact metric space,
let
$\beta\in\ProbabilityMeasures(B)$
be a probability measure,
and let
$m\geq2$
be an integer.
If every coordinate of
$s\in\R^{\binom m2}$
is positive,
then
$T_s(\MetricSpace{B}{d},\beta)>0$.
\end{lemma}
\begin{proof}
Cover
$B$
by finitely many balls of diameter less than
$\min_{0\leq i<j<m}s_{ij}$.
At least one such ball
$U$
has positive
$\beta$-measure.
Since
$U^m\subseteq E_s^{d}$,
the definition of the product measure implies
\[
T_s(\MetricSpace{B}{d},\beta)=\beta^{\otimes m}(E_s^{d})\geq\beta^{\otimes m}(U^m)=\beta(U)^m>0.
\]
\end{proof}

\begin{proof}[Proof of \Cref{thm:cancellation}]
Let
$F\colon \MetricSpace{X\times K}{d\boxt \rho}\to \MetricSpace{Y\times K}{e\boxt \rho}$
be an isometry.
Apply \Cref{prop:compatible-measures} with factors
$\MetricSpace{X}{d}$,
$\MetricSpace{Y}{e}$,
and
$\MetricSpace{K}{\rho}$.
We obtain probability measures
$\CoverMaxMeasure{d},\CoverMaxMeasure{e},\CoverMaxMeasure{\rho}$
of full support satisfying
\begin{equation}\label{eq:cancel-measure}
F_*(\CoverMaxMeasure{d}\otimes\CoverMaxMeasure{\rho})=\CoverMaxMeasure{e}\otimes\CoverMaxMeasure{\rho}.\end{equation}
Fix an integer
$m\geq2$
and set
$I=\{(i,j)\mid 0\leq i<j<m\}$.
The image measures of the distance-matrix maps are concentrated on
$[0,\infty)^I$.
For each
$s\in\mathbb Q_{>0}^I$
write
$Q_s=\prod_{(i,j)\in I}[0,s_{ij}]$
for the corresponding lower rectangle.
Applying \Cref{lem:sample-array-pushforward} to the isometry
$F$
and the two product measures in \eqref{eq:cancel-measure} shows that the distance-matrix maps on the two products have the same image measure.
Comparing the masses of
$Q_s$
and using \eqref{eq:distribution-product} yields
\[
T_s(\MetricSpace{X}{d},\CoverMaxMeasure{d})T_s(\MetricSpace{K}{\rho},\CoverMaxMeasure{\rho})=T_s(\MetricSpace{Y}{e},\CoverMaxMeasure{e})T_s(\MetricSpace{K}{\rho},\CoverMaxMeasure{\rho}).\]
By \Cref{lem:threshold-positive},
the common factor
$T_s(\MetricSpace{K}{\rho},\CoverMaxMeasure{\rho})$
is positive and cancels.
Hence
$T_s(\MetricSpace{X}{d},\CoverMaxMeasure{d})=T_s(\MetricSpace{Y}{e},\CoverMaxMeasure{e})$.
The rectangles
$\{Q_s\}_{s\in\mathbb Q_{>0}^I}$
are closed under finite intersections.
The intervals
$[0,a]$
with positive rational
$a$
generate the Borel sets of
$[0,\infty)$,
so the rectangles form a
$\pi$-system
generating the Borel sets of
$[0,\infty)^I$.
Thus the two probability measures agree on
$[0,\infty)^I$.
Since
$m\geq2$
was arbitrary,
$\mathcal L_m(\MetricSpace{X}{d},\CoverMaxMeasure{d})=\mathcal L_m(\MetricSpace{Y}{e},\CoverMaxMeasure{e})$
holds for every
$m$.
By \Cref{lem:reconstruction} we obtain
$\MetricSpace{X}{d}\cong \MetricSpace{Y}{e}$.
\end{proof}

For uniqueness of roots we take the nonnegative
$n$th
root of each side.
This operation is well defined on
$[0,1]$,
including at zero.

\begin{proof}[Proof of \Cref{thm:roots}]
Let
$n\geq2$
and let
$F\colon \MetricSpace{X^n}{d^{\boxt n}}\to \MetricSpace{Y^n}{e^{\boxt n}}$
be an isometry.
Apply \Cref{prop:compatible-measures} to the factors
$\MetricSpace{X}{d}$
and
$\MetricSpace{Y}{e}$.
By induction using \eqref{eq:compatible-product} and then by \eqref{eq:compatible-isometry},
we have
\begin{equation}\label{eq:root-measure}
F_*(\CoverMaxMeasure{d}^{\otimes n})=\CoverMaxMeasure{e}^{\otimes n}.\end{equation}
Fix an integer
$m\geq2$
and a threshold vector
$s\in\R^{\binom m2}$.
By \eqref{eq:root-measure} and \Cref{lem:sample-array-pushforward},
the isometry
$F$
preserves the probability that the distance matrix of the product belongs to the lower rectangle
$\prod_{0\leq i<j<m}(-\infty,s_{ij}]$.
Factoring the threshold probabilities by \eqref{eq:distribution-product} yields
\[
\begin{aligned}
T_s(\MetricSpace{X}{d},\CoverMaxMeasure{d})^n
 &=T_s(\MetricSpace{X^n}{d^{\boxt n}},\CoverMaxMeasure{d}^{\otimes n})
  =T_s(\MetricSpace{Y^n}{e^{\boxt n}},\CoverMaxMeasure{e}^{\otimes n})\\
 &=T_s(\MetricSpace{Y}{e},\CoverMaxMeasure{e})^n.
\end{aligned}
\]
The function
$u\mapsto u^n$
is injective on
$[0,1]$,
so
$T_s(\MetricSpace{X}{d},\CoverMaxMeasure{d})=T_s(\MetricSpace{Y}{e},\CoverMaxMeasure{e})$,
including when the probabilities vanish.
The two measures agree on all lower rectangles.
Hence
$\mathcal L_m(\MetricSpace{X}{d},\CoverMaxMeasure{d})=\mathcal L_m(\MetricSpace{Y}{e},\CoverMaxMeasure{e})$
for every
$m\geq2$,
and \Cref{lem:reconstruction} yields
$\MetricSpace{X}{d}\cong \MetricSpace{Y}{e}$.
\end{proof}
\printbibliography
\end{document}